\documentclass[11pt]{article}
\usepackage[T1]{fontenc}
\usepackage{lmodern}
\usepackage[margin=1in]{geometry}
\usepackage{microtype}
\usepackage{tikz}
\usepackage{amsmath,amssymb,amsthm}
\newtheorem{theorem}{Theorem}
\newtheorem{lemma}[theorem]{Lemma}
\newtheorem{proposition}[theorem]{Proposition}
\newtheorem{corollary}[theorem]{Corollary}
\newcommand{\R}{\mathbb R}
\newcommand{\Z}{\mathbb Z}
\newcommand{\E}{\mathbb E}
\newcommand{\Prob}{\mathbb P}
\newcommand{\Var}{\operatorname{Var}}
\newcommand{\repolines}[3]{\href{https://github.com/scottnarmstrong/FPP-fluctuations/blob/963cdb40fa18cdf38e3c0b30d5dfa6d30d15770d/#1\#L#2}{#3}}
\newcommand{\smoothpart}[1]{\section{#1}}
\newcommand{\smoothsubpart}[1]{\subsection{#1}}
\newcommand{\smoothstep}[1]{\paragraph{#1.}}
\newcommand{\smoothcite}[3]{\cite[#2]{#1}}
\usepackage{linkstyle}
\hypersetup{pdftitle={A Strict Inequality for the Time Constant of Planar Random Metrics,
  with an Application to Proposed Variance Bounds of Order n\textasciicircum(2/3)},
  pdfauthor={Michael Spece}}
\title{A Strict Inequality for the Time Constant\\
of Planar Random Metrics, with an Application\\
to Proposed Variance Bounds of Order \(n^{2/3}\)}
\author{Michael Spece}
\date{26 December 2026}
\begin{document}
\maketitle

\begin{abstract}
Let \(\rho\) be a stationary continuous random density on the plane,
bounded between two positive constants and of finite
range of dependence. Let \(T(x,y)\) be the infimum of
\(\int_\gamma\rho\,d\ell\) over rectifiable paths \(\gamma\) from
\(x\) to \(y\). Write
\(\mu=\lim_n\E T(0,ne_1)/n\) with \(e_1=(1,0)\). We prove that
\(\mu>a_*=\operatorname*{ess\,inf}\rho(0)\) unless \(\rho(0)\) is
almost surely constant. Earlier theorems give a positive time constant
\(\mu'\) for \(\rho-a_*\) in some cases. LaGatta and Wehr treat
positive definite metrics. Dewan and Gayet allow zero costs under
a one-arm estimate. We show how a lattice lemma
of LaGatta and Wehr gives the strict inequality even when \(\mu'=0\).
Our direct proof counts integer lists that approximate the heights
at which short paths first meet successive vertical lines. This count
gives an explicit lower bound on \(\mu-a_*\) without a percolation
estimate.
Let \(m(t)\) be the time constant of \(\rho-a_*+t\) for \(t\ge0\).
When \(m(0)=\mu'=0\), the right derivative \(m'_+(0)\) gives the
least asymptotic length per unit displacement among paths of sublinear
shifted cost. For a nonconstant density this ratio exceeds \(1\).

One smooth Poisson-driven example has two regimes of intensity,
separated by the critical intensity \(\lambda_c\) of planar percolation
with unit disks.
Above \(\lambda_c\) the constant \(\mu'\) is positive, and the inequality
follows from the theorem of Dewan and Gayet. At intensity \(64\) our
count adds the bound \(\mu\ge33/32\). At and below \(\lambda_c\) the
constant \(\mu'\) is zero. The least asymptotic length per unit
displacement \(m'_+(0)\) is finite below \(\lambda_c\) and infinite
at \(\lambda_c\). At intensity \(1/(8\pi)\) a count adapted to low
intensity gives \(\mu\ge1+2\cdot10^{-6}\).

We apply the strict inequality to two families of smooth densities
driven by Gaussian white noise or a homogeneous Poisson process.
For both families we verify condition (S) from the first of two
unrefereed drafts on planar first-passage percolation.
Condition (S) requires a rectangle of horizontal span \(s\) and a
number \(\delta>0\) such that, with positive probability, a
crossing joining the midpoints of the vertical
sides costs less than \((\mu-\delta)s\) even after we raise the density
near the boundary to its upper bound.
We give explicit dimensions for such a rectangle at each
of the Poisson intensities \(64\) and \(1/(8\pi)\).
If the main theorem
of the second draft holds, our verification of (S) gives matching
bounds of order \(n^{2/3}\) for \(\Var T(0,ne_1)\) in both families.
\end{abstract}

\clearpage
\tableofcontents
\clearpage

\section{Introduction}\label{sec:intro}

First-passage percolation asks how cheaply one can travel between two
distant points when travel costs vary at random. In our planar model,
the cost of a rectifiable path is the integral of the random density
\(\rho\) along it. A path that retraces a segment pays for it again.
The \textbf{passage time} \(T(x,y)\) is the infimum of these costs
over all such paths from \(x\) to \(y\). Write
\(e_1=(1,0)\). Suppose that \(\rho\) is stationary and continuous
and that \(a\le\rho\le b\) for constants \(0<a\le b<\infty\).
Then \(\E T(0,ne_1)/n\) converges to the \textbf{time constant} \(\mu\).
Almost surely every unit of length costs at least \(a_*\), the essential
infimum of \(\rho(0)\). We study when the cost per unit of displacement
can approach \(a_*\) over long distances.

Under the \textbf{shifted density} \(\rho-a_*\), travel is free wherever
\(\rho=a_*\). Let \(\mu'\) be the shifted time constant.
Each path pays \(a_*\) times its length plus its shifted cost,
so \(\mu\ge a_*+\mu'\). When \(\mu'=0\), a path can
have negligible shifted cost per unit of displacement. For a
nonconstant field of finite range we show that such paths have
\emph{excess} length at least proportional to the displacement. Thus
\(\mu>a_*\) even in examples with an unbounded connected open region
where the shifted density vanishes.

One application concerns the fluctuations of \(T(0,ne_1)\). In the
plane, KPZ scaling predicts variance of order \(n^{2/3}\) in
nondegenerate models. The survey of Auffinger, Damron, and
Hanson~\cite{ADH} describes the conjecture and the results for
independent weights on the square lattice.

Densities whose law is invariant under rotations are a useful test
case because their limit shape is a Euclidean ball.
Armstrong and
Bou-Rabee~\cite{ABR} treat such densities in every dimension, under the
assumption that the value at a point is determined by a Gaussian white
noise or a homogeneous Poisson process within distance one of the
point. Their opening example is \(\rho=\psi(\chi*\omega)\).
Here \(\omega\) is white noise, \(\chi\) is a smooth radial function
supported in the closed unit ball, and \(\psi\) is a continuous
function with values between two positive constants. Take this
density on the plane with either noise. Suppose that \(\chi\ge0\)
and that \(\psi\) is smooth and increasing.
The density is then the model that Basu, Sidoravicius, and
Sly~\cite{BSS1,BSS2} call Riemannian first-passage percolation. They
attribute models of this type to LaGatta and Wehr~\cite{LW}.

We use two December 2026 drafts on these planar models from the
\emph{FPP-fluctuations} repository~\cite{repo}.
We call the first, \emph{Two sources and the fluctuation scale in
planar first-passage percolation}, the \textbf{growth draft}. It states
the bound \(\Var T(0,ne_1)\le Cn^{2/3}\), and the repository reports a
proof of this bound in the Lean proof assistant. The same draft states
a lower bound of order \(n^{1/3}\). We call the second, \emph{A
matching fluctuation lower bound for a planar scalar metric}, the
\textbf{matching draft}. It proposes matching bounds
\(cn^{2/3}\le\Var T(0,ne_1)\le Cn^{2/3}\).
The repository lists the matching draft
in its index of research drafts and not among the papers on which its
Lean formalization is based. The repository describes its papers as
unrefereed proposed proofs written by an AI research agent.

For a constant density the passage time has variance zero. Because
the class includes constant densities, neither lower bound can hold
throughout the class. Both drafts assume condition (S) of the growth
draft for their lower bounds. In each rectangle, consider rectifiable
paths that stay inside it and join the midpoints of its vertical sides.
Divide each path's cost by the horizontal span \(s\) of the rectangle.
Condition (S) asks for a rectangle in which, with positive probability,
at least one of these ratios falls below \(\mu\) by a fixed amount.
The saving must persist even after we raise the density near the
boundary to its upper bound.

To verify (S) without computing \(\mu\), we first establish a positive
gap between \(a_*\) and \(\mu\). We then construct a crossing whose
cost per unit of horizontal displacement lies in that gap.

\subsection{The results of this paper}

Theorem~\ref{smooth:thm:strict} applies to every stationary continuous
random density on the plane bounded between two positive constants
and with finite range of dependence. It gives \(\mu>a_*\) unless the
field is almost surely constant. For each short path we record an
integer list approximating the heights at which the path first meets
successive vertical lines. Many paths can give the same list.
There are few enough lists that, with exponentially high probability,
every short path spends a positive fraction of its length in regions
where the density exceeds \(a_*\) by a fixed amount.
This count yields \eqref{smooth:eq:explicit-gap}.

Write \(\ell(\gamma)\) for the length of a path \(\gamma\).
Adding a charge \(t\ge0\) per unit length to the shifted density
\(\rho-a_*\) raises the cost of \(\gamma\) by \(t\ell(\gamma)\).
Let \(m(t)\) be the resulting time constant. Theorem~\ref{smooth:thm:length}
identifies the right derivative \(m'_+(0)\) with the least asymptotic
length per unit displacement among nearly optimal paths for \(\rho-a_*\).
This ratio exceeds one exactly when \(\mu>a_*+\mu'\).
In particular, \(m'_+(0)>1\) for a nonconstant field with \(\mu'=0\).

In the Poisson model, let \(s_\chi\le1\) be the radius of the
support of the kernel \(\chi\). Suppose that \(\chi\) is positive on
the open disk of radius \(s_\chi\) and the nondecreasing response
\(\psi\) exceeds \(\psi(0)\) at every positive argument.
Theorem~\ref{smooth:thm:poisson} locates the transition for
\(\mu'\) at intensity \(\lambda_*=\lambda_c/s_\chi^2\), where
\(\lambda_c\) is the percolation threshold for unit disks.

Consider the densities \(\rho=\psi(\chi*\omega)\) of
Section~\ref{smooth:subsec:density}. For Gaussian white noise, (S)
holds exactly when \(\psi\) is nonconstant. For Poisson noise with
\(\chi\ge0\) and \(\psi\) monotone on \([0,\infty)\), (S) holds
exactly when \(\psi\) is nonconstant on that interval. In both cases
Theorem~\ref{smooth:thm:families} gives (S) for every sufficiently
long rectangle of half-width \(2\) when the criterion holds.
Lemma~\ref{smooth:lem:cheap}
shows that the density stays below a level strictly between \(a_*\)
and \(\mu\) throughout a prescribed disk with positive probability.
For the kernel and response of Proposition~\ref{smooth:prop:explicit},
the essential infimum is \(1\). The support of the kernel has radius
\(s_\chi=1\), so Theorem~\ref{smooth:thm:poisson} places the
transition for \(\mu'\) at \(\lambda_c\). The intensity \(\lambda_c\)
thus separates two regimes.
\begin{itemize}
\item Above \(\lambda_c\) the shifted time constant \(\mu'\) is
positive, and the inequality \(\mu>1\) follows from the theorem of
Dewan and Gayet~\cite{DG} discussed in Section~\ref{sec:related}. At
intensity \(64\) the direct estimate \(\mu\ge33/32\) gives (S) on
\([0,256]\times[-2,2]\) with a saving of more than \(1/64\) per unit
of horizontal displacement.
\item At and below \(\lambda_c\) the shifted time constant is zero, so
no theorem on positivity of \(\mu'\) can apply. At intensity
\(1/(8\pi)\) Proposition~\ref{smooth:prop:sparse} gives
\(\mu\ge1+2\cdot10^{-6}\) and (S) on \([0,3\cdot10^6]\times[-2,2]\)
with a saving of more than \(10^{-6}\) per unit of horizontal displacement.
\end{itemize}

Corollary~\ref{cor:conditional} states what would follow from each
draft once Theorem~\ref{smooth:thm:families} establishes (S).
If the theorem of the matching draft is true, then for every
density of the two families there are constants \(c,C>0\) such that
\(cn^{2/3}\le\Var T(0,ne_1)\le Cn^{2/3}\) for all sufficiently large
\(n\). We have not independently verified the draft proofs.
The proposed asymptotic variance bounds remain conditional.

Theorem~\ref{smooth:thm:critical} distinguishes two ways in which
\(\mu'\) can vanish. Fix the kernel and response of
Proposition~\ref{smooth:prop:explicit} and vary the Poisson intensity.
The least asymptotic length per unit displacement \(m'_+(0)\) is
finite below \(\lambda_c\) and infinite at \(\lambda_c\).
At \(\lambda_c\) the ratio \(m(t)/t\) grows at
least as fast as a positive power of \(\log(1/t)\) by
\eqref{smooth:eq:critical-rate}.

Under the general hypotheses of Theorem~\ref{smooth:thm:poisson},
let \(\lambda_*\) be the threshold for positivity of \(\mu'\).
As \(\lambda\) increases to \(\lambda_*\), the least asymptotic length
per unit displacement grows at least as fast as a positive power of
\(1/(\lambda_*-\lambda)\). At \(\lambda_*\) every sequence of paths
from \(0\) to \(ne_1\) of shifted cost \(o(n)\) has length divided
by \(n\) tending to infinity. When \(\lambda_*=\lambda_c/s_\chi^2\),
paths of shifted cost \(o(n)\) can have length \(O(n)\) at every
intensity below \(\lambda_*\).
Now take Gaussian white noise and assume \(\chi\ge0\).
Corollary~\ref{smooth:cor:critical-gaussian} gives \(m'_+(0)=\infty\)
when \(\psi\) is nondecreasing, equals \(a_*\) on \((-\infty,0]\),
and exceeds \(a_*\) on \((0,\infty)\).
Section~\ref{sec:related} compares these results with earlier work.

\subsection{Comparison with the square lattice}\label{sec:lattice}

For independent edge weights on \(\Z^2\) with a common law \(\nu\) of
finite mean, let \(w\) be the infimum of the support of \(\nu\).
Let \(\mu_\nu(x)\) be the time constant in direction \(x\): the limit
of \(\E T(0,nx)/n\) for \(x\in\Z^2\), extended to \(x\in\R^2\) by
homogeneity and continuity. Every lattice path from \(0\) to \(x\) has
at least \(\|x\|_1\) edges, so \(\mu_\nu(x)\ge w\|x\|_1\). This lower
bound plays the part of \(a_*\). The strict inequality can fail on the
lattice for a nonconstant law. Suppose that \(w=1\), write
\(p_\nu=\nu(\{1\})\), and let \(\vec p_c\) be the critical probability
of oriented bond percolation on \(\Z^2\). If \(p_\nu<\vec p_c\), then
\(\mu_\nu(x)>\|x\|_1\) for every \(x\ne0\). If \(p_\nu>\vec p_c\); then
\(\mu_\nu(x)=\|x\|_1\) throughout a cone of directions about each
diagonal, and the limit shape has flat edges. If \(p_\nu=\vec p_c\),
equality holds in the diagonal directions only. These three statements
are Theorem~2.24 in Section~2.5.1 of the arXiv version of the
survey~\cite{ADH}, which credits Durrett and Liggett~\cite{DL} and
Marchand~\cite{Marchand}. Durrett and Liggett proved the first two for
Richardson's growth model~\cite[Theorems~9 and~15]{DL}, with the
critical probability of a contact process in discrete time as the
threshold. Richardson's model is equivalent to first-passage
percolation in which the sites carry independent passage times with a
shifted geometric law. Van den Berg and
Kesten~\cite[Definition~(2.8)]{vdBK} call a law
\(\nu\) with \(w>0\) \textbf{useful} when \(\nu(\{w\})<\vec p_c\). For
\(w=1\) the useful laws are therefore exactly the laws for which
\(\mu_\nu(x)>\|x\|_1\) in every direction.

The three statements already cover laws whose shifted weights have
time constant zero. Let \(p_c\) be the critical probability of
ordinary bond percolation on \(\Z^2\). Because every oriented open
path is an open path, \(p_c\) is at most \(\vec p_c\).
Kesten's theorem~\cite[Theorem~6.1]{Kesten},
in the form given in Theorem~2.5 of the survey~\cite{ADH}, says that
the weights minus \(w\) have a positive time constant exactly when
\(p_\nu<p_c\). When \(p_\nu\ge p_c\), the shifted time
constant is therefore zero. The strict inequality still holds in
every direction if \(p_\nu<\vec p_c\), in every direction off the
diagonals if \(p_\nu=\vec p_c\), and in every direction outside those
cones if \(p_\nu>\vec p_c\). Theorem~\ref{smooth:thm:strict} is the
counterpart of these statements for a continuous density of finite
range.

In the lattice cone many paths have exactly the minimum possible
length. In the Euclidean plane every shortest path traces the straight
segment between its endpoints without backtracking. Other paths can
make detours of sublinear excess length. The content of
\eqref{smooth:eq:detour} is that even those detours cannot achieve
sublinear shifted cost in a nonconstant field satisfying the theorem.

\paragraph{Path length after adding a constant to every edge weight.}
Krishnan, Rassoul-Agha, and Sepp\"al\"ainen~\cite[Theorem~2.11(ii) and
Remark~2.13]{KRS} relate the right derivative of the lattice time
constant under an additive shift of the weights to the shortest
asymptotic lengths of \(o(n)\)-approximate geodesics. Their
inequality (ref.~(2.35)) gives a strict length bound under a moment
assumption and the condition that the mass at the minimum be below
the critical probability for ordinary bond percolation. The latter
condition excludes percolation of edges of minimum weight.

\paragraph{Length of exact lattice geodesics.}
\label{par:jacquet-length}%
Let \(L(0,x)\) be the fewest edges in a geodesic from \(0\) to \(x\)
for the original weights. For \(w=1\) and \(p_\nu<\vec p_c\),
Jacquet~\cite[Theorem~1.1]{Jacquet} proves that some
\(\alpha,\delta>0\) satisfy
\[
  \Prob\{L(0,x)\le (1+\delta)\|x\|_1\}
     \le e^{-\alpha\|x\|_1}
  \qquad (x\in\Z^2).
\]
The estimate requires no moment assumption. It includes the range
\(p_c\le p_\nu<\vec p_c\) in which the shifted time constant is zero.

In \eqref{smooth:eq:length-slope} we allow paths whose cost for
the shifted density exceeds the infimum by \(o(n)\). We compare
their costs at positive shifts tending to zero with the endpoints
fixed at \(0\) and \(ne_1\). For a nonconstant field with \(\mu'=0\),
the count of integer lists in Section~\ref{smooth:subsec:direct}
gives \(m'_+(0)>1\) even when the zero set of the shifted density
percolates.

\paragraph{Geodesic length at the lattice percolation threshold.}
Consider independent identically distributed nonnegative edge times on
\(\Z^2\) with mass \(1/2\) at zero. Damron and Tang
\cite[Theorem~1.2]{DT} show that for some \(s>1\) every geodesic
from \(0\) to \(ne_1\) uses more than \(n^s\) edges, except on an
event of stretched exponentially small probability. They combine
a block argument with the method of Aizenman and Burchard~\cite{AB}.
At the critical Poisson intensity, Theorem~\ref{smooth:thm:critical}
applies to every sequence of paths \(\gamma_n\) from \(0\) to \(ne_1\)
whose shifted cost is \(o(n)\). We impose no rate of decay on the
shifted cost per unit displacement. We prove that
\(\ell(\gamma_n)/n\to\infty\) almost surely, without specifying
a power of \(n\) for the rate of growth.

\subsection{Related results for continuum models}\label{sec:related}

\paragraph{The time constant on a random network.}
\label{par:network-length}%
When travel costs one per unit length, the time constant can exceed
one if the network restricts the available routes. Hirsch, Neuh\"auser,
and Schmidt~\cite[Theorem~6.1]{HNS} prove this strict inequality for
certain random networks of line segments. One example is the planar
Poisson--Delaunay triangulation. Edges nearly parallel to the direction
of travel are scarce, forcing paths to travel extra distance.

In Theorem~\ref{smooth:thm:strict} the straight path is always
available. For a detour of length \(n+d\), the lower bound \(a_*\) on the
cost per unit length gives a total cost of at least \(a_*(n+d)\).
For short paths the extra cost comes from the density. When the
density is nonconstant, we find \(\epsilon>0\) such that with high
probability every path from \(0\) to \(ne_1\) of length at most
\((1+\epsilon)n\) spends a positive fraction of its length in disks
where the density exceeds \(a_*\) by a fixed amount (Figure~\ref{smooth:fig:columns}).

\paragraph{What positivity of the shifted time constant implies.}
The difference \(\mu-a_*\) measures excess cost per unit of
displacement. To obtain \(\mu'\), we subtract \(a_*\) per unit
of \emph{length} along each path before taking the infimum over
paths. We then take the limit per unit of displacement. By the
inequality \(\mu-a_*\ge\mu'\), some cases of
Theorem~\ref{smooth:thm:strict} follow directly from earlier work.

\paragraph{Positive definite metrics.}
LaGatta and Wehr~\cite[Theorem~2.5]{LW} prove positivity of the time
constant for a continuous, stationary, positive definite random
Riemannian metric of finite range with a moment bound on its largest
eigenvalue. For \(\rho^2 I\) the bound \(\mu\ge a>0\) already
gives positivity. Applied to \((\rho-a_*)^2 I\), their theorem gives
the desired strict inequality whenever almost surely \(\rho>a_*\)
everywhere. This case includes fields that come arbitrarily close to
their infimum. The argument stops when the shifted tensor can be singular.

\begin{samepage}
\paragraph{A smooth Poisson density satisfying condition (S).}
\label{par:single-crossing}%
LaGatta and Wehr's positivity theorem suffices to construct a
smooth density satisfying condition \hyperlink{smooth-saving}{(S)}.
Take a homogeneous Poisson process \(\omega\) of intensity one.
Choose a smooth nonnegative radial kernel \(\chi\) supported in
\(\bar B(0,1)\) with \(\chi\ge1\) on \(\bar B(0,1/2)\). Set
\[
 Y=\chi*\omega,\qquad \rho=1+\exp(-Y^2).
\]
This density belongs to case \textup{(P)} of
Theorem~\ref{smooth:thm:families}. It is everywhere greater than one
and at most two. Arbitrarily many points can fall in \(B(0,1/2)\)
with positive probability, so \(a_*=1\). The metric
\((\rho-1)^2I\) is positive definite with eigenvalues at most one.
It inherits stationarity and finite range of dependence from the
construction. Thus \cite[Theorem~2.5]{LW} gives \(\mu'>0\), so
\(\mu\ge1+\mu'>1\).
\par\end{samepage}

Put \(\delta=(\mu-1)/3\) and fix \(s\ge4/\delta\). Choose an integer
\(k\ge1\) with \(e^{-k^2}<\delta\). Require at least \(k\) Poisson
points in each of the disjoint disks
\[
 B\big((j/2,0),1/8\big),\qquad j=0,\ldots,\lceil 2s\rceil .
\]
Independence gives this finite intersection positive probability.
Each point of the segment from \(0\) to \(se_1\) lies within \(1/4\)
of a disk center and hence within \(1/2\) of all the points in that
disk. Throughout the segment \(Y\ge k\) and \(\rho<1+\delta\).
In \(R_{s,2}=[0,s]\times[-2,2]\), raise the density to \(2\)
within distance one of the boundary and denote the resulting density
by \(\rho^{s,2}\). This changes the rate along the segment only on
two intervals of length one. Hence
\[
 \int_0^s \rho^{s,2}(te_1)\,dt
 <4+(1+\delta)(s-2)<(\mu-\delta)s ,
\]
since \(4\le\delta s\) and \(\mu=1+3\delta\).
The horizontal segment thus verifies (S) without using
Theorem~\ref{smooth:thm:strict}. The examples in
Propositions~\ref{smooth:prop:explicit} and~\ref{smooth:prop:sparse}
give numerical dimensions without knowing \(\mu\).

\paragraph{Densities that can vanish.}
Dewan and Gayet~\cite[Theorems~2.1 and~2.2 and Lemma~3.1]{DG}
allow a pseudometric. For the shifted density, finite range supplies
the required independence of events determined by local path costs.
Section~\ref{smooth:subsec:shifted} verifies the other hypotheses
apart from the one-arm estimate (ref.~\eqref{smooth:eq:one-arm}).
This estimate requires the probability of zero passage time between the circles of
radii \(1\) and \(R\) to be at most \(R^{-1-\eta}\) for some
\(\eta>1/4\) and all sufficiently large \(R\). Under this estimate
Dewan and Gayet's theorem gives \(\mu'>0\).
At intensity \(64\), \eqref{smooth:eq:one-arm-explicit} verifies the
one-arm estimate with \(\eta=1\). Thus the theorem already gives
\(\mu>1\) in this example. The theorem does not specify the gap
needed for the particular rectangle in Proposition~\ref{smooth:prop:explicit}.
The count in the proof of that proposition bounds \(\mu-1\). It
disposes of long paths by their length alone, so it gives no bound
for \(\mu'\). At and below \(\lambda_c\), the kernel and
response of Proposition~\ref{smooth:prop:explicit} give \(\mu'=0\).
In that regime no theorem giving positivity of \(\mu'\) can establish
the strict inequality. The lattice argument in
Section~\ref{sec:lattice-excess} still applies.

\MakeLinkTarget*{smooth-one-arm-comparison}%
The published article~\cite{DG} and the earlier preprint~\cite{DGpre}
have different hypotheses and numbering. Theorem~2.5 of the preprint
allows any \(\eta>0\) and requires faster decay of dependence.
Section~3.5 of the preprint treats the Riemannian case under a weaker moment
assumption than in~\cite{LW}. By \eqref{smooth:eq:one-arm-lower}
the one-arm hypotheses of both versions fail in this regime.

\paragraph{Which part of a Boolean model has zero cost.}
\label{par:boolean-cost}%
Gou\'er\'e and Th\'eret~\cite[Theorem~2 and Proposition~3 of the arXiv version]{GT}
study travel at zero cost in the union of Poisson balls and at unit
cost outside. In dimension \(d\) and for a radius law \(\nu\) satisfying
\(\int_0^\infty\nu([r,\infty))^{1/d}\,dr<\infty\), positivity is
equivalent to the probability of an occupied connection between the
spheres of radii \(R\) and \(2R\) tending to zero. In our Poisson
example the shifted density vanishes \emph{outside} the unit disks
and varies continuously inside them. Their Boolean threshold theorem
therefore does not apply directly. Their argument for vanishing,
stated for random pseudometrics in~\cite[Theorem~2.4]{DG}, does apply.

In Theorem~\ref{smooth:thm:poisson} we combine that criterion
with the rectangle crossing bounds of Ahlberg, Tassion, and
Teixeira~\cite[Theorems~1.1 and~1.2]{ATT}. At
\(\lambda s_\chi^2=\lambda_c\), annuli of radii \(R\) and \(2R\)
admit zero-cost crossings with probability bounded away from zero.
Such crossings force \(\mu'=0\). Covering the starting side of a rectangle by
unit disks gives the separate bound \(\Prob\{T'(A_R)=0\}\ge c/R\)
at every large scale. The proposition uses a radius \(r_*\le s_\chi\)
such that the shifted density is positive at every point at distance
less than \(r_*\) from the process. When \(\lambda r_*^2>\lambda_c\),
exponential decay for long vacant paths implies
\eqref{smooth:eq:one-arm}. Passing from a zero infimum to such a
path uses the open sublevel sets in \eqref{smooth:eq:level}.

\paragraph{Linear length bounds in the Boolean model.}
\label{par:boolean-length}%
In the Boolean model of travel at zero cost inside the balls,
Gou\'er\'e and Th\'eret~\cite[Theorem~11 of the arXiv version]{GTcontinuity}
give an almost sure \(O(r)\) bound on the lengths of all their
\emph{good geodesics} from the origin to the sphere of radius \(r\).
They require a dominating model with a positive time constant and
the integrability condition on radii given above.
Section~\ref{smooth:subsec:finiteness} asks when a linear length
bound is possible with \(\mu'=0\). In our Poisson model, paths can
travel at zero shifted cost outside the disks. Below the percolation
threshold for those disks, paths from \(0\) to \(ne_1\) can have
length \(O(n)\) and shifted cost \(o(n)\). At the threshold for
positivity of the shifted time constant, \eqref{smooth:eq:critical-slope}
rules out such a sequence of paths almost surely.

\paragraph{Gaussian fields.}
For white noise with \(\chi\ge0\) and \(\psi\) nondecreasing and
nonconstant, comparison with the Gaussian sign model of Dewan and
Gayet~\cite[Theorem~3.16]{DG} gives \(\mu'>0\) exactly when
\(\psi(t)>a_*\) for some \(t<0\). If \(\psi=a_*\) on the negative
half-line, then \(\mu'=0\). The fields with \(\psi=a_*\) on the negative
half-line form a second class in which
the strict inequality requires control of the length of cheap paths.

\paragraph{Approximating constants by the Gaussian field.}
\label{par:gaussian-support}%
Two earlier results yield \eqref{smooth:eq:tube}. We use this small
ball probability to verify condition~(S) in case (G).
On a closed disk \(D\) the covariance kernel of \(Y=\chi*\omega\)
is the restriction of a translation invariant kernel with spectral
density proportional to \(|\widehat\chi|^2\). Since \(\chi\ne0\),
its continuous Fourier transform is nonzero on an open set.
Proposition~15 of Micchelli, Xu, and Zhang~\cite{MXZ} therefore gives
density in \(C(D)\) of the span of the covariance functions
\(x\mapsto\E[Y(x)Y(y)]\) for \(y\in D\). For real functions one
can take real parts of the approximants. Each such covariance
function belongs to the reproducing kernel Hilbert space of \(Y|_D\)
by applying the covariance operator to evaluation at \(y\).
By Lemma~5.1 of van der Vaart and van Zanten~\cite{vVvZ} the support
of the law of \(Y|_D\) is the closure of this space in \(C(D)\).
Thus every uniform neighborhood of every constant function has
positive probability, even for \(\int\chi=0\).
Lemma~\ref{smooth:lem:cheap} gives a direct proof for constants.

\paragraph{Lengths of critical crossings.}
Aizenman and Burchard~\cite[Sections~5 and~6]{AB} relate the
scarcity of nested straight portions of a random path to lower
bounds on the dimension of its image. For smooth planar Gaussian fields,
Vernotte~\cite[Theorem~1.13]{Vernotte} obtains under his hypotheses
superlinear length bounds for macroscopic paths in the critical
excursion set or the nodal set. Section~\ref{smooth:subsec:finiteness}
compares Vernotte's \hyperref[smooth:par:gaussian-excursion]{length estimates
above the critical level} with Corollary~\ref{smooth:cor:critical-gaussian}.
Our length question allows a path to leave the zero set of the
shifted density. Even a path of shifted cost \(o(n)\) can cross many
regions where \(\rho>a_*\).
Lemma~\ref{smooth:lem:multiscale} uses the argument of Aizenman
and Burchard at fixed scales first. On each of many disjoint
squares the path must either spend a fixed amount of its budget
or make a long detour. We take the large-distance limit before
increasing the scale of the squares.

We prove both the strict inequality and \eqref{smooth:eq:detour}
without assuming isotropy or using a percolation estimate for a level set. The
percolation results above tell us when the shifted time constant
is positive in these examples.

\paragraph{Strict inequality from a lower tail estimate.}
\label{par:lower-tail-strict}%
For a narrower class of densities a fluctuation estimate would imply
\(\mu>a_*\). The Riemannian model of Basu, Sidoravicius, and
Sly~\cite{BSS1} uses a nonnegative kernel and a smooth increasing
response. Taking \(L=1\) in their Proposition~2.3 would give
\[
  \Prob\bigl\{T(0,ne_1)<n\mu-\sqrt{\Var T(0,ne_1)}\bigr\}\ge c
\]
for some \(c>0\) and all sufficiently large \(n\). This estimate
would give positive probability of a cost below \(n\mu\). Every
rectifiable path from \(0\) to \(ne_1\) costs at least \(na_*\) almost surely,
so \(\mu>a_*\) would follow even when \(\mu'=0\).
The authors defer the detailed proof of their Theorem~1.1 to
\emph{Models and examples}. The
\hyperref[par:bss-variance]{variance assumption} in
Section~\ref{sec:condition-dependence} matters here because their
proof of Proposition~2.3 uses polynomial growth of the variance.
Neither proof of Theorem~\ref{smooth:thm:strict} uses a fluctuation estimate.

\paragraph{A lattice argument for the strict inequality.}
Section~\ref{sec:lattice-excess} gives a second proof of
\(\mu>a_*\) for nonconstant fields. It uses
Lemma~2.2 of LaGatta and Wehr~\cite{LW}, already present in their
\href{https://arxiv.org/pdf/0907.2228v2\#page=5}{December 2009
preprint}. They apply the lemma to bounds on metric eigenvalues.
Here the weight of a square measures how much a path starting there
must pay in excess of \(a_*\) times its horizontal displacement.
Even a path of zero shifted cost incurs an excess if it takes a detour.

Ziesche~\cite[equation~(2.10) and Lemma~2.2]{Ziesche} tests whether
a path starting in a square can leave a larger square at small cost.
He counts such squares along a path to prove positivity of a time
constant. We use a related exit test. The least excess cost from \(x\) to
\(y\) is \(T(x,y)-a_*(y_1-x_1)\). Reversing the path changes the
sign of the displacement term, so the excess does not define the
pseudometric required by his lemma.

\subsection{Organization of the paper}

Section~\ref{smooth:sec:setting} defines the density, the passage
times, and the time constant. Section~\ref{smooth:sec:strict} gives
two proofs of the strict inequality. It then relates path length to
the right derivative of the time constant and studies the shifted
density for both noise laws.
Section~\ref{smooth:sec:families} proves condition (S) for the two
families. Section~\ref{smooth:sec:explicit} gives numerical bounds on
the time constant and verifies (S) with explicit constants for one
Poisson-driven density at intensities \(64\) and \(1/(8\pi)\).
Section~\ref{sec:application} restates the variance bounds proposed in
the two drafts and derives Corollary~\ref{cor:conditional}.

Section~\ref{smooth:sec:critical} studies the length of nearly optimal
paths for the shifted density. Section~\ref{smooth:subsec:exceedance}
shows that \(\mu>a_*+\mu'\) is equivalent to \(m'_+(0)>1\).
Section~\ref{smooth:subsec:finiteness} specializes to \(\mu'=0\)
and proves divergence of \(m'_+(0)\) at the critical Poisson
intensity and the critical Gaussian level.
Section~\ref{sec:status} summarizes the status of the proofs and the
scope of the literature search.

\newcommand{\smoothLatticeProof}{%
\subsection{A second proof using a lattice lemma}\label{sec:lattice-excess}

For the second proof of Theorem~\ref{smooth:thm:strict} we use
the fixed-origin case of LaGatta and Wehr's lattice
lemma~\cite[Lemma~2.2]{LW}. Let
\((X_z)_{z\in\Z^2}\) be stationary, nonnegative, and bounded.
Suppose collections at distance at least \(R\) are independent.
If \(\Prob\{X_0=0\}\) is sufficiently small in terms of \(R\), there
is a deterministic \(c>0\) such that almost surely
\[
 \sum_{z\in\Gamma}X_z\ge c|\Gamma|
\]
for every sufficiently large finite set \(\Gamma\) containing \(0\)
and connected by side or corner adjacency. Indeed, with \(A=1\)
the lemma gives \(B>0\) such that a sum at most \(m\) implies
\(|\Gamma|\le Bm\) for every sufficiently large integer \(m\).
Take \(m=\lfloor|\Gamma|/(2B)\rfloor\).

\begin{proof}[Second proof of the strict inequality]
Assume (D1)--(D3) and that \(\rho(0)\) is nonconstant. For \(L\ge2\)
put
\[
 Q_z=Lz+[0,L]^2,\qquad
 X_z=\min_{x\in Q_z,\ |w|=2L}\big\{T(x,x+w)-a_* w_1\big\}.
\]
The bound \(\rho\ge a_*\) holds everywhere almost surely by
\eqref{smooth:eq:floor}. Thus \(0\le X_z\le 2Lb\), using \(w=2Le_1\)
for the upper bound. The minimum exists by continuity in the endpoints
and is measurable by restriction to a countable dense set of pairs.

Only the density within distance \(2Lb/a\) of \(Q_z\) matters.
A rectifiable path going farther costs more than the straight path.
For measurability with respect to that closed neighborhood one can
extend the density by nearest-point projection onto it and use the
same passage times. Stationarity follows from (D2). By (D3) any
integer \(R>4b/a+\sqrt2+2\) works for every \(L\) in lattice units.

If \(X_0=0\), then \(w=2Le_1\) at a minimizing pair and
\(\rho=a_*\) on the entire segment from \(x\) to \(x+2Le_1\).
Indeed, the lengths of paths approaching cost \(2La_*\) tend to
\(2L\). Parametrize these paths at constant speed on \([0,1]\).
A subsequence converges uniformly to a path of Lipschitz constant at
most \(2L\). The endpoints force the limit to traverse the straight
segment at constant speed. Uniform convergence of the densities along
these paths and convergence of the speeds give cost \(2La_*\) for the segment.
Continuity and the lower bound on \(\rho\) give equality to \(a_*\)
everywhere on it.

Every such segment contains \([L,2L]\times\{y\}\) for some
\(y\in[0,L]\). As in Section~\ref{smooth:subsec:direct},
choose \(0<r\le1/5\) and \(u>0\) so that \(\rho\ge a_*+u\) throughout
a given disk of radius \(2r\) with probability \(p>0\).
Cover \([0,L]\) by at most \(2+L/r\) intervals of radius \(r\).
At the height of each interval's center, place \(\lfloor L/5\rfloor\)
disk centers five units apart over \([L,2L]\). The events at that
height are independent by (D3). If any occurs, then \(\rho>a_*\) somewhere
on \([L,2L]\times\{y\}\) for each \(y\) in that interval. Hence
\[
 \Prob\{X_0=0\}\le (2+L/r)(1-p)^{\lfloor L/5\rfloor}\longrightarrow0 .
\]
Fix \(L\) large enough to apply the lemma.

For a rectifiable path \(\gamma\) from \(0\) to \(ne_1\) with \(n>3L\),
take all squares visited up to the first hit of \(x_1=n-3L\).
Their indices form a finite connected set \(\Gamma\) containing \(0\)
with \(|\Gamma|\ge(n-3L)/L\) by horizontal projection.
For each \(z\in\Gamma\), fix one such visit to \(Q_z\) at a point \(x\).
The destination \(ne_1\) is at least \(3L\) from \(x\), so we can follow
the path forward until it first reaches distance \(2L\) from \(x\).
The nonnegative measure \(\rho\,d\ell-a_*\,dx_1\) along the path gives
this subpath mass at least \(X_z\). Each parameter value lies in
at most \(36\) of the selected intervals. The corresponding squares must come within \(2L\)
of the current point, so each coordinate of \(z\) has at most six possible
values. Almost surely for all large \(n\) and every such path,
\[
 36\left(\int_\gamma\rho\,d\ell-a_*n\right)
 \ge\sum_{z\in\Gamma}X_z\ge c(n-3L)/L .
\]
Taking the infimum over paths and applying Fatou's lemma after
division by \(n\) gives \(\mu-a_*\ge c/(36L)>0\).
\end{proof}

This estimate depends on \(c\) and the choice of \(L\). The direct proof in
Section~\ref{smooth:subsec:direct} gives \eqref{smooth:eq:explicit-gap}
in terms of \(a_*\), \(u\), \(r\), \(p\), and \(\epsilon\).
}

\newcommand{\smoothVarianceApplication}{%
  \section{Conditional bounds on the variance of passage times}\label{sec:application}

\subsection{Assumptions on the random density}\label{sec:class}

\repolines{paper/growth.tex}{50-L59}{Section~1 of the growth draft}
assumes that the planar density is a jointly Borel function of the noise
and the point \(z\), with fixed positive lower and finite upper bounds.
The density must commute with translations and rotations and depend at \(z\)
only on the Gaussian white noise or Poisson process in \(\bar B(z,1)\).
The draft identifies these hypotheses with Assumption~A of Armstrong
and Bou-Rabee~\cite[Section~1.1]{ABR} in the plane.

For \(\rho=\psi(\chi*\omega)\); the construction in
Section~\ref{smooth:subsec:density} gives one jointly Borel function of
the noise and the spatial point, with values in \([a,b]\). The test
function for \(z\) is supported in \(\bar B(z,1)\), and
\eqref{smooth:eq:equivariance} holds simultaneously for all rigid
motions and all \(z\). These facts check the locality and equivariance
of the density itself. Invariance of its law alone would leave those
requirements unchecked. Armstrong and Bou-Rabee introduce the
white noise example in their introduction and discuss the Poisson
case after their Theorem~1.2.

\subsection{Bounds proposed in the growth and matching drafts}\label{sec:proposed-bounds}

All three statements come from the repository
\emph{FPP-fluctuations}~\cite{repo}, at the commit given in that
reference. They use the notation \(T_s=T(0,se_1)\).
\begin{description}
\item[(a) Upper bound.]
\repolines{paper/growth.tex}{61-L68}{Theorem~A of the growth draft}:
there is a finite \(C\) such that
\[
 \E\exp\!\left[\left(\frac{|T_s-\mu s|}{Cs^{1/3}}\right)^{3/2}\right]\le2
 \qquad(s\ge1),
\]
and in particular \(\Var T_s\le C's^{2/3}\).
\item[(b) Lower bound of order \(n^{1/3}\).]
\repolines{paper/growth.tex}{819-L825}{Corollary~9.1 of the growth draft}:
under (S), the standard deviation of \(T_n\) is at least
\(c_0n^{1/6}\) for all sufficiently large \(n\). Equivalently,
\(\Var T_n\ge c_0^2n^{1/3}\).
\item[(c) Matching variance bounds of order \(n^{2/3}\) under (S).]
\repolines{research/archive/20261213T021053Z/separating.tex}{62-L67}{Theorem~A of the matching draft}:
under (S) there are \(c_1,C>0\) such that for all sufficiently large
real \(n\)
\[
 c_1n^{2/3}\le\Var T_n\le Cn^{2/3}.
\]
\end{description}

\paragraph{How rescaling passage times changes the variance.}
Statement (a) is made in the original units of cost. The growth
draft rescales ``all costs by~\(1/\mu\), keeping the same notation''
after its Theorem~A. It writes \(m\) and \(M\) for a lower and an
upper bound on the rescaled density
(\repolines{paper/growth.tex}{86-L90}{growth draft, ``Metric conventions''}).
The matching draft rescales in the same way before it states its
theorem
(\repolines{research/archive/20261213T021053Z/separating.tex}{57-L60}{matching draft, Section~1}).
Statements (b) and (c) are therefore made for the rescaled passage time
\(T_n/\mu\). Returning to the original units multiplies a variance by
\(\mu^2\) and changes only the constants.

\paragraph{Condition (S) in the units of the drafts.}
Both \repolines{paper/growth.tex}{441-L444}{Section~4.2 of the growth draft}
and \repolines{research/archive/20261213T021053Z/separating.tex}{58-L60}{Section~1 of the matching draft}
use a rectangle \([0,s_0]\times[-b_0,b_0]\) with the rescaled density
set to \(M\) within distance one of its boundary. For some
\(s_0,b_0,\kappa_0>0\), the cost from \(0\) to \(s_0e_1\) must fall below
\((1-\kappa_0)s_0\) with positive probability. We take the infimum
over rectifiable paths in the rectangle. The strict inequality holds
exactly when some such path costs less than the threshold, even
if the infimum is unattained. Section~\ref{smooth:sec:families}
proves measurability for this boundary modification.

A cost below \((\mu-\delta)s\) in the original units is a
cost below \((1-\delta/\mu)s\) after the rescaling, and the value \(b\)
on the boundary layer becomes \(b/\mu\). The condition of the drafts
with constants \(s_0\), \(b_0\), \(\kappa_0\), and \(M\) is therefore
condition (S) of Section~\ref{smooth:sec:families} with
\[
 s=s_0,\qquad h=b_0,\qquad \delta=\mu\kappa_0,\qquad b=\mu M .
\]
A larger value of \(M\) makes the condition more restrictive.
Theorem~\ref{smooth:thm:families} holds for every upper bound \(b\) of
\(\psi\), so it gives the condition of the drafts for every admissible
\(M\).

\subsection{Consequences of the proposed bounds for the Gaussian and Poisson models}

\begin{corollary}[Conditional variance bounds]\label{cor:conditional}
Let \(\rho\) belong to family \textup{(G)} or \textup{(P)} of
Theorem~\textup{\ref{smooth:thm:families}}.
\begin{enumerate}
\item[\textup{(i)}] If statement \textup{(b)} is true, then
\(\Var T_n\ge cn^{1/3}\) for some \(c>0\) and all sufficiently large
\(n\).
\item[\textup{(ii)}] If statement \textup{(c)} is true, then
\(cn^{2/3}\le\Var T_n\le Cn^{2/3}\) for some \(c,C>0\) and all
sufficiently large \(n\).
\end{enumerate}
\end{corollary}

\begin{proof}
By Section~\ref{sec:class}, the density belongs to the class considered
in both drafts. Theorem~\ref{smooth:thm:families} establishes (S) for
this density. The change of units in Section~\ref{sec:proposed-bounds}
gives (S) in the form required by (b) and (c). Each proposed bound on
the variance of \(T_n/\mu\) yields the corresponding bound for \(T_n\)
after multiplication by \(\mu^2\).
\end{proof}

For the density of Proposition~\ref{smooth:prop:explicit}, condition
(S) holds in the normalization of the drafts with
\[
 s_0=256,\qquad b_0=2,\qquad\kappa_0=\frac1{128},\qquad
 M=\frac2\mu\le\frac{64}{33}.
\]
Here \(33/32\le\mu\le2\), and the proposition gives (S) with \(\delta=1/64\).
Because \(\mu\le2\), we have \(1/128\le\delta/\mu\). Decreasing
\(\kappa_0\) preserves (S).

The density of Proposition~\ref{smooth:prop:sparse} satisfies (S) in
the normalization of the drafts with \(s_0=3\cdot10^6\), \(b_0=2\),
\(\kappa_0=5\cdot10^{-7}\), and \(M=2/\mu<2\). Here \(\delta=10^{-6}\)
and \(\mu\le2\) give \(\kappa_0\le\delta/\mu\).

\subsection{Which bounds require condition (S)}
\label{sec:condition-dependence}

Theorem~\ref{smooth:thm:families} verifies (S) for families (G) and
(P). For these families, statement (c) alone would give both
bounds of order \(n^{2/3}\) in Corollary~\ref{cor:conditional}(ii).
Statement (a) would give the upper bound \(\Var T_n\le Cn^{2/3}\)
even without (S).

The repository lists statement (a) among its results proved in Lean
(see Section~\ref{sec:status}). We have not rebuilt that library.
The repository does not list statement (c), the main theorem of
the matching draft, among those results.

The lower bounds in (b) and (c) need a restriction because a constant
density has \(\Var T_n=0\), as the matching draft notes after
Theorem~A. For \(\psi(\chi*\omega)\) as in
Section~\ref{smooth:subsec:density}, Theorem~\ref{smooth:thm:families}
shows that (S) excludes exactly the constant densities in the white
noise model and in the Poisson model with \(\chi\ge0\) and \(\psi\)
monotone.

\paragraph{An upper bound in every dimension.}
Armstrong and Bou-Rabee~\cite[Theorem~1.2]{ABR} prove
that
\(\E\exp\big(|T(0,x)-\mu|x||/(C|x|^{(1-\varepsilon)/2})\big)\le2\)
for \(|x|\ge1\) in every dimension \(d\ge2\), which gives
\(\Var T(0,x)\le C'|x|^{1-\varepsilon}\). Their preprint states that
all of its results are formalized in Lean. They attribute this
variance bound to Basu, Sidoravicius, and Sly~\cite{BSS1,BSS2}
in dimension two with nonnegative \(\chi\) and smooth increasing
\(\psi\). Armstrong and Bou-Rabee describe their attempt to formalize
both papers in the subsection ``Use of artificial intelligence'' of
their preprint. They write, ``Checking their arguments in the detail
that a formalization requires, the agents found a number of points that
needed correction. Many have local corrections, but we did not obtain a
corrected proof.''

\paragraph{The variance lower bound assumed by Basu, Sidoravicius, and Sly.}
\label{par:bss-variance}%
Theorem~1.1 of~\cite{BSS1} states that four planar models satisfy
the twelve assumptions of its Section~1.2. The authors outline the
verification on pages~8--9 and defer the details to the
\hyperref[par:bss-search]{companion paper on models and examples}.
For the Riemannian model, Assumption~9 requires both
\[
 \Var T_n\ge n^{1/6}\quad\text{for all sufficiently large }n
 \qquad\text{and}\qquad
 \inf_{n\ge1}\Var T_n>0 .
\]
Here \(n\) is a real distance. The authors use the resulting growth
of the standard deviation to obtain arbitrarily large record scales
in Section~2.1 of~\cite{BSS1}. Their later variance argument in
Section~10 uses those scales. Theorem~2.1 of the variance
paper~\cite{BSS2} in turn invokes the first paper.

\paragraph{When variance growth would imply condition (S).}
\label{par:mv29}%
The \href{https://github.com/nitromannitol/FPP-variance/blob/cfe58d1d241d86bd831c2e1b3c61273200fb780b/docs/bss-errata/bss23-errors.md?plain=1\#L5-L9}{list of errata for~\cite{BSS1}}
in \emph{FPP-variance} reports the bound
\[
 \Var T_n\ge c\bigl(n/\log(2+n)\bigr)^{1/4}
\]
as equation (MV29) of a separate verification. The errata omit
the proof. The \href{https://github.com/nitromannitol/FPP-variance/blob/cfe58d1d241d86bd831c2e1b3c61273200fb780b/docs/bss-errata/bss23-errors.md?plain=1\#L46-L53}{Gaussian example}
uses a smooth radial kernel that is nonnegative and nonzero.
The response is smooth, bounded, and strictly increasing.
The bound would give the large-distance part of Assumption~9.

Even the weaker bound \(\Var T_n\ge n^{1/6}\) would imply (S) under
\repolines{paper/growth.tex}{819-L825}{Corollary~9.1 of the growth draft}.
The \repolines{paper/growth.tex}{178-L185}{draft} divides costs by
\(\mu\) and uses the scale
\[
 q(n)=\inf\{r>0:\E\exp(|T_n/\mu-n|/r)\le2\}.
\]
Since \(e^u\ge1+u^2/2\) for \(u\ge0\),
\(\Var T_n\le \E(T_n-\mu n)^2\le 2\mu^2q(n)^2\).
If (S) fails, the corollary gives \(q(n)\le C_\alpha n^\alpha\)
for every \(\alpha>0\). Taking \(\alpha=1/16\) would give
\(\Var T_n\le C n^{1/8}\), contradicting Assumption~9.
Thus (MV29) and the corollary together would give
\hyperlink{smooth-saving}{(S)} and hence \(\mu>a_*\) for that
Gaussian example. Theorem~\ref{smooth:thm:families} obtains (S)
directly for both families.

\paragraph{When condition (S) would imply Assumption~9.}
Consider a density common to the Riemannian model of~\cite{BSS1} and either
family of Theorem~\ref{smooth:thm:families}. Statement~(b) would
give \(\Var T_n\ge c n^{1/3}\) for large \(n\). On any bounded
interval \(1\le n\le N\) a direct argument suffices. Put
\(\kappa=(\mu-a_*)/3>0\). By
Lemma~\ref{smooth:lem:cheap} the density is below \(\mu-2\kappa\)
throughout \(\bar B(0,N)\) with probability \(p_N>0\).
On that event the straight path gives \(T_n\le(\mu-2\kappa)n\).
Since \(\E T_n\ge\mu n\), the variance satisfies
\(\Var T_n\ge4p_N\kappa^2 n^2\) throughout the interval.
Together these bounds would give both parts of Assumption~9.
Using (b) already requires (S). Because (S) itself implies
\(\mu>a_*\), this argument cannot give an independent proof of
the strict inequality in
Section~\ref{sec:related}.
}
\providecommand{\essinf}{\operatorname*{ess\,inf}}
\providecommand{\repolines}[3]{\href{https://github.com/scottnarmstrong/FPP-fluctuations/blob/963cdb40fa18cdf38e3c0b30d5dfa6d30d15770d/#1\#L#2}{#3}}
\providecommand{\smoothcite}[3]{(#3, #2)}
\providecommand{\smoothLatticeProof}{}
\providecommand{\smoothVarianceApplication}{}

\smoothpart{The random density, its passage times, and the time constant}
\label{smooth:sec:setting}

Throughout; \(|x|\) is the Euclidean norm of \(x=(x_1,x_2)\in\R^2\), and
\(B(z,r)\) and \(\bar B(z,r)\) are the open disk and the closed disk of
radius \(r\) about \(z\).

\smoothsubpart{The density}\label{smooth:subsec:density}

Let \(\omega\) be either Gaussian white noise on \(\R^2\) or a
homogeneous Poisson process on \(\R^2\) of intensity \(\lambda>0\).
Let \(\chi\colon\R^2\to\R\) be a smooth radial function that is not
identically zero and vanishes outside the closed unit disk. Put
\[
 Y(x)=(\chi*\omega)(x)=\int\chi(x-y)\,\omega(dy),\qquad x\in\R^2 .
\]
The integral has the following meaning. For the Poisson process,
\(Y(x)\) is the locally finite sum of \(\chi(x-p)\) over the points
\(p\) of \(\omega\). Gaussian white noise is a centered Gaussian family
\(\{\omega(\varphi):\varphi\in L^2(\R^2)\}\) with covariance
\(\E\,\omega(\varphi)\omega(\varphi')=\int\varphi\varphi'\), and for it
\(Y(x)=\omega\big(\chi(x-\cdot)\big)\). Thus \(Y\) is a centered
Gaussian field with covariance
\(\E Y(x)Y(x')=\int\chi(x-y)\chi(x'-y)\,dy\).
Fix \(0<a\le b<\infty\) and a smooth function \(\psi\) with values
in \([a,b]\). Its domain is \(\R\); except that for Poisson noise
and \(\chi\ge0\) we restrict \(\psi\) to \([0,\infty)\) throughout,
including when taking its infimum. The \textbf{density} is
\begin{equation}\label{smooth:eq:density}
 \rho(x)=\psi\big(Y(x)\big),\qquad x\in\R^2 .
\end{equation}
\smoothstep{Joint measurability of the convolution}
We give a version of the convolution for which locality and symmetry
hold for all points of the plane on each sample. In the Poisson case
take the locally finite counting measure with its vague topology.
In the Gaussian case use a random distribution \(W\), meaning a
random continuous linear functional on smooth compactly supported
test functions. Here is a construction from the given Gaussian
family.

Write \(i_s=\mathbf 1_{(0,s]}\) for \(s\ge0\) and
\(i_s=-\mathbf 1_{(s,0]}\) for \(s<0\). Put
\(H(s,t)=\omega(i_s\otimes i_t)\). On each compact square,
\(\E|H(z)-H(z')|^2\le C|z-z'|\) by the isometry and
\(\|i_s-i_{s'}\|_2^2=|s-s'|\). The Gaussian sixth moment is at most
\(15C^3|z-z'|^3\). Apply Kolmogorov's theorem on the squares
\([-j,j]^2\) for positive integers \(j\). With probability one the
continuous versions agree at all rational points of all overlaps,
hence everywhere on the overlaps. They give one continuous version
on the plane, which we set to zero on the exceptional event.
Use its mixed distributional derivative
\[
 W(\varphi)=\int_{\R^2}H(s,t)\,\partial_1\partial_2\varphi(s,t)\,ds\,dt .
\]
For each test function, \(W(\varphi)=\omega(\varphi)\) almost surely.
Indeed; in \(L^2\) the white noise isometry carries the integral of
\((i_s\otimes i_t)\partial_1\partial_2\varphi(s,t)\) to the displayed
integral, as seen first for Riemann sums. The integrand is continuous
in \(L^2\) with compact parameter support, and the sums for \(H\)
converge pathwise too. The deterministic integral equals \(\varphi\)
by applying \(\int i_s(u)g'(s)\,ds=-g(u)\) twice for compactly
supported smooth \(g\).

Use \(W\) for the counting measure in the Poisson case as well.
For fixed \(x\); the evaluation \(W\mapsto W(\chi(x-\cdot))\) is
Borel, using the weak topology on distributions in the Gaussian
case. In that topology the map \(H\mapsto\partial_1\partial_2 H\)
is continuous for locally uniform convergence of \(H\). For fixed
\(W\), the evaluation is smooth in \(x\) by differentiation of the
translated test function. Replacing \(x\) by its successive dyadic
roundings gives jointly Borel functions converging to the evaluation.
Use this version for \(Y\).

For a Borel set \(D\), the \textbf{noise in \(D\)} means the
\(\sigma\)-algebra generated in the Poisson case by the counts
on bounded Borel subsets of \(D\). In the Gaussian case it is
generated by \(W(\varphi)\) for smooth test functions \(\varphi\)
with compact support contained in \(D\). Disjoint sets give
independent noise. In the Gaussian case this follows from joint
Gaussianity and orthogonality of the test functions.
The value \(Y(x)\) is measurable with respect to the noise in
\(\bar B(x,1)\). Even tests supported in \(B(x,1)\) suffice,
by approximating \(\chi(z)\) by \(\chi((1+1/j)z)\) in the test
function topology. For any rigid motion \(F\), put
\((F_\# W)(\varphi)=W(\varphi\circ F)\). Radiality gives
\begin{equation}\label{smooth:eq:equivariance}
 (F_\# W)(\chi(Fx-\cdot))=W(\chi(x-\cdot)).
\end{equation}

\smoothstep{Continuity, stationarity, and finite range of dependence of the density}
We regard a continuous random function as a random element of
\(C(\R^2)\) with the topology of uniform convergence on compact sets.
Its Borel \(\sigma\)-algebra is generated by evaluation at rational
points. Indeed, on each closed disk about \(0\) of positive integer
radius the supremum of the absolute difference of two continuous
functions can be taken over the rational points in the disk.
These disks, polynomials with rational coefficients, and rational
tolerances give the topology a countable base by uniform polynomial
approximation. Conversely, each evaluation is continuous.
For \(D\subset\R^2\) put
\(\mathcal F_D=\sigma(\rho(x):x\in D)\). Any countable dense subset
of \(D\) generates the same \(\sigma\)-algebra by continuity.

We use three properties of \(\rho\).
\begin{description}
\item[(D1)] The sample functions of \(\rho\) are continuous, and
\(a\le\rho\le b\) for constants \(0<a\le b<\infty\).
\item[(D2)] The law of \(\rho\) is invariant under translations of the
plane.
\item[(D3)] If the sets \(A_1,\dots,A_k\subset\R^2\) lie at mutual
distances greater than \(2\), then the \(\sigma\)-algebras
\(\mathcal F_{A_1},\dots,\mathcal F_{A_k}\) are independent.
\end{description}
The density in \eqref{smooth:eq:density} has these properties. Property
(D1) holds because \(Y\) has continuous sample functions and \(\psi\)
is continuous with values in \([a,b]\). Rigid motions preserve
the law of the Poisson process and the Lebesgue measure in the
white noise covariance. Although the construction of \(H\) singles
out an origin and axes; the version built from \(W\) has the
finite-dimensional laws of \(\omega(\chi(x-\cdot))\), by the
almost sure identity for each test function. These laws determine
the law on \(C(\R^2)\) by the rational evaluations above.
Consequently \eqref{smooth:eq:equivariance} gives (D2) and
invariance under rotations and reflections.

For (D3) put
\[
 A_i^+=\{z\in\R^2:\operatorname{dist}(z,A_i)\le1\}.
\]
Because the \(A_i\) are at mutual distances greater than \(2\),
the closed sets \(A_i^+\) are pairwise disjoint. Each \(\mathcal F_{A_i}\)
is contained in the \(\sigma\)-algebra of the noise in \(A_i^+\).
Independence follows.
Theorems~\ref{smooth:thm:strict} and~\ref{smooth:thm:families} and
Proposition~\ref{smooth:prop:explicit} require no invariance under
rotations or reflections.

\smoothsubpart{Passage times}\label{smooth:subsec:passage}

A \textbf{path} in the plane is a continuous map
\(\gamma\colon[u,v]\to\R^2\). Its image \(C_\gamma=\gamma([u,v])\)
is the \textbf{curve} it traces. The path records the order and
multiplicity of visits. A \textbf{subpath} is the restriction
\(\gamma|_{[s,t]}\) to a subinterval. We call a path \textbf{rectifiable}
if its Euclidean length \(\ell(\gamma)\) is finite. The straight path
from \(x\) to \(y\) is \(t\mapsto (1-t)x+ty\) on \([0,1]\).

For points \(x,y\in\R^2\) define the \textbf{passage time} from
\(x\) to \(y\) by
\[
 T(x,y)=\inf_{\gamma\colon x\to y}\int_\gamma\rho\,d\ell ,
\]
where the infimum is over rectifiable paths \(\gamma\) from \(x\) to
\(y\) and \(d\ell\) is the element of arclength. We evaluate costs only on
rectifiable paths, even for densities that can vanish. The integral
counts each traversal. Property (D1) gives
\(a|x-y|\le T(x,y)\le b|x-y|\), so \(T\) is a metric.
When \(\rho\) has the form \eqref{smooth:eq:density}, we call \(T\) a
\textbf{smooth planar random metric}. Here “smooth” refers to the
density \(\rho\).

\smoothstep{Measurability of passage times}
For any bounded continuous density \(f\ge0\), write \(T_f\) for
the corresponding infimum. A fixed rectifiable path inside \(D\) has
cost measurable with respect to the evaluations of \(f\) on \(D\),
by Riemann sums in arclength. The cost of the straight path from \(x\) to \(y\),
\[
 |y-x|\int_0^1 f((1-t)x+ty)\,dt ,
\]
is jointly continuous in \(f,x,y\). A convergent sequence of
segments lies in a common compact set on which convergence of
the densities is uniform. Summing over the straight paths between
successive vertices gives continuity of the cost of a polygonal path
in the field and its vertices.

For any \(\delta>0\), subdivide a rectifiable path \(\gamma\) into subpaths so short
that \(f\) oscillates by at most \(\delta\) on the union of each
subpath's image and its chord. Uniform continuity on a compact
neighborhood of \(C_\gamma\) guarantees a finite subdivision.
Each chord is no longer than the corresponding subpath, so the
polygonal path costs at most \(\delta\ell(\gamma)\) more than the
original path. Perturb its interior vertices to rational
points at arbitrarily small additional cost. Thus \(T_f(x,y)\) is the
infimum over a countable family indexed by the finite lists of rational
interior vertices, including the empty list. Even when \(f\) can
vanish, \(T_f\) is jointly Borel in its three arguments. Adjoining
segments at the two ends gives
\[
 |T_f(x,y)-T_f(x',y')|\le \|f\|_\infty\big(|x-x'|+|y-y'|\big).
\]
Inside a closed rectangle the same approximation
works with vertices in a fixed countable dense subset of the rectangle,
by convexity. In both cases the endpoints are kept fixed.

\smoothsubpart{The time constant}\label{smooth:subsec:time-constant}

Write \(e_1=(1,0)\) and \(T_s=T(0,se_1)\) for \(s>0\). The triangle inequality
for \(T\) and (D2) give \(\E T_{s+t}\le\E T_s+\E T_t\). The
\textbf{time constant} is the limit
\[
 \mu=\lim_{s\to\infty}\frac{\E T_s}{s}\in[a,b],
\]
which equals \(\inf_{h>0}\E T_h/h\). Indeed; for \(s=kh+r\) with
\(k\) a nonnegative integer and \(0\le r<h\), subadditivity gives
\(\E T_s\le k\E T_h+bh\). Divide by \(s\), take the upper limit, and
then take the infimum over \(h\). Write
\[
 a_*=\essinf\rho(0)
\]
for the largest constant \(c\) such that \(\rho(0)\ge c\) almost
surely. Then \(a\le a_*\le\mu\); the second inequality is part of
Theorem~\ref{smooth:thm:strict}.

\smoothpart{When the time constant exceeds the density's essential infimum}
\label{smooth:sec:strict}

Theorem~\ref{smooth:thm:strict} holds for every random function
\(\rho\) on the plane with properties (D1)--(D3), whether or not
\(\rho\) has the form \eqref{smooth:eq:density}. The definitions of
\(T\), \(\mu\), and \(a_*\) above use only (D1) and (D2); we keep them
for such a function.

\begin{theorem}[Strict inequality between the time constant and the essential infimum]\label{smooth:thm:strict}
Let \(\rho\) be a random function on \(\R^2\) with properties
\textup{(D1)}--\textup{(D3)}, for some constants
\(0<a\le b<\infty\). Then \(\mu\ge a_*\).
If \(\rho(0)\) is not almost surely constant, then \(\mu>a_*\).
\end{theorem}

If \(\rho(0)\) is almost surely constant, then (D1) and (D2) make
\(\rho\) constant almost surely. Thus \(\mu=a_*\) exactly for the
constant densities. The choice of \(2\) in (D3) fixes the unit of length.
For dependence range \(D<\infty\), take \(c>0\) with \(2c\ge D\).
The field \(x\mapsto\rho(cx)\) satisfies (D3), has passage time
\(T(cx,cy)/c\) between \(x\) and \(y\), and has the same \(a_*\) and
\(\mu\).

\smoothsubpart{Direct proof by counting integer lists}\label{smooth:subsec:direct}

The proof gives an explicit lower bound on \(\mu-a_*\)
(ref.~\eqref{smooth:eq:explicit-gap}). For long paths we use
\(a_*\ge a>0\) to bound the cost of the excess length. For short
paths we count the possible lists of approximate heights at
successive vertical lines.

\begin{proof}[Proof of Theorem~\ref{smooth:thm:strict}]
\leavevmode\MakeLinkTarget*{smooth-direct-proof}%
Let \(\rho\) satisfy (D1)--(D3). By (D2),
\(\rho(q)\ge a_*\) almost surely for each \(q\in\mathbb Q^2\); so by (D1)
\begin{equation}\label{smooth:eq:floor}
 \rho\ge a_*\quad\text{everywhere, almost surely.}
\end{equation}
Hence \(T_s\ge a_*s\) for every \(s>0\), and \(\mu\ge a_*\). Assume
from now on that \(\rho(0)\) is not almost surely constant.

\smoothstep{Disks of high density}
Since \(\Prob\{\rho(0)>a_*\}>0\), there is \(u>0\) with
\(\Prob\{\rho(0)>a_*+u\}>0\). For \(0<t\le1/5\), let \(F_t\) be the
event that \(\rho\ge a_*+u\) throughout the closed disk of radius
\(2t\) about \(0\). By (D1), it suffices to require this at the
points of a countable dense subset of the disk; so \(F_t\) is an event,
and it is determined by the restriction of \(\rho\) to the disk.
As the disks shrink, the events \(F_{1/5},F_{1/6},\dots\) increase.
By (D1) the union of these events contains
\(\{\rho(0)>a_*+u\}\). Fix \(r\) among \(1/5,1/6,\dots\) with
\(\Prob(F_r)>0\) and put \(p=\Prob(F_r)\). Thus
\[
 0<r\le1/5<1/4,\qquad p>0 .
\]
For \(z\in\R^2\) write \(E(z)\) for the event that \(\rho\ge a_*+u\)
throughout the closed disk \(\bar B(z,2r)\). Like \(F_r\), it is an
event determined by the restriction of \(\rho\) to its disk. By (D2),
\(\Prob(E(z))=\Prob(F_r)=p\).

Fix \(\epsilon\in(0,1)\), to be chosen in \eqref{smooth:eq:choice-eps},
and an integer \(n\ge10\). Put \(m=\lfloor(n-1)/5\rfloor\), so that
\(n/10\le m\) and \(5m<n\).

\smoothstep{Step 1: a short path has small transverse variation}
Let \(\gamma=(\gamma_1,\gamma_2)\colon[0,1]\to\R^2\) be a rectifiable
path from \(0\) to \(ne_1\) of length \(\ell(\gamma)\le(1+\epsilon)n\).
For a partition \(0=t_0<\dots<t_M=1\); the vectors
\(\big(\gamma_1(t_i)-\gamma_1(t_{i-1}),\,|\gamma_2(t_i)-\gamma_2(t_{i-1})|\big)\)
have lengths with sum at most \(\ell(\gamma)\), and the vectors
themselves sum to \(\big(n,\sum_i|\gamma_2(t_i)-\gamma_2(t_{i-1})|\big)\).
The triangle inequality gives
\begin{equation}\label{smooth:eq:variation}
 \sum_{i=1}^M|\gamma_2(t_i)-\gamma_2(t_{i-1})|
 \le\sqrt{\ell(\gamma)^2-n^2}\le n\sqrt{2\epsilon+\epsilon^2}
 \le n\sqrt{3\epsilon} .
\end{equation}

\smoothstep{Step 2: the path determines a list of integers}
For \(1\le j\le m\) let \(\tau_j\) be the first time at which
\(\gamma_1=5j\). These times exist and increase with \(j\) by the
intermediate value theorem. Put \(\tau_0=0\) and
\(y_j=\gamma_2(\tau_j)\), so \(y_0=0\). Define integers
\(k_0,k_1,\dots,k_m\) by \(k_0=0\) and the rule
\[
 k_j=
 \begin{cases}
 k_{j-1},& \text{if }|y_j-rk_{j-1}|\le r,\\
 \text{an integer nearest to }y_j/r,& \text{otherwise.}
 \end{cases}
\]
Then \(|y_j-rk_j|\le r\) for every \(j\). We claim that
\begin{equation}\label{smooth:eq:budget}
 \sum_{j=1}^m|k_j-k_{j-1}|\le\frac2r\sum_{j=1}^m|y_j-y_{j-1}|
 \le\frac{2n\sqrt{3\epsilon}}{r}.
\end{equation}
The second inequality is \eqref{smooth:eq:variation}. For the first,
call \(j\) an \textbf{update} if \(k_j\ne k_{j-1}\).
Let \(i<j\) be the previous update or \(i=0\) if there is none.
Then \(k_{j-1}=k_i\), the
error \(|y_i-rk_i|\) is at most \(r/2\), and \(|y_j-rk_i|>r\). Write
\(w=|k_j-k_i|\ge1\). If \(w=1\), then
\(|y_j-y_i|\ge|y_j-rk_i|-|y_i-rk_i|>r/2\). If \(w\ge2\), then
\(|y_j-y_i|\ge rw-|y_j-rk_j|-|y_i-rk_i|\ge r(w-1)\ge rw/2\). In both
cases \(w\le(2/r)|y_j-y_i|\le(2/r)\sum_{i<h\le j}|y_h-y_{h-1}|\).
Summing over the updates proves the claim.

Let \(K=\lfloor2n\sqrt{3\epsilon}/r\rfloor\). We call an integer
list \((k_1,\dots,k_m)\) \textbf{admissible} if
\(\sum_j|k_j-k_{j-1}|\le K\) with \(k_0=0\).
Let \(\mathcal L\) be the set of admissible lists.
By \eqref{smooth:eq:budget} the list of \(\gamma\) belongs to
\(\mathcal L\). A list in \(\mathcal L\) is determined by its
increments \(k_j-k_{j-1}\), \(1\le j\le m\); and the absolute values of
the increments form a list of \(m\) nonnegative integers with sum at
most \(K\). There are \(\binom{m+K}{K}\) lists of \(m\) nonnegative
integers with sum at most \(K\); and such a list has at most \(K\)
nonzero entries, each of which can receive either sign. With the bound
\(\binom{m+K}{K}\le\big(e(m+K)/K\big)^K\); this count gives
\begin{equation}\label{smooth:eq:count}
 |\mathcal L|\le2^K\binom{m+K}{K}\le\exp\big(m\,g(K/m)\big),
 \qquad g(\theta)=\theta\log\frac{2e(1+\theta)}{\theta},
\end{equation}
with the right side read as \(1\) when \(K=0\). We have
\(K/m\le20\sqrt{3\epsilon}/r\). Since \(g\) is increasing on
\((0,\infty)\) and tends to zero at zero, we may choose
\(\epsilon\in(0,1)\) depending only on \(r\) and \(p\) such that
\begin{equation}\label{smooth:eq:choice-eps}
 g\big(20\sqrt{3\epsilon}/r\big)\le p/16,
 \qquad\text{and then}\qquad|\mathcal L|\le e^{pm/16}.
\end{equation}

\smoothstep{Step 3: high-density disks for every admissible list}
Each list \(k\in\mathcal L\) determines \(m\) disks of radius \(2r\)
with centers \(z_j=(5j,rk_j)\). We show that, with high probability,
every such list has at least \(pm/2\) disks on which
\(\rho\ge a_*+u\) throughout.

Fix \(k\in\mathcal L\) and let \(N(k)\) count the indices
\(1\le j\le m\) for which \(E(z_j)\) occurs.
The centers \(z_j\) are at least \(5\) apart, so the distance between
any two disks \(\bar B(z_j,2r)\) is at least \(5-4r>2\).
Each event \(E(z_j)\) has probability \(p\) by
(D2), and the events are independent by (D3). Thus \(N(k)\) is a binomial
variable with parameters \(m\) and \(p\). The Chernoff bound
\(\Prob\{N(k)\le(1-\xi)pm\}\le e^{-\xi^2pm/2}\), valid for
\(0<\xi<1\), gives with \(\xi=1/2\) that
\(\Prob\{N(k)<pm/2\}\le e^{-pm/8}\). Let \(G_n\) be the event that
\(N(k)\ge pm/2\) for every \(k\in\mathcal L\). By
\eqref{smooth:eq:choice-eps},
\begin{equation}\label{smooth:eq:good}
 \Prob(G_n^c)\le|\mathcal L|\,e^{-pm/8}\le e^{-pm/16}.
\end{equation}

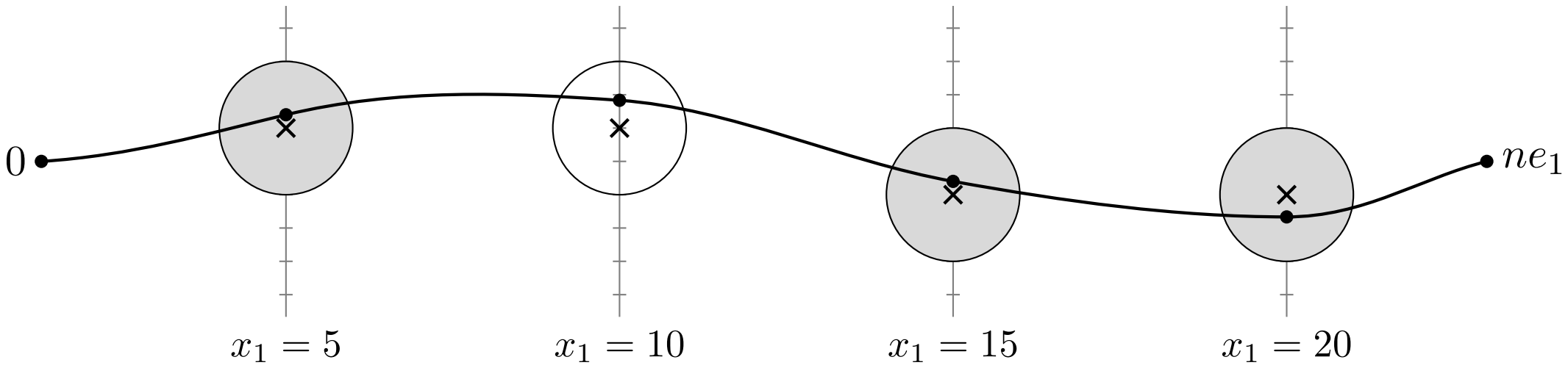
\begin{figure}[t]
\centering
\begin{tikzpicture}[x=1cm,y=1cm]
  \foreach \x/\lab in {2.2/5,5.2/10,8.2/15,11.2/20} {
    \draw[gray] (\x,-1.4) -- (\x,1.4);
    \node[below,font=\small] at (\x,-1.4) {\(x_1=\lab\)};
    \foreach \k in {-4,...,4} \draw[gray] (\x-0.06,0.3*\k) -- (\x+0.06,0.3*\k);
  }
  \filldraw[fill=gray!30,draw=black] (2.2,0.3) circle (0.6);
  \draw (5.2,0.3) circle (0.6);
  \filldraw[fill=gray!30,draw=black] (8.2,-0.3) circle (0.6);
  \filldraw[fill=gray!30,draw=black] (11.2,-0.3) circle (0.6);
  \draw[thick] (0,0) .. controls (0.8,0.05) and (1.5,0.25) .. (2.2,0.42)
     .. controls (3.2,0.66) and (4.2,0.62) .. (5.2,0.55)
     .. controls (6.2,0.48) and (7.2,0.0) .. (8.2,-0.18)
     .. controls (9.2,-0.36) and (10.2,-0.5) .. (11.2,-0.5)
     .. controls (11.9,-0.5) and (12.4,-0.15) .. (13,0);
  \foreach \x/\y in {2.2/0.42,5.2/0.55,8.2/-0.18,11.2/-0.5} \fill (\x,\y) circle (1.7pt);
  \foreach \x/\y in {2.2/0.3,5.2/0.3,8.2/-0.3,11.2/-0.3}
    \draw[thick] (\x-0.08,\y-0.08) -- (\x+0.08,\y+0.08) (\x-0.08,\y+0.08) -- (\x+0.08,\y-0.08);
  \fill (0,0) circle (1.7pt) node[left] {\(0\)};
  \fill (13,0) circle (1.7pt) node[right] {\(ne_1\)};
\end{tikzpicture}
\caption{The discretization in the proof of
Theorem~\ref{smooth:thm:strict}, not to scale. The path \(\gamma\)
from \(0\) to \(ne_1\) traces the solid curve \(C_\gamma\). Each
column \(x_1=5j\) has ticks at heights \(rk\) for integers \(k\).
The dot marks the first visit \(\gamma(\tau_j)\) to that column.
The cross marks the center \(z_j=(5j,rk_j)\), within \(r\) of the dot.
The disk of radius \(2r\) about \(z_j\) is shaded if \(\rho\ge a_*+u\)
throughout it. Before time \(\tau_j\) the path travels at least \(r\)
inside that disk.}
\label{smooth:fig:columns}
\end{figure}

\smoothstep{Step 4: the cost of every rectifiable path on the event \(G_n\)}
\leavevmode\MakeLinkTarget*{smooth-step-four}%
Suppose that \(G_n\) and \eqref{smooth:eq:floor} hold. Let
\(\gamma\) be a rectifiable path from \(0\) to \(ne_1\). If
\(\ell(\gamma)>(1+\epsilon)n\), then
\(\int_\gamma\rho\,d\ell\ge a_*(1+\epsilon)n\). Otherwise let \(k\) be the
list of \(\gamma\) from Step~2 and let \(j\) be an index for which
\(E(z_j)\) occurs. The point \(\gamma(\tau_j)=(5j,y_j)\) lies within
\(r\) of \(z_j\). The disk \(\bar B(z_j,2r)\) lies in the half-plane
\(\{x_1>4\}\), so the starting point \(\gamma(0)=0\) lies outside it.
Let \(\tau_j^-\) be the last time before \(\tau_j\) at
which \(\gamma\) is at distance at least \(2r\) from \(z_j\). The subpath
\(\gamma|_{[\tau_j^-,\tau_j]}\) stays in \(\bar B(z_j,2r)\) and joins a
point at distance \(2r\) from \(z_j\) to a point at distance at most
\(r\) from \(z_j\), so its length is at least \(r\). The disks for
different indices are disjoint, so the parameter intervals of these
subpaths are disjoint. Figure~\ref{smooth:fig:columns} shows the
construction. Since \(\rho-a_*\ge0\) everywhere and \(\rho-a_*\ge u\)
along each such subpath,
\[
 \int_\gamma\rho\,d\ell\ge a_*\ell(\gamma)+ur\,N(k)\ge a_*n+\frac{urpm}{2}.
\]
Taking the infimum over \(\gamma\) gives, almost surely on the event
\(G_n\),
\[
 T_n\ge a_*n+\min\Big(a_*\epsilon n,\ \frac{urpm}{2}\Big).
\]

\smoothstep{Step 5: the limit as \(n\to\infty\)}
Since \(T_n\ge a_*n\) almost surely,
\[
 \E T_n\ge a_*n+\Prob(G_n)\min\Big(a_*\epsilon n,\ \frac{urpm}{2}\Big).
\]
Divide by \(n\) and let \(n\to\infty\). By \eqref{smooth:eq:good},
\(\Prob(G_n)\to1\); and \(m/n\to1/5\). Therefore
\begin{equation}\label{smooth:eq:explicit-gap}
 \mu\ge a_*+\min\Big(a_*\epsilon,\ \frac{urp}{10}\Big)>a_* .
\end{equation}
Here \(u\), \(r\), and \(p\) are the constants of the disks of high
density; and \(\epsilon\) satisfies \eqref{smooth:eq:choice-eps}.
\end{proof}

\smoothLatticeProof

\smoothsubpart{The shifted density and its time constant}\label{smooth:subsec:shifted}
Put \(\sigma=(\rho-a_*)_+\), \(T'=T_\sigma\), and
\(\mu'=\lim_{s\to\infty}\E T'(0,se_1)/s\). The positive part defines
\(\sigma\) locally on every sample and agrees with \(\rho-a_*\) at
every point almost surely by \eqref{smooth:eq:floor}.
Thus \(0\le T'(x,y)\le(b-a_*)|x-y|\), and the same subadditivity
argument gives the limit. Almost surely every rectifiable path
\(\gamma\) from \(x\) to \(y\) satisfies
\begin{equation}\label{smooth:eq:split}
 \int_\gamma\rho\,d\ell
 =a_*\,\ell(\gamma)+\int_\gamma(\rho-a_*)\,d\ell
 \ge a_*|x-y|+T'(x,y).
\end{equation}
Hence \(T(x,y)\ge a_*|x-y|+T'(x,y)\) almost surely and
\(\mu\ge a_*+\mu'\). This bound proves strictness whenever \(\mu'>0\).
We obtained the lower bound by taking the infima of length and
shifted cost separately. For a trip from \(0\) to \(ne_1\), a detour
of length \(n+d\) beats the straight path precisely when it saves
more than \(a_*d\) in shifted cost. Corollary~\ref{smooth:cor:detour}
gives a lower bound on the excess length of paths with small
shifted cost.

\smoothstep{The zero-integral criterion for passage times}
\leavevmode\MakeLinkTarget*{smooth-zero-integral}%
A nonnegative random variable has mean zero exactly when it vanishes
almost surely. Theorem~\ref{smooth:thm:strict} extends this
zero-integral criterion to paths chosen after
observing the density.

Let \(f\) be a bounded nonnegative stationary random field on the plane
with continuous samples. Write \(\mu(c+f)\) for the time constant in
direction \(e_1\) at density \(c+f\). For \(c\ge0\) put
\[
 \mathcal I_c(f)=\mu(c+f)-c
 =\lim_{n\to\infty}\frac1n\,\E\inf_{\gamma\colon 0\to ne_1}
 \left\{\int_\gamma f\,d\ell+c\bigl(\ell(\gamma)-n\bigr)\right\}.
\]
Restricting the infimum to the straight path gives
\(\frac1n\E\int_0^n f(te_1)\,dt=\E f(0)\) by Fubini's theorem and
stationarity.
Allowing the path to depend on the field gives
\(0\le\mathcal I_c(f)\le\E f(0)\).

If \(c>0\) and \(f\) has finite range of dependence, then
\[
 \mathcal I_c(f)=0
 \quad\Longleftrightarrow\quad \E f(0)=0
 \quad\Longleftrightarrow\quad f(0)=0\ \text{almost surely}.
\]
When \(f(0)\) is nonconstant, Theorem~\ref{smooth:thm:strict}
gives \(\mu(c+f)>c+\essinf f(0)\ge c\). If \(f(0)=k\) almost surely,
stationarity and continuity give \(f\equiv k\) almost surely. Hence
\(\mathcal I_c(f)=k\).

Take \(f=\sigma\) and \(c=a_*\). Since \(a_*+\sigma=\rho\) almost
surely, \(\mathcal I_{a_*}(\sigma)=\mu-a_*\). Thus \(\mu>a_*\) exactly when
\(\Prob\{\sigma(0)>0\}>0\). Removing the charge for excess length
can destroy strict positivity. At intensity \(1/(8\pi)\),
Proposition~\ref{smooth:prop:sparse} gives
\[
 \mathcal I_{a_*}(\sigma)\ge2\cdot10^{-6},
 \qquad \mathcal I_0(\sigma)=\mu'=0 .
\]

\smoothstep{When the shifted density is everywhere positive}
Suppose that, almost surely, \(\rho>a_*\) at every point. Then
\((\rho-a_*)^2\) times the Euclidean metric is a continuous random
Riemannian metric on the plane. The eigenvalues are at most
\((b-a_*)^2\), so even the supremum of the largest eigenvalue on a
unit cube has every exponential moment. Stationarity and finite range
of dependence follow from (D2) and (D3). The Riemannian distance
equals \(T'\). To see this, recall that polygonal paths suffice to compute
\(T'\). Each can be reparametrized as a continuously differentiable
path with zero velocity at its vertices.
For a random Riemannian metric with these properties, the time constant
in every direction is positive
\smoothcite{LW}{Theorem~2.5}{T.~LaGatta and J.~Wehr, \emph{A shape theorem for Riemannian first-passage percolation}, J. Math. Phys. 51 (2010), 053502, arXiv:0907.2228}.
The time constant of that theorem in the direction \(e_1\) is the limit
of \(T'(0,te_1)/t\) as \(t\to\infty\), almost surely and in \(L^1\); so
it equals \(\mu'\). Hence \(\mu'>0\), and in this case the strict
inequality follows from that theorem.

The pointwise positive definiteness in that theorem matters.
Consider Poisson noise with \(\chi\ge0\) and \(\psi\) nondecreasing.
The unit disk about \(0\) is empty with positive probability. Thus
\(a_*=\psi(0)\), and the shifted density vanishes throughout
every region at distance greater than one from the process.

\smoothstep{The one-arm condition of Dewan and Gayet}
We use the published version of
\smoothcite{DG}{Theorems~2.1 and~2.2}{V.~Dewan and D.~Gayet, \emph{First passage percolation for weakly correlated fields}, ALEA Lat. Am. J. Probab. Math. Stat. 21 (2024), 345--367}.
For \(0<r<R\), write
\[
 T'(A_{r,R})=\inf_{\substack{|x|=r\\ |y|=R}} T'(x,y),
 \qquad T'(A_R)=T'(A_{1,R})\quad(R>1).
\]
Here and below both circles are centered at \(0\) unless specified
otherwise. The following verifies the hypotheses for the shifted
density, using the numbering of the published article.

\begin{itemize}
\item The moment bound (2) follows from the straight path.
The countable polygonal infimum gives measurability of \(T'\) with
respect to the path costs and the same infimum as over piecewise
continuously differentiable paths. For shell measurability (4);
\(T'\) is Lipschitz in the endpoints, so countable dense subsets of
the two circles suffice. Thus \(T'(A_{r,R})\) is measurable with
respect to the evaluations of the pseudometric \(T'\).
\item The independence required in (6) concerns the costs of paths
contained in each of two sets. For a set \(D\) those costs generate
a sub-\(\sigma\)-algebra of \(\mathcal F_D\). For sets at distance
greater than \(Q\ge2\); (D3) gives independence for all events in
these two \(\sigma\)-algebras, irrespective of the diameters of the
sets. In particular the error for decreasing events is zero, within
the required \(Q^{-19}\) for diameters at most \(2Q^\alpha\) with
any \(\alpha>1\). An unrestricted distance between points in \(D\)
can depend on the field outside \(D\).
\item Stationarity in (1) follows from (D2). We verify ergodicity
below. The map from the field to \(T'\) commutes with translations,
so ergodicity of the field passes to \(T'\).
\end{itemize}
The remaining hypothesis for positivity in the plane is the
\textbf{one-arm condition} (condition (5) of Dewan and Gayet).
It requires \(\eta>1/4\) and \(R_0>1\) such that
\begin{equation}\label{smooth:eq:one-arm}
 \Prob\{T'(A_R)=0\}\le R^{-1-\eta}\qquad\text{for all }R\ge R_0 .
\end{equation}
Under (1) and (2) alone; Theorem~2.1 gives an almost sure and
\(L^1\) limit of \(T'(0,nv)/n\) for each fixed \(v\), deterministic
and equal to \(\mu'\) for \(v=e_1\). With (4)--(6), Theorem~2.2 makes
the limit positive for every \(v\ne0\).

For ergodicity, let \(v\ne0\) and let \(E\) be an event of the field
invariant up to null sets under translation by \(v\). The events
determined by the restriction to a bounded set form a generating
algebra. Events approximable in probability by this algebra form a
\(\sigma\)-algebra. Indeed; approximation is preserved by complements
and finite unions, and a countable union can first be truncated to a
finite union with arbitrarily small error in probability. Given
\(\epsilon>0\), choose a bounded set \(K\) and an event
\(E'\in\mathcal F_K\) with \(\Prob(E\triangle E')<\epsilon\).
For a positive integer
\(n\), let \(E'_n\) be the event \(E'\) for the translated function
\(x\mapsto\rho(x+nv)\) in place of \(\rho\). It is determined by the
restriction of \(\rho\) to \(K+nv\). By (D2) and the invariance of
\(E\), \(\Prob(E'_n)=\Prob(E')\) and
\(\Prob(E\triangle E'_n)<\epsilon\). When \(n\) is large, the sets
\(K\) and \(K+nv\) are at distance greater than \(2\); so \(E'\) and
\(E'_n\) are independent by (D3), and
\(\Prob(E'\cap E'_n)=\Prob(E')^2\). Since
\(|\Prob(E)-\Prob(E'\cap E'_n)|<2\epsilon\) and
\(|\Prob(E')^2-\Prob(E)^2|<2\epsilon\), the triangle inequality gives
\(|\Prob(E)-\Prob(E)^2|<4\epsilon\) for every \(\epsilon>0\). Hence
\(\Prob(E)\) is zero or one.

Thus the theorem of Dewan and Gayet gives \(\mu'>0\), and with it the
strict inequality, for every density with properties (D1)--(D3) that
satisfies \eqref{smooth:eq:one-arm}.

Suppose, in particular, that almost surely \(\rho>a_*\) at every
point. Then \(\rho-a_*\) has a positive minimum on the closed annulus
between the unit circle and the circle of radius \(R\). Every path
joining the two circles has a subpath of length at least \(R-1\) in
that annulus. Thus \(T'(A_R)\) is at least \(R-1\) times this
minimum, so the probability in \eqref{smooth:eq:one-arm} is zero.
The theorem of Dewan and Gayet therefore covers this case as well.
Proposition~\ref{smooth:prop:explicit} gives a
density that takes the value \(a_*\) and satisfies
\eqref{smooth:eq:one-arm} by \eqref{smooth:eq:one-arm-explicit}.

\smoothsubpart{Shifted cost and path length}

Adding a charge per unit length allows us to compare paths of
nearly minimal shifted cost. We first identify the limiting cost
for each fixed charge.

\begin{lemma}[Adding a constant to the shifted density]\label{smooth:lem:shift-limit}
Assume \textup{(D1)}--\textup{(D3)}. For \(t\ge0\) put
\(C_n(t)=T_{t+\sigma}(0,ne_1)\) and let \(m(t)\) denote the time
constant for \(t+\sigma\). For each fixed \(t\),
\[
 \frac{C_n(t)}n\longrightarrow m(t)
 =\lim_{n\to\infty}\frac{\E C_n(t)}n
 \quad\text{almost surely and in }L^1 .
\]
In particular \(m(0)=\mu'\) and \(m(a_*)=\mu\).
\end{lemma}

\begin{proof}
The map \(\rho\mapsto t+(\rho-a_*)_+\) commutes with translations,
so the new field inherits stationarity and ergodicity. The new field is
continuous on each segment and bounded by \(t+b-a_*\).
By Lemma~3.1 of Dewan and Gayet the associated pseudometric is
measurable and satisfies conditions (1) and (2). The polygonal
approximation above identifies it with \(T_{t+\sigma}\), so their
ergodic limit applies
\smoothcite{DG}{Lemma~3.1 and Theorem~2.1}{Dewan and Gayet}.
The two identities follow from \eqref{smooth:eq:floor}.
\end{proof}

\begin{corollary}[Length of paths with small shifted cost]\label{smooth:cor:detour}
Assume \textup{(D1)}--\textup{(D3)} and that \(\rho(0)\) is not
almost surely constant. Take \(u,r,p,\epsilon\) from the
\hyperlink{smooth-direct-proof}{direct proof} of
Theorem~\ref{smooth:thm:strict}.
For each integer \(n\ge10\) the following implication holds with
probability at least \(1-e^{-pn/160}\) simultaneously for all
rectifiable paths \(\gamma\) from \(0\) to \(ne_1\).
\begin{equation}\label{smooth:eq:detour}
 \int_\gamma \sigma\,d\ell < \frac{urp}{20}\,n
 \quad\Longrightarrow\quad \ell(\gamma)>(1+\epsilon)n .
\end{equation}
If \(\mu'=0\), then almost surely every sequence of such paths
with shifted cost \(T'(0,ne_1)+o(n)\) satisfies the length bound
for all sufficiently large \(n\). For every \(t\ge0\) the time
constant of \(t+\sigma\) satisfies
\begin{equation}\label{smooth:eq:baseline}
 m(t)\ge t+\min\left\{\frac{urp}{10},\ \mu'+t\epsilon\right\}.
\end{equation}
\end{corollary}

\begin{proof}
Write \(J=\lfloor(n-1)/5\rfloor\ge n/10\) for the number of vertical
lines used in \hyperlink{smooth-step-four}{Step~4} of the direct
proof. On \(G_n\) that step gives shifted cost at
least \(urpJ/2\) for every path of length at most \((1+\epsilon)n\).
This estimate proves
\eqref{smooth:eq:detour} with the probability bound from
\eqref{smooth:eq:good}. The exceptional probabilities are summable.
Almost surely \(G_n\) holds eventually and
\(T'(0,ne_1)/n\to\mu'\) by Lemma~\ref{smooth:lem:shift-limit}.
When \(\mu'=0\), every sequence in the assertion therefore has shifted
cost \(o(n)\) on that same event. The length bound follows from
\eqref{smooth:eq:detour} even if no path attains the infimum.

Fix \(t\ge0\). A path of length at most \((1+\epsilon)n\) pays at
least \(tn+urpJ/2\) for \(t+\sigma\) on \(G_n\). Every longer path
pays at least \(t(1+\epsilon)n+T'(0,ne_1)\). Hence on \(G_n\)
\[
 \frac{C_n(t)}{n}
 \ge t+\min\left\{\frac{urpJ}{2n},\
                  t\epsilon+\frac{T'(0,ne_1)}{n}\right\}.
\]
Let \(n\to\infty\). Since \(J/n\to1/5\), the almost sure limits
in Lemma~\ref{smooth:lem:shift-limit} at \(t\) and at zero give
\eqref{smooth:eq:baseline}.
\end{proof}

The right derivative of \(m\) at zero measures how much length
a path needs to achieve nearly minimal shifted cost. We call a
sequence of rectifiable paths \(\gamma_n\) from \(0\) to \(ne_1\)
\textbf{nearly optimal} for \(\sigma\) if
\(\int_{\gamma_n}\sigma\,d\ell=T'(0,ne_1)+o(n)\).

\begin{theorem}[Least asymptotic length of nearly optimal paths]\label{smooth:thm:length}
Assume \textup{(D1)}--\textup{(D3)} and that \(\rho(0)\) is not
almost surely constant. Let \(m(t)\) be the time constant of
\(\sigma+t\) for \(t\ge0\). Almost surely
\begin{equation}\label{smooth:eq:length-slope}
 m'_+(0)=\lim_{t\downarrow0}\frac{m(t)-m(0)}{t}
   =\min_{(\gamma_n)}\liminf_{n\to\infty}\frac{\ell(\gamma_n)}n ,
\end{equation}
where the minimum runs over sequences nearly optimal for \(\sigma\).
This least asymptotic length per unit displacement may be infinite.
There is a nearly optimal sequence for which
\(\ell(\gamma_n)/n\to m'_+(0)\).
\end{theorem}

\begin{proof}
For each \(n\), \(C_n(t)\) is concave in
\(t\) as an infimum of affine costs.
Consequently \(m(t)=\inf_{n\ge1}\E C_n(t)/n\) is concave.
Testing a fixed path with shifted cost arbitrarily close to
\(C_n(0)\) gives \(C_n(t)\downarrow C_n(0)\) as \(t\downarrow0\).
Bounded convergence for
fixed \(n\), followed by the infimum over \(n\), gives
\(m(t)\downarrow m(0)=\mu'\). Hence for \(t_j=1/j\),
\[
 d_j=\frac{m(t_j)-m(0)}{t_j}\ \uparrow\ m'_+(0).
\]
Apply Lemma~\ref{smooth:lem:shift-limit} at the countably many
values \(0,t_1,t_2,\ldots\). Work on the event of probability one
where all the corresponding limits hold.
Testing any sequence in \eqref{smooth:eq:length-slope} gives
\(C_n(t_j)\le C_n(0)+o(n)+t_j\ell(\gamma_n)\). Thus the lower limit
of the normalized lengths is at least \(d_j\) for every \(j\).

Conversely, for each \(j,n\) choose the first polygonal path in a fixed
enumeration with \((t_j+\sigma)\)-cost less than \(C_n(t_j)+1\).
Write it as \(\gamma_{j,n}\). Its shifted cost is between \(C_n(0)\)
and \(C_n(t_j)+1\), and
\[
 t_j\ell(\gamma_{j,n})\le C_n(t_j)+1-C_n(0).
\]
Choose strictly increasing integers \(N_j\) so that for every
\(n\ge N_j\) the shifted cost divided by \(n\) is at most
\(m(t_j)+1/j\) and the length divided by \(n\) is at most \(d_j+1/j\).
Take the first qualifying index at each step. Each selected index \(N_j\)
is measurable because the tests involve only countably many inequalities.
Use \(\gamma_{j,n}\) for \(N_j\le n<N_{j+1}\) and a segment for
\(n<N_1\). The shifted cost divided by \(n\) tends to \(m(0)\).
The length bound and the preceding lower limit give convergence to
\(m'_+(0)\), including when the normalized lengths tend to infinity
for every nearly optimal sequence.
\end{proof}

Suppose \(m(0)=\mu'=0\). By \eqref{smooth:eq:baseline} we have
\(m(t)\ge(1+\epsilon)t\) for \(0<t\le urp/(10\epsilon)\).
It follows that \(m'_+(0)\ge1+\epsilon\).
Under the same assumption, \eqref{smooth:eq:split} alone
yields only \(\mu\ge a_*\). Taking \(t=a_*\) in
\eqref{smooth:eq:baseline} gives the strict inequality for
\(m(a_*)=\mu\). For the relation between adding a constant to edge
weights and the lengths of nearly optimal lattice paths, see
\smoothcite{KRS}{Theorem~2.11(ii) and Remark~2.13}{A.~Krishnan, F.~Rassoul-Agha, and T.~Sepp\"al\"ainen, \emph{Geodesic length and shifted weights in first-passage percolation}, Commun. Amer. Math. Soc. 3 (2023), 209--289}.

\smoothsubpart{Crossings of regions of low density}
We will use the following implication without assuming the existence
of a path of zero cost. For \(\epsilon>0\) put
\(L_\epsilon=\{x:\rho(x)<a_*+\epsilon\}\). For every \(R>1\) and
\(\epsilon>0\); almost surely,
\begin{equation}\label{smooth:eq:level}
 T'(A_R)=0\quad\Longrightarrow\quad
 \text{a rectifiable path in \(L_\epsilon\) joins the circles of radii \(1\) and \(R\).}
\end{equation}
The crossing event on the right is measurable. The image of any such
path is compact, so \(\rho\) stays a positive margin below the threshold
there. We can approximate the path within \(L_\epsilon\) by a polygonal
path with rational interior vertices and endpoints in fixed countable
dense subsets of the circles. For each such polygonal path the maximum
of \(\rho\) along it is measurable by continuity.

To prove the implication, fix a sample for which \(\rho\ge a_*\)
everywhere and suppose no rectifiable path in \(L_\epsilon\) joins
the circles. Since \(\rho\) is uniformly continuous on \(\bar B(0,R+1)\), there is
\(\delta\) with \(0<\delta<\min\big(1,(R-1)/2\big)\) such that
\(|\rho(x)-\rho(y)|\le\epsilon/2\) for all \(x\) and \(y\) in that disk
with \(|x-y|\le\delta\). Let \(\gamma\) be any rectifiable path
from the unit circle to the circle of radius \(R\). Stop it when
it first reaches the outer circle. The resulting subpath \(\gamma_0\)
stays in \(\bar B(0,R)\) by continuity.
By assumption there is a point \(z\in C_{\gamma_0}\) with
\(\rho(z)\ge a_*+\epsilon\). Thus \(|z|\le R\) and
\(\bar B(z,\delta)\subset\bar B(0,R+1)\). Our choice of \(\delta\)
gives \(\rho-a_*\ge\epsilon/2\) on \(\bar B(z,\delta)\). The endpoints of
\(\gamma_0\) are at distance at least \(R-1>2\delta\) from each other.
Thus one of them lies outside \(\bar B(z,\delta)\), and \(\gamma_0\) has
a subpath of length at least \(\delta\) inside \(\bar B(z,\delta)\). Hence
\(\int_\gamma(\rho-a_*)\,d\ell\ge\epsilon\delta/2\). The number
\(\delta\) does not depend on \(\gamma\), so
\(T'(A_R)\ge\epsilon\delta/2>0\).

\begin{lemma}[Separation of opposite sides of a rectangle]\label{smooth:lem:rectangle}
In a closed rectangle let \(a\) be a left-to-right path and \(b\)
a bottom-to-top path. Their curves intersect
(\(C_a\cap C_b\ne\varnothing\)). Neither path needs to be rectifiable.
If a closed subset \(K\) of
the rectangle has no connected component meeting both vertical
sides, its complement in the rectangle has a polygonal path from
bottom to top. The same statements hold with the axes interchanged.
\end{lemma}

\begin{proof}
Normalize the rectangle to the unit square and parametrize both
paths on \([0,1]\). Put
\[
 F(u,v)=\big(a_1(u)-b_1(v),\,b_2(v)-a_2(u)\big).
\]
Each coordinate of \(F\) is nonpositive on the face where the
corresponding input coordinate is zero and nonnegative on the
opposite face. Let \(P\) clip each coordinate to \([0,1]\).
Brouwer's fixed point theorem gives \(z=P(z-F(z))\) for some
\(z\) in the square. In the interior of each coordinate interval
the fixed point equation forces the corresponding component of
\(F\) to vanish. At either endpoint the sign condition forces
the same conclusion. Thus \(F(z)=0\). Writing \(z=(u,v)\), we get
\(a(u)=b(v)\in C_a\cap C_b\).

For the second assertion suppose there is no vertical polygonal
path in the complement. At each dyadic mesh, call a closed grid
cell \textbf{blocked} if it meets \(K\). Declare an unblocked cell \textbf{reachable}
if a chain of unblocked cells sharing successive sides joins it
to the bottom row. If a top cell were reachable, we could join the
centers along the chain and extend the path to the bottom and top
sides. This would give the missing polygonal path.

Add a reachable row below the grid and an unreachable row above.
Keep the shared edges between reachable and unreachable cells.
Around each interior vertex the status changes an even number of
times, so the vertex has even degree. Along either vertical side
we go from a reachable cell to an unreachable one. The status
therefore changes an odd number of times. These changes mark
exactly the vertices of degree one on that side. There are no
edges on the outer top or bottom.
Because each component has an even number of vertices of odd degree,
some component must join the two vertical sides. Along an edge path
between those sides, the unreachable cell incident to each edge belongs to
the original grid and is blocked. Otherwise it would be reachable
across the edge. Successive blocked cells touch at least at a corner.

The union of blocked cells thus has a component meeting both
vertical sides at each mesh. These unions decrease to \(K\) as the
mesh tends to zero. Each has only finitely many components, and
each spanning component lies in a spanning component at the preceding
mesh. Choose a nested sequence by retaining at each level a component
with descendants at arbitrarily fine meshes. The intersection of
these nested compact connected sets is connected and meets both
vertical sides. This conclusion contradicts the hypothesis on \(K\).
\end{proof}

\smoothsubpart{How Poisson intensity affects the shifted time constant}
Let \(\rho\) be given by \eqref{smooth:eq:density} for Poisson noise
of intensity \(\lambda>0\), with \(\chi\ge0\) and \(\psi\)
nondecreasing and nonconstant on \([0,\infty)\). Let \(V_r\) be the
open set of points at distance greater than \(r\) from the process.
Let \(s_\chi=\max\{|z|:z\in\operatorname{supp}\chi\}\) be the
radius of the support. Then \(0<s_\chi\le1\). The essential
infimum is \(a_*=\psi(0)\), and \(\sigma=0\) on \(V_{s_\chi}\). The variable
\(\rho(0)\) is nonconstant. Indeed; the unit disk can be empty, and
there is a disk on which \(\chi\) has a positive lower bound. With
positive probability the reflected disk contains enough points to
make \(\psi(Y(0))>\psi(0)\).

Write \(\lambda_c\) for the critical intensity for percolation of
the union of the closed unit disks. Let \(y_*\) be the largest
\(y\ge0\) with \(\psi(y)=\psi(0)\) and put
\[
 r_*=\sup\big(\{r\in(0,s_\chi):\chi>y_*\text{ on }\bar B(0,r)\}\cup\{0\}\big).
\]
If a point of the process lies at distance less than \(r_*\) from
\(x\), then \(\sigma(x)>0\). The radius \(s_\chi\) bounds the distance over which
any one point can affect the density.
We use the planar Boolean percolation estimates of Ahlberg, Tassion,
and Teixeira
\smoothcite{ATT}{Theorems~1.1 and~1.2}{D.~Ahlberg, V.~Tassion, and A.~Teixeira, \emph{Sharpness of the phase transition for continuum percolation in \(\mathbb{R}^2\)}, Probab. Theory Related Fields 172 (2018), 525--581, arXiv:1605.05926}.
Unit radii satisfy their moment hypotheses.

\begin{theorem}[The shifted time constant for Poisson noise]\label{smooth:thm:poisson}
Under the preceding assumptions, \(\mu>a_*\) at every positive
intensity. The following conclusions hold.
\begin{description}
\item[\textup{(i)}] If \(0<\lambda s_\chi^2\le\lambda_c\); then \(\mu'=0\)
and for some \(c>0\),
\begin{equation}\label{smooth:eq:one-arm-lower}
 \Prob\{T'(A_R)=0\}\ge c/R\qquad(R\ge2).
\end{equation}
In particular, \eqref{smooth:eq:one-arm} fails.
\item[\textup{(ii)}] If \(\lambda r_*^2>\lambda_c\), then
\(\Prob\{T'(A_R)=0\}\le Ce^{-R/C}\) for some \(C>0\) and every \(R>1\).
Consequently \eqref{smooth:eq:one-arm} holds and \(\mu'>0\).
\end{description}
If \(\chi>0\) on \(B(0,s_\chi)\) and \(\psi(y)>\psi(0)\) for
every \(y>0\), then \(r_*=s_\chi\). For \(r_*=s_\chi\) the three
conditions \(\mu'>0\), \eqref{smooth:eq:one-arm}, and
\(\lambda s_\chi^2>\lambda_c\) are equivalent.
\end{theorem}

\begin{proof}
Theorem~\ref{smooth:thm:strict} gives \(\mu>a_*\).
For (i), first take \(\lambda s_\chi^2=\lambda_c\).
The dilation \(x\mapsto x/s_\chi\) sends the process to one of
intensity \(\lambda s_\chi^2\) and the disks of radius \(s_\chi\)
to unit disks. For each integer \(n\ge2\), the rectangle
\[
 [0,2n]\times[-n/2,n/2]
\]
has a left-to-right crossing in \(V_{s_\chi}\) with probability at
least \(c_0>0\) independent of \(n\). Indeed; if there is no such
crossing, Lemma~\ref{smooth:lem:rectangle} gives a connected
closed occupied set joining the bottom to the top. Only finitely many
disks meet the rectangle almost surely, so each occupied component
is a connected finite union of clipped disks and is path connected.
Thus there is a vertical occupied path. Conversely such a path blocks
every horizontal vacant crossing. After dilation and a rigid motion
the occupied crossing is horizontal in a rectangle of width
\(n/s_\chi\) and height \(2n/s_\chi\). The probability of this
occupied crossing is at most
\(1-c_0\) by the critical crossing estimate of Ahlberg, Tassion, and Teixeira
\smoothcite{ATT}{(1.6), with aspect ratio \(1/2\)}{the work cited above}.
Thinning the Poisson process only enlarges \(V_{s_\chi}\), so the
probability of a horizontal vacant crossing of the original rectangle
remains at least \(c_0\) at every smaller positive intensity.

Because \(V_{s_\chi}\) is open and the rectangle is convex, we may
choose a polygonal vacant crossing. It has zero shifted cost, starts
within \(n/2\) of \(0\), and ends at least \(2n\) away. Thus
\[
 \Prob\{T'(A_{n,2n})=0\}\ge c_0 .
\]
The vanishing criterion of Gou\'er\'e and Th\'eret, in the form for
random pseudometrics in
\smoothcite{DG}{Theorem~2.4}{Dewan and Gayet},
now gives \(\mu'=0\). Indeed, we verified ergodicity and shell
measurability above. The radial kernel gives isotropy, the segment
bound gives a deterministic Lipschitz constant, and the display
gives the required positive upper limit of crossing probabilities.
This argument includes criticality. At \(\lambda s_\chi^2=\lambda_c\)
the vacant set \(V_{s_\chi}\) almost surely has no unbounded component
\smoothcite{ATT}{Theorem~1.1}{Ahlberg, Tassion, and Teixeira}.

To get \eqref{smooth:eq:one-arm-lower}, take \(n=\lceil R\rceil\).
The left endpoint of the crossing is within \(1/2\) of one of the
\(n+1\) points \((0,-n/2+j)\), \(0\le j\le n\). The right endpoint
is at least \(2n\) from that point. Hence for one of those centers
there is a zero-cost crossing between the circles of radii \(1\)
and \(R\). Translation invariance and the union bound give
\[
 c_0\le(n+1)\Prob\{T'(A_R)=0\}\le 2R\Prob\{T'(A_R)=0\}.
\]
For \(\lambda s_\chi^2<\lambda_c\) we get a uniform lower bound in
\(R\) because \(0\) belongs to an unbounded component of \(V_{s_\chi}\)
with positive probability (Theorem~1.2 of the same work after rescaling).

For (ii), suppose \(\lambda r_*^2>\lambda_c\). Choose \(r<r_*\)
with \(\lambda r^2>\lambda_c\). Because \(\chi>y_*\) on
\(\bar B(0,r)\), its minimum \(m\) there exceeds \(y_*\).
Thus \(\epsilon=\psi(m)-\psi(0)\) is positive. We claim
\(L_\epsilon\subset V_r\). For \(x\) in
\(L_\epsilon\) we have \(\psi(Y(x))<\psi(m)\). Since \(\psi\) is
nondecreasing, \(Y(x)<m\). A point \(p\) of \(\omega\)
with \(|x-p|\le r\) would give \(Y(x)\ge\chi(x-p)\ge m\) because
\(\chi\ge0\). Hence \(x\in V_r\). By \eqref{smooth:eq:level},
almost surely on \(\{T'(A_R)=0\}\) a path in \(V_r\) joins the
unit circle to the circle of radius \(R\).

To reach the origin, remove the points of \(\omega\) in
\(\bar B(0,1+r)\). Write \(\tilde\omega\) for the remaining process
and \(\tilde T'(A_R)\) for its passage time with the same \(a_*\).
Because \(\chi\ge0\), removing points cannot increase \(Y\).
Since \(\psi\) is nondecreasing, \(\rho\) cannot increase either.
Thus \(\tilde T'(A_R)\le T'(A_R)\).

The event \(N\) that \(\bar B(0,1+r)\) is empty has probability
\(e^{-\lambda\pi(1+r)^2}\). The event \(\{\tilde T'(A_R)=0\}\)
depends only on points outside the disk, so it is independent of
\(N\). On \(N\), \(\tilde\omega=\omega\) and
\(\bar B(0,1)\) lies in \(V_r\). On the intersection, \(T'(A_R)=0\).
Almost surely we can then extend the path in \(V_r\) by joining
its endpoint \(x\) on the unit circle to \(0\) by a segment.
Let \(q(R)\) be the probability that a path in \(V_r\) joins \(0\)
to the circle of radius \(R\). Then
\[
 \Prob(N)\,\Prob\{T'(A_R)=0\}
 \le\Prob(N)\,\Prob\{\tilde T'(A_R)=0\}
 =\Prob\big(N\cap\{\tilde T'(A_R)=0\}\big)
 \le q(R).
\]
The map \(x\mapsto x/r\) carries \(\omega\) to a Poisson process of
intensity \(\lambda r^2\), the set \(V_r\) to the set \(V_1\) of that
process, and the circle of radius \(R\) to the circle of radius
\(R/r>1\). Since \(\lambda r^2>\lambda_c\), the exponential
estimate for vacant connections applies
\smoothcite{ATT}{Theorem~1.2(ii) and Section~7.2}{Ahlberg, Tassion, and Teixeira}.
The proof there bounds the probability of reaching supremum norm
\(Lj\) by \(C e^{-j/C}\) for a fixed \(L>0\) and integers \(j\ge1\).
A path from \(0\) to the Euclidean circle of radius \(R/r\) reaches
supremum norm at least \(R/(\sqrt2\,r)\). Take
\(j=\lfloor R/(\sqrt2\,rL)\rfloor\). Decreasing \(c>0\) to absorb
the rounding and to include \(j=0\) gives
\(q(R)\le c^{-1}e^{-cR/r}\) for every \(R>1\). Therefore
\[
 \Prob\{T'(A_R)=0\}\le c^{-1}e^{\lambda\pi(1+r)^2}e^{-cR/r}
 \qquad\text{for all }R>1 .
\]
This exponential bound implies \eqref{smooth:eq:one-arm}.
The positivity theorem of Dewan and Gayet now gives \(\mu'>0\),
completing (ii). The equivalences follow by taking \(r_*=s_\chi\).
\end{proof}

When \(r_*<s_\chi\), these estimates alone leave open only the
range \(\lambda s_\chi^2>\lambda_c\) with
\(\lambda r_*^2\le\lambda_c\).

\smoothsubpart{The shifted time constant for white noise}
\leavevmode\MakeLinkTarget*{smooth-gaussian-comparison}%
Consider a density of the form \eqref{smooth:eq:density} driven by
white noise with \(\chi\ge0\) and \(\psi\) nondecreasing and
nonconstant. A comparison
with the Gaussian sign model of Dewan and Gayet determines whether
\(\mu'>0\)
\smoothcite{DG}{Theorem~3.16}{Dewan and Gayet}.
That theorem concerns a centered Gaussian field \(f\) on the plane and
a number \(\beta>21\). The covariance \(\E f(x)f(y)\) is a function of
\(x-y\) that equals one at the origin and is three times continuously
differentiable, radial, nonnegative, and bounded together with its
derivatives up to order three by a multiple of \(|x-y|^{-\beta}\).
For \(p\in\R\) let \(\sigma_p\) be the function that equals one where
\(f+p>0\) and zero elsewhere. The theorem states that the time constant
of the density \(\sigma_p\) is positive exactly when \(p>0\). Write
\(\|\chi\|_2\) for the \(L^2\) norm of \(\chi\). The field
\(f=Y/\|\chi\|_2\) satisfies these conditions: its covariance
\(\int\chi(x-z)\chi(y-z)\,dz/\|\chi\|_2^2\) is a smooth, radial, and
nonnegative function of \(x-y\) that vanishes when \(|x-y|>2\). Since
\(Y(0)\) is a centered Gaussian variable of positive variance and
\(\psi\) is continuous, \(a_*=\inf\psi\). Suppose first that
\(\psi(t)>a_*\) for some \(t<0\). Since \(\psi\) is nondecreasing,
\(\rho-a_*\ge(\psi(t)-a_*)\,\sigma_p\) with \(p=-t/\|\chi\|_2>0\).
Hence \(T'\) is at least \(\psi(t)-a_*\) times the passage time of
\(\sigma_p\). Thus \(\mu'>0\), and the strict inequality follows from
that theorem. In the other case \(\psi=a_*\) on \((-\infty,0]\), so
\(\rho-a_*\le(b-a_*)\,\sigma_0\) and \(\mu'=0\). Both comparisons
can be made on the piecewise continuously differentiable paths of the
sign model because those paths suffice for \(T'\). In the latter case
\eqref{smooth:eq:one-arm} fails, yet
Theorem~\ref{smooth:thm:strict} gives \(\mu>a_*\) and
Corollary~\ref{smooth:cor:detour} applies to the shifted paths.

\smoothpart{When Gaussian and Poisson models satisfy condition (S)}
\label{smooth:sec:families}

Theorem~\ref{smooth:thm:families} verifies condition (S) of
\repolines{paper/growth.tex}{439-L445}{Section~4.2 of the growth draft}
for two families of densities. The condition concerns a single crossing
of a finite rectangle. The growth draft divides all costs by \(\mu\).
We state (S) in the original units. A saving of \(\delta\) per unit
of horizontal displacement corresponds to \(\delta/\mu\) in the draft,
and the upper bound \(b\) corresponds to \(b/\mu\). For
\(s,h>0\), let \(R_{s,h}=[0,s]\times[-h,h]\). Let \(\rho^{s,h}\) be
the function that equals \(b\) at every point of \(R_{s,h}\) within
distance one of the boundary of \(R_{s,h}\) and equals \(\rho\) at
every other point.
\MakeLinkTarget*{smooth-saving}%
\begin{description}
\item[(S)] There are \(s,h,\delta>0\) such that, with positive
probability, some rectifiable path \(\gamma\) from \(0\) to \(se_1\)
inside \(R_{s,h}\) has
\(\displaystyle\int_\gamma\rho^{s,h}\,d\ell<(\mu-\delta)s\).
\end{description}
The endpoints are the midpoints of the vertical sides. Condition (S)
asks for a saving of more than \(\delta s\) relative to \(\mu s\)
even after the density near the boundary is raised to \(b\).
Every crossing has length at least \(s\) and costs
at least \(a_*s\) almost surely. Thus (S) requires \(\mu>a_*+\delta\).
In particular, a constant density fails (S).

\smoothstep{Measurability of the event in (S)}
Fix \(s,h,\delta\) and let \(C\) be the closed part of \(R_{s,h}\)
within distance one of the boundary of \(R_{s,h}\). The modified density can jump
at the inner edge of \(C\). On the rectangle the continuous functions
\[
 f_j(z)=\rho(z)+(b-\rho(z))\big(1-j\,\operatorname{dist}(z,C)\big)_+,
 \qquad j=1,2,\ldots ,
\]
decrease to \(\rho^{s,h}\). For each rectifiable path the integrals
converge by bounded convergence. A path satisfying the strict
inequality in (S) therefore satisfies it for some \(f_j\), and then so
does a polygonal path from the countable family for the rectangle.
Conversely, every such path with \(f_j\)-cost below the threshold
works for \(\rho^{s,h}\). The event in (S) is thus a countable union
over \(j\) and polygonal paths of events in \(\mathcal F_{R_{s,h}}\).

\begin{theorem}[Condition (S) for Gaussian and Poisson noise]\label{smooth:thm:families}
Let \(\rho=\psi(\chi*\omega)\) be as in \eqref{smooth:eq:density}.
Suppose that one of the following holds.
\begin{description}
\item[\textup{(G)}] The noise \(\omega\) is Gaussian white noise, and
\(\psi\) is not constant.
\item[\textup{(P)}] The noise \(\omega\) is a homogeneous Poisson
process, \(\chi\ge0\), and \(\psi\) is monotone and not constant on
\([0,\infty)\).
\end{description}
Then \(\rho(0)\) is not almost surely constant and \(a_*=\inf\psi\).
Condition \textup{(S)} holds with \(h=2\), \(\delta=(\mu-a_*)/3\),
and every \(s\ge6b/(\mu-a_*)\).
\end{theorem}

In case (G) the kernel \(\chi\) may change sign and may have integral
zero. Since a constant density fails (S), the theorem gives an
equivalence. Condition (S) holds exactly when \(\psi\) is not constant,
both for a density driven by white noise and for a Poisson-driven
density with \(\chi\ge0\) and \(\psi\) monotone. We do not treat a
Poisson-driven density whose kernel changes sign or whose \(\psi\) is
not monotone. Theorem~\ref{smooth:thm:strict} still gives \(\mu>a_*\)
for such a density when \(\rho(0)\) is not almost surely constant.

Theorem~\ref{smooth:thm:strict} gives the gap \(\mu-a_*>0\).
Lemma~\ref{smooth:lem:cheap} gives positive probability that the
density stays below a fixed level between \(a_*\) and \(\mu\)
throughout a prescribed disk. On a sufficiently long diameter the
saving along the interior pays for the two ends where the density
is raised to \(b\).

\begin{lemma}[Disks of low density]\label{smooth:lem:cheap}
Let \(\rho\) be as in Theorem~\textup{\ref{smooth:thm:families}}, in
case \textup{(G)} or \textup{(P)}. Then \(\rho(0)\) is not almost
surely constant and \(a_*=\inf\psi\). Put \(\kappa=(\mu-a_*)/3\), which
is positive by Theorem~\textup{\ref{smooth:thm:strict}}. For every
closed disk \(D\subset\R^2\), the event that \(\rho<\mu-2\kappa\)
throughout \(D\) has positive probability.
\end{lemma}

\begin{proof}[Proof in case \textup{(G)}]
The variable \(Y(0)\) is normal with mean zero and variance
\(\int\chi^2>0\), so its law has full support. Because \(\psi\) is
continuous and nonconstant, \(\rho(0)=\psi(Y(0))\) is not almost
surely constant and \(a_*=\inf\psi\). Choose \(v\in\R\) with
\(\psi(v)<a_*+\kappa=\mu-2\kappa\). Then choose \(\eta>0\) such that
\(\psi<\mu-2\kappa\) on \((v-\eta,v+\eta)\). It suffices to prove that
\begin{equation}\label{smooth:eq:tube}
 \Prob\Big\{\sup_{x\in D}|Y(x)-v|<\eta\Big\}>0 .
\end{equation}

First, \(\Prob\{\sup_D|Y|<\eta\}>0\). The restriction of \(Y\) to \(D\)
is a centered Gaussian random element of the space \(C(D)\) of
continuous functions with the uniform norm. That space is separable, so
some ball of radius \(\eta/2\) in \(C(D)\) contains the restriction
with a probability \(q>0\). Two independent copies \(Y'\) and \(Y''\)
of the restriction lie in that ball together with probability \(q^2\),
and then \(\sup_D|Y'-Y''|<\eta\). The difference \((Y'-Y'')/\sqrt2\) has
the law of the restriction. Hence
\(\Prob\{\sup_D|Y|<\eta/\sqrt2\}\ge q^2\).

Second, there is \(f\in L^2(\R^2)\) with \(\chi*f=v\) on \(D\). For a
multi-index \(\beta=(\beta_1,\beta_2)\) of nonnegative integers; write
\(y^\beta=y_1^{\beta_1}y_2^{\beta_2}\) and
\(|\beta|=\beta_1+\beta_2\), the total degree. Some
moment \(\int y^\beta\chi(y)\,dy\) is not zero: if all moments
vanished, then approximating \(\chi\) uniformly on the unit disk by
polynomials would give \(\int\chi^2=0\). Let \(\alpha\) be a
multi-index of least total degree with
\(m_\alpha=\int y^\alpha\chi(y)\,dy\ne0\). Let \(D^+\) be the set of
points within distance one of \(D\) and put
\[
 f(y)=(-1)^{|\alpha|}\,\frac{v}{m_\alpha}\,y^\alpha\quad(y\in D^+),
 \qquad f(y)=0\quad(y\notin D^+).
\]
For \(x\in D\), substitute \(z=x-y\) and expand \((x-z)^\alpha\).
By the choice of \(\alpha\), every moment of \(\chi\) of total
degree less than \(|\alpha|\) vanishes. Only the term of highest
degree in \(z\) contributes, so
\[
 (\chi*f)(x)=(-1)^{|\alpha|}\,\frac{v}{m_\alpha}\int\chi(z)\,(x-z)^\alpha\,dz
 =(-1)^{|\alpha|}\,\frac{v}{m_\alpha}\,(-1)^{|\alpha|}m_\alpha=v .
\]

Third, we shift the noise by \(f\). The variable
\(Z=\exp\big(\omega(f)-\tfrac12\int f^2\big)\) is positive and has
\(\E Z=1\), so \(\Prob_f(A)=\E[Z\mathbf 1_A]\) defines a probability
measure with the same null events as \(\Prob\). By the Cameron--Martin
theorem
\smoothcite{Janson}{Chapter~14}{S.~Janson, \emph{Gaussian Hilbert Spaces}, Cambridge University Press, 1997};
under \(\Prob_f\) the variables \(\omega(\varphi)-\int f\varphi\) with
\(\varphi\in L^2(\R^2)\) form a centered Gaussian family with
covariance \(\int\varphi\varphi'\), the covariance of the variables
\(\omega(\varphi)\) under \(\Prob\). This statement can be checked directly from
the formula
\(\E\exp(X+iW)=\exp\big(\tfrac12\Var X+i\,\E[XW]-\tfrac12\Var W\big)\)
for a centered Gaussian vector \((X,W)\), applied with \(X=\omega(f)\)
and with \(W\) a finite linear combination of the variables
\(\omega(\varphi)\). For the convolution we have
\[
 Y(x)-(\chi*f)(x)=\omega\big(\chi(x-\cdot)\big)-\int f(y)\,\chi(x-y)\,dy .
\]
Thus \(Y-\chi*f\) under \(\Prob_f\) has the same finite-dimensional
laws as \(Y\) under \(\Prob\). Both fields have continuous sample
functions, so the supremum of each over \(D\) equals its supremum over
a countable dense subset of \(D\). The first step now gives
\[
 \Prob_f\Big\{\sup_{x\in D}|Y(x)-(\chi*f)(x)|<\eta\Big\}
 =\Prob\Big\{\sup_{x\in D}|Y(x)|<\eta\Big\}>0 .
\]
Since \(\chi*f=v\) on \(D\), the event on the left is the event in
\eqref{smooth:eq:tube}. It has positive probability under
\(\Prob_f\) and hence under \(\Prob\).
\end{proof}

\begin{proof}[Proof in case \textup{(P)}]
The function \(\chi\ge0\) is continuous and not identically zero.
Hence there are a point \(z_0\), a radius \(t>0\), and a constant
\(c_0>0\) such that \(\chi\ge c_0\) on the disk \(B(z_0,2t)\). Let \(D\) be a closed disk.
We use two events.
\begin{itemize}
\item Let \(V(D)\) be the event that \(\omega\) has no point within
distance one of \(D\). On this event \(Y=0\) on \(D\).
\item Cover \(D\) by finitely many disks \(B(x_i,t)\) with distinct
centers \(x_i\). Choose \(t'\in(0,t]\) such that the disks
\(B(x_i-z_0,t')\) are pairwise disjoint. For a positive integer \(N\),
let \(A_N(D)\) be the event that \(\omega\) has at least \(N\) points
in each disk \(B(x_i-z_0,t')\). If \(x\in B(x_i,t)\) and
\(p\in B(x_i-z_0,t')\); then \(|x-p-z_0|<2t\), so
\(\chi(x-p)\ge c_0\). Hence \(Y\ge Nc_0\) on \(D\) on this event.
\end{itemize}
Both events have positive probability.

Take \(D\) to be the closed unit disk about \(0\) first. If \(\psi\) is
nondecreasing; then
\(\rho(0)=\psi(0)=\inf\psi\) on \(V(D)\) and
\(\rho(0)\ge\psi(Nc_0)\) on \(A_N(D)\), where \(\psi(Nc_0)\) increases
to \(\sup\psi>\psi(0)\). If \(\psi\) is nonincreasing; then
\(\rho(0)=\psi(0)=\sup\psi\) on \(V(D)\) and
\(\rho(0)\le\psi(Nc_0)\) on \(A_N(D)\), where \(\psi(Nc_0)\) decreases
to \(\inf\psi<\psi(0)\). In both cases \(\rho(0)\) is not almost surely
constant and \(a_*=\inf\psi\).

Now let \(D\) be any closed disk. If \(\psi\) is nondecreasing, then
\(\rho=\psi(0)=a_*<\mu-2\kappa\) on \(D\) on the event \(V(D)\). If
\(\psi\) is nonincreasing, choose \(N\) with
\(\psi(Nc_0)<a_*+\kappa=\mu-2\kappa\). Then
\(\rho\le\psi(Nc_0)<\mu-2\kappa\) on \(D\) on the event \(A_N(D)\).
\end{proof}

\begin{proof}[Proof of Theorem~\textup{\ref{smooth:thm:families}}]
Lemma~\ref{smooth:lem:cheap} gives the first two assertions. Let
\(\kappa=(\mu-a_*)/3\) and \(s\ge6b/(\mu-a_*)=2b/\kappa\). The
inequality \(\mu-a_*<b\) gives \(s>6\). The closed disk \(D\) with
center \((s/2)e_1\) and radius \(s/2\) contains the segment
from \(0\) to \(se_1\). By Lemma~\ref{smooth:lem:cheap}, with positive
probability \(\rho<\mu-2\kappa\) throughout \(D\). On that event let
\(\gamma\) be the straight path from \(0\) to \(se_1\). It lies in
\(R_{s,2}\). A point \((t,0)\) with \(1<t<s-1\) is at distance
\(\min(t,s-t,2)>1\) from the boundary of \(R_{s,2}\), so
\(\rho^{s,2}=\rho<\mu-2\kappa\) there. At the other points of the
segment \(\rho^{s,2}=b\). Since \(\mu-2\kappa=a_*+\kappa>0\) and
\(2b\le\kappa s\),
\[
 \int_\gamma\rho^{s,2}\,d\ell\le(\mu-2\kappa)(s-2)+2b
 <(\mu-2\kappa)s+\kappa s=(\mu-\kappa)s .
\]
This inequality gives (S) with \(h=2\) and \(\delta=\kappa\).
\end{proof}

\smoothpart{Numerical bounds on the time constant at two Poisson intensities}
\label{smooth:sec:explicit}

\MakeLinkTarget*{smooth-witness}%
For one kernel and one response of family (P), the time constant and
the constants in (S) have explicit numerical bounds at two Poisson
intensities.

\begin{proposition}[The time constant and condition (S) at intensity \(64\)]\label{smooth:prop:explicit}
Let \(\omega\) be a homogeneous Poisson process of intensity \(64\)
and let
\[
 \chi(x)=
 \begin{cases}
 \exp\!\big(-|x|^2/(1-|x|^2)\big),& |x|<1,\\
 0,& |x|\ge1,
 \end{cases}
 \qquad
 \psi(y)=1+\frac{4y^2}{1+4y^2}\quad(y\ge0).
\]
Then \(\rho=\psi(\chi*\omega)\) belongs to family \textup{(P)} with
\(a=1\) and \(b=2\), and the following hold.
\begin{enumerate}
\item[\textup{(i)}] \(\mu\ge33/32\).
\item[\textup{(ii)}] Condition \textup{(S)} holds with \(s=256\),
\(h=2\), and \(\delta=1/64\). The event in \textup{(S)} contains the
event that \(\omega\) has no point in \([0,256]\times[-1,1]\).
The rectangle is empty with probability \(e^{-32768}\).
\end{enumerate}
\end{proposition}

Let \(\omega\), \(\chi\), and \(\psi\) be as in
Proposition~\ref{smooth:prop:explicit}. The function \(\chi\) is
smooth, radial, nonnegative, and supported in the closed unit disk; and
it decreases along rays. The function \(\psi\) is smooth and increasing
on \([0,\infty)\) with \(\psi(0)=1\), \(\psi(1/2)=3/2\), and
\(\psi<2\). Thus \(\rho\) belongs to family (P) with \(a=1\),
\(b=2\), and \(a_*=1\). If a point \(x\) is within \(1/2\) of a point
of \(\omega\), then
\begin{equation}\label{smooth:eq:near-point}
 Y(x)\ge e^{-1/3}>\tfrac12\qquad\text{and so}\qquad\rho(x)>\tfrac32 .
\end{equation}

\begin{proof}[Proof of \textup{(i)}]
Fix a positive integer \(n\). Let \(\gamma\) be a rectifiable path
from \(0\) to \(ne_1\) of length at most \(2n\), parametrized by
arclength. For \(1\le j\le n\) let \(\tau_j\) be the first time at
which \(\gamma_1=j\), let \(y_j=\gamma_2(\tau_j)\), and let \(k_j\) be
an integer nearest to \(4y_j\). Put \(\tau_0=0\) and \(y_0=k_0=0\).
The argument for \eqref{smooth:eq:variation} gives
\(\sum_j|y_j-y_{j-1}|\le\sqrt{(2n)^2-n^2}<2n\). Since
\(|k_j-k_{j-1}|\le4|y_j-y_{j-1}|+1\),
\[
 \sum_{j=1}^n|k_j-k_{j-1}|\le9n .
\]
We count the integer lists \((k_1,\dots,k_n)\) with this property
through their increments, as for \eqref{smooth:eq:count}. There are \(\binom{10n}{n}\) lists of
\(n\) nonnegative integers with sum at most \(9n\); and such a list has
\(n\) entries, each of which can receive either sign. Since
\(\binom{10n}{n}\le(10e)^n\), the number of lists is at most
\[
 2^n\binom{10n}{n}\le(20e)^n .
\]
For a fixed list; the disks of radius \(1/4\) about the points
\((j,k_j/4)\), \(1\le j\le n\), are disjoint. Call such a disk \textbf{empty}
if it contains no point of \(\omega\). Each disk is empty with
probability \(e^{-64\pi/16}=e^{-4\pi}\), independently of the others.
A given set of at least \(n/2\) of the disks is empty with probability
at most \(e^{-2\pi n}\), and there are at most \(2^n\) such sets. Let
\(H_n\) be the event that, for some list, at least \(n/2\) of its disks
are empty. Then
\[
 \Prob(H_n)\le(20e)^n\,2^n\,e^{-2\pi n}=\big(40e^{1-2\pi}\big)^n ,
 \qquad 40e^{1-2\pi}<0.21 .
\]

Suppose that \(H_n\) does not occur. Then more than \(n/2\) of the
disks of the list of \(\gamma\) contain a point of \(\omega\). Let
\(j\) be the index of such a disk and let \(q\) be a point of
\(\omega\) in it. The subpath \(\gamma|_{[\tau_j-1/8,\tau_j]}\) stays
within \(1/8\) of \(\gamma(\tau_j)=(j,y_j)\). This point is within
\(1/8\) of \((j,k_j/4)\), which is within \(1/4\) of \(q\). By
\eqref{smooth:eq:near-point}, \(\rho>3/2\) along the subpath. Since
\(\tau_j-\tau_{j-1}\ge1\), the parameter intervals for different
indices are disjoint. As \(\rho\ge1\) everywhere,
\[
 \int_\gamma\rho\,d\ell\ge n+\frac n2\cdot\frac18\cdot\frac12
 =\frac{33n}{32}.
\]
A path of length greater than \(2n\) costs more than \(2n\). Hence
\(T_n\ge33n/32\) off \(H_n\), while \(T_n\ge n\) always; and
\[
 \E T_n\ge n+\frac{n}{32}\big(1-\Prob(H_n)\big).
\]
Dividing by \(n\) and letting \(n\to\infty\) gives \(\mu\ge33/32\).
\end{proof}

\begin{proof}[Proof of \textup{(ii)}]
Let \(s=256\) and \(h=2\). The event that \(\omega\) has no point in
\([0,256]\times[-1,1]\) has probability
\(e^{-64\cdot512}=e^{-32768}\). On this event take the straight
path \(\gamma\) from \(0\) to \(256e_1\). The closed unit disk about \((t,0)\)
lies in \([0,256]\times[-1,1]\) for \(1\le t\le255\), so \(Y=0\) and
\(\rho=1\) at these points. As in the proof of
Theorem~\ref{smooth:thm:families}; \(\rho^{256,2}=\rho\) at \((t,0)\)
for \(1<t<255\), and \(\rho^{256,2}=b=2\) at the other points of the
segment. By (i),
\[
 \int_\gamma\rho^{256,2}\,d\ell=254+2\cdot2=258<260
 =\Big(\frac{33}{32}-\frac1{64}\Big)256\le\Big(\mu-\frac1{64}\Big)256 .
\]
This inequality gives (S) with \(s=256\), \(h=2\), and \(\delta=1/64\).
\end{proof}

\smoothstep{The same kernel and response at low intensity}
Keep \(\chi\) and \(\psi\) from Proposition~\ref{smooth:prop:explicit}
and vary \(\lambda>0\). Theorem~\ref{smooth:thm:poisson} applies
with \(r_*=1\). Consider the closed unit disks about the points of
\(\omega\). The expected number of ordered chains of \(k\) distinct
disks that start with a disk containing \(0\) and in which consecutive
disks intersect is at most \(\lambda\pi(4\pi\lambda)^{k-1}\). Restrict to a disk
large enough to contain all possible centers and condition on its Poisson
count \(N\) of mean \(M\). Given \(N\), the centers are independent and uniform.
The number of ordered \(k\)-tuples of distinct centers is \(N(N-1)\cdots(N-k+1)\)
and has expectation \(M^k\). The areas available to successive centers
are at most \(\pi,4\pi,\ldots,4\pi\), giving the bound. If \(0\) lies
in an unbounded component of the union of the disks, then local
finiteness gives such chains of every length. When \(4\pi\lambda<1\),
the probability of that event is at most
\(\lambda\pi(4\pi\lambda)^{k-1}\) for every \(k\). Since this bound
tends to zero, the probability is zero. Thus
\(\lambda_c\ge1/(4\pi)\), and
Theorem~\ref{smooth:thm:poisson}(i) gives \(\mu'=0\) at every
intensity \(\lambda<1/(4\pi)\).

\begin{proposition}[The time constant and condition (S) at intensity \(1/(8\pi)\)]\label{smooth:prop:sparse}
Let \(\chi\) and \(\psi\) be as in
Proposition~\ref{smooth:prop:explicit} and let \(\omega\) be a
homogeneous Poisson process of intensity \(1/(8\pi)\). Then
\(\rho=\psi(\chi*\omega)\) belongs to family \textup{(P)} with \(a=1\)
and \(b=2\), has \(a_*=1\), and satisfies
\begin{equation}\label{smooth:eq:sparse}
 \mu'=0,\qquad \mu\ge1+2\cdot10^{-6}.
\end{equation}
Condition \textup{(S)} holds with \(s=3\cdot10^{6}\), \(h=2\), and
\(\delta=10^{-6}\). The event in \textup{(S)} contains the event that
\(\omega\) has no point in \([0,s]\times[-1,1]\).
The rectangle is empty with probability \(e^{-s/(4\pi)}\).
\end{proposition}

Since \(\mu'=0\), no theorem asserting positivity of the shifted time
constant applies at this intensity. The lower
bound in \eqref{smooth:eq:explicit-gap} is less than \(1+10^{-8}\)
here, whatever disks of high density are used. In the direct proof of
Theorem~\ref{smooth:thm:strict} the event \(E(z)\) requires a point of
\(\omega\) within distance \(1\) of \(z\), so
\(p\le1-e^{-1/8}<1/8\). Since \(g(\theta)\ge\theta\),
\eqref{smooth:eq:choice-eps} requires \(20\sqrt{3\epsilon}/r\le p/16\)
and hence \(\epsilon<10^{-8}\). The proof of
Proposition~\ref{smooth:prop:sparse} changes the count in two ways. It
replaces the columns by blocks of length \(80\). When the rounded
heights at the two ends of a block differ by at most one step, with
probability greater than \(9/10\) the process has a point close to
every nearly straight crossing of the block. The proof puts no bound on the number of lists
and instead weights each list by the excess length that its changes of
height force.

\begin{proof}
The density belongs to family (P), so \(a_*=\inf\psi=1\) by
Theorem~\ref{smooth:thm:families}. Since \(\psi\ge1\), the density
satisfies \(\rho\ge1\) at every point.
The chain count above gives \(\lambda_c\ge1/(4\pi)>1/(8\pi)\), so
Theorem~\ref{smooth:thm:poisson}(i) gives \(\mu'=0\).
For the bound on \(\mu\) put
\[
 L=80,\qquad w=\tfrac38,\qquad \vartheta=\sqrt{L^2+w^2}-L .
\]
Then \(\vartheta=w^2/(\sqrt{L^2+w^2}+L)\), so
\[
 8\cdot10^{-4}<\frac{w^2}{2L+w}\le\vartheta\le\frac{w^2}{2L}<\frac1{20} .
\]

\smoothstep{The density near a point of the process}
Let \(q\) be a point of \(\omega\) and suppose \(|x-q|\le4/5\). The
function \(\chi\) is nonnegative and decreases along rays, so
\(Y(x)\ge\chi(x-q)\ge e^{-16/9}>1/6\). The last inequality holds
because \(e^{16/9}<5.92\). Since \(\psi\) increases,
\(\rho(x)\ge\psi(1/6)=11/10\).

\smoothstep{Blocks and lists}
Fix a positive integer \(J\) and put \(n=LJ\). Let \(\gamma\) be a
rectifiable path from \(0\) to \(ne_1\), parametrized by arclength.
For \(1\le j\le J\), let \(\tau_j\) be the first time at which
\(\gamma_1=jL\). Put \(\tau_0=0\). These times increase with \(j\),
as in Step~2 of the direct proof of Theorem~\ref{smooth:thm:strict}. Write
\(z_j=\gamma(\tau_j)=(jL,y_j)\), let \(k_j\) be the least of the
integers nearest to \(y_j/w\), and put \(z_j'=(jL,wk_j)\). Thus \(y_0=k_0=0\) and
\(|z_j-z_j'|\le w/2\). We call \((k_1,\dots,k_J)\) the \textbf{list} of
\(\gamma\). The subpath \(\gamma^j=\gamma|_{[\tau_{j-1},\tau_j]}\) joins
\(z_{j-1}\) to \(z_j\), and \(|z_j-z_{j-1}|\ge L\). Put
\[
 \Delta_j=\int_{\gamma^j}\rho\,d\ell-L .
\]
The bound \(\rho\ge1\) gives
\(\Delta_j\ge\ell(\gamma^j)-L\ge\sqrt{L^2+(y_j-y_{j-1})^2}-L\). The
function \(t\mapsto\sqrt{L^2+t^2}-L\) is increasing and convex on
\([0,\infty)\) and vanishes at \(0\), so
\(\sqrt{L^2+(iw)^2}-L\ge i\vartheta\) for every integer \(i\ge0\). Since
\(|y_j-y_{j-1}|\ge w\,(|k_j-k_{j-1}|-1)\),
\begin{equation}\label{smooth:eq:block-bend}
 \Delta_j\ge\big(|k_j-k_{j-1}|-1\big)_+\,\vartheta .
\end{equation}

\smoothstep{A point of the process beside a straight block}
Let \(k=(k_1,\dots,k_J)\) be a list of integers, put \(k_0=0\) and
\(z_j'=(jL,wk_j)\), and let \(j\) be an index with
\(|k_j-k_{j-1}|\le1\). Let \(e'\) be a unit vector orthogonal to
\(z_j'-z_{j-1}'\). Let \(\Pi_j(k)\) be the closed rectangle of the
points
\[
 z_{j-1}'+\alpha\,(z_j'-z_{j-1}')+\beta e',
 \qquad \tfrac1L\le\alpha\le1-\tfrac1L,\quad |\beta|\le w .
\]
One pair of its sides has length at least \(L-2\), and the other pair
has length \(2w\). The segment from \(z_{j-1}'\) to \(z_j'\) has slope
at most \(w/L\) in absolute value, so the first coordinate \(e'_1\) of
\(e'\) is at most \(w/L\) in absolute value. A point of \(\Pi_j(k)\)
therefore has first coordinate \((j-1)L+\alpha L+\beta e'_1\) with
\(1\le\alpha L\le L-1\) and \(|\beta e'_1|\le w^2/L<1\). Hence
\(\Pi_j(k)\) lies in the open strip \((j-1)L<x_1<jL\). Put \(I_j(k)=1\) if \(|k_j-k_{j-1}|\le1\) and
\(\omega\) has a point in \(\Pi_j(k)\). Otherwise put \(I_j(k)=0\).

We claim that \(\Delta_j\ge\vartheta\) whenever \(k\) is the list of
\(\gamma\) and \(I_j(k)=1\). If \(\ell(\gamma^j)\ge\sqrt{L^2+w^2}\),
then \(\Delta_j\ge\ell(\gamma^j)-L\ge\vartheta\). Suppose that
\(\ell(\gamma^j)<\sqrt{L^2+w^2}\) and write
\(\Lambda=|z_j-z_{j-1}|\ge L\). Let \(x\in C_{\gamma^j}\) be at
distance \(d\) from the line through \(z_{j-1}\) and \(z_j\). Let
\(z_j^*\) be the reflection of \(z_j\) in the line through \(x\)
parallel to that line. Then \(|x-z_j^*|=|x-z_j|\) and
\(|z_{j-1}-z_j^*|^2=\Lambda^2+4d^2\). Hence
\[
 \sqrt{L^2+4d^2}\le|z_{j-1}-z_j^*|\le|z_{j-1}-x|+|x-z_j|
 \le\ell(\gamma^j)<\sqrt{L^2+w^2} ,
\]
so \(d<w/2\). The subpath \(\gamma^j\) therefore stays within \(w/2\) of
the line through \(z_{j-1}\) and \(z_j\).

Let \(q=z_{j-1}'+\alpha\,(z_j'-z_{j-1}')+\beta e'\) be a point of
\(\omega\) in \(\Pi_j(k)\). Put
\(\hat x=z_{j-1}+\alpha\,(z_j-z_{j-1})\). Then
\[
 |q-\hat x|\le|\beta|+(1-\alpha)\,|z_{j-1}'-z_{j-1}|+\alpha\,|z_j'-z_j|
 \le\tfrac32w .
\]
Use coordinates \((\xi,\zeta)\) with origin \(z_{j-1}\) in which
\(z_j=(\Lambda,0)\). In them \(\hat x=(\alpha\Lambda,0)\), and
\(1\le\alpha\Lambda\le\Lambda-1\) because \(\Lambda\ge L\). The point
\(q=(\xi_q,\zeta_q)\) has \(|\xi_q-\alpha\Lambda|\le\tfrac32w\) and
\(|\zeta_q|\le\tfrac32w\). Since \(\tfrac32w+\tfrac14<1\), the interval
\([\xi_q-\tfrac14,\xi_q+\tfrac14]\) lies in \([0,\Lambda]\). Along
\(\gamma^j\) the coordinate \(\xi\) is continuous, runs from \(0\) to
\(\Lambda\), and changes by at most the arclength. Let \(\tau''\)
be the first parameter at which \(\xi=\xi_q+\tfrac14\). Let
\(\tau'\) be the last parameter before \(\tau''\) at which
\(\xi=\xi_q-\tfrac14\). Then \(|\xi-\xi_q|\le\tfrac14\) on
\([\tau',\tau'']\), and \(\tau''-\tau'\ge\tfrac12\). For each \(t\)
in this interval, \(x=\gamma^j(t)=(\xi,\zeta)\) satisfies
\(|\zeta|<w/2\), so
\[
 |x-q|^2<\tfrac1{16}+(2w)^2=\tfrac58<\tfrac{16}{25} .
\]
The step on the density near a point of the process then gives
\(\rho(x)\ge11/10\). Hence
\[
 \Delta_j\ge\ell(\gamma^j)-L+\tfrac1{10}\cdot\tfrac12\ge\tfrac1{20}>\vartheta ,
\]
which proves the claim.

\smoothstep{The cost of a path in terms of its list}
The subpaths \(\gamma^j\) occupy parameter intervals with disjoint
interiors. By \eqref{smooth:eq:block-bend} and the claim, the list
\(k\) of \(\gamma\) satisfies
\[
 \int_\gamma\rho\,d\ell\ge n+\vartheta\,\Theta(k),
 \qquad
 \Theta(k)=\sum_{j=1}^J\max\Big(\big(|k_j-k_{j-1}|-1\big)_+,\ I_j(k)\Big).
\]
Taking the infimum over \(\gamma\) gives
\(T_n\ge n+\vartheta\min_k\Theta(k)\), where the minimum is over all
lists \(k\) of \(J\) integers.

\smoothstep{A weighted count of the lists}
Fix a list \(k\). The rectangles \(\Pi_j(k)\) lie in disjoint strips,
so the variables \(I_j(k)\) are independent. For an index \(j\) with
\(|k_j-k_{j-1}|\le1\), the rectangle \(\Pi_j(k)\) has area at least
\(2w(L-2)=117/2\). Since \(16\pi\log10<116<117\),
\[
 \Prob\{I_j(k)=0\}\le\exp\Big(-\frac{117}{16\pi}\Big)<\frac1{10},
 \qquad
 \E\,50^{-I_j(k)}<\frac1{50}+\frac{49}{50}\cdot\frac1{10}=\frac{59}{500} .
\]
An index \(j\) with \(|k_j-k_{j-1}|\ge2\) contributes the constant
\(|k_j-k_{j-1}|-1\) to \(\Theta(k)\). By independence,
\[
 \E\,50^{-\Theta(k)}\le\prod_{j=1}^J\Phi(k_j-k_{j-1}),
 \qquad
 \Phi(i)=
 \begin{cases}
 59/500,& |i|\le1,\\
 50^{1-|i|},& |i|\ge2.
 \end{cases}
\]
A list is determined by its increments \(k_j-k_{j-1}\), which range
over \(\Z^J\). Therefore
\[
 \sum_k\E\,50^{-\Theta(k)}\le\Big(\sum_{i\in\Z}\Phi(i)\Big)^J
 =\Big(\frac{177}{500}+\frac{2}{49}\Big)^J<\Big(\frac25\Big)^J .
\]
Markov's inequality gives
\(\Prob\{\Theta(k)\le J/5\}\le50^{J/5}\,\E\,50^{-\Theta(k)}\) for each
list \(k\). Since \(50<(11/5)^5\),
\[
 \Prob\big\{\Theta(k)\le J/5\text{ for some list }k\big\}
 <\Big(\frac{11}{5}\cdot\frac25\Big)^J=\Big(\frac{22}{25}\Big)^J .
\]

\smoothstep{The limit and condition (S)}
Off the last event \(T_n\ge n+\vartheta J/5\), and \(T_n\ge n\) always.
Since \(n=80J\),
\[
 \frac{\E T_n}{n}\ge1+\frac{\vartheta}{400}\Big(1-\Big(\frac{22}{25}\Big)^J\Big).
\]
Letting \(J\to\infty\) gives
\(\mu\ge1+\vartheta/400>1+2\cdot10^{-6}\).

Let \(s=3\cdot10^6\) and \(h=2\). The event that \(\omega\) has no
point in \([0,s]\times[-1,1]\) has probability
\(e^{-2s/(8\pi)}=e^{-s/(4\pi)}\). On this event take the straight
path \(\gamma\) from \(0\) to \(se_1\). The closed unit disk about \((t,0)\)
lies in \([0,s]\times[-1,1]\) for \(1\le t\le s-1\), so \(Y=0\) and
\(\rho=1\) at these points. As in the proof of
Proposition~\ref{smooth:prop:explicit}(ii); \(\rho^{s,2}=\rho\) at
\((t,0)\) for \(1<t<s-1\), and \(\rho^{s,2}=b=2\) at the other points
of the segment. Hence
\[
 \int_\gamma\rho^{s,2}\,d\ell=(s-2)+2\cdot2=s+2<s+3
 =\big(1+2\cdot10^{-6}-10^{-6}\big)s\le\big(\mu-10^{-6}\big)s .
\]
This inequality gives (S) with \(s=3\cdot10^6\), \(h=2\), and
\(\delta=10^{-6}\).
\end{proof}

\smoothstep{The one-arm condition at intensity \(64\)}
Return to the density of Proposition~\ref{smooth:prop:explicit},
for which \(a_*=1\). We show that
\begin{equation}\label{smooth:eq:one-arm-explicit}
 \Prob\{T'(A_R)=0\}<13\cdot36^{-(R-1)}\quad\text{for all }R>1,
 \qquad
 13\cdot36^{-(R-1)}\le R^{-2}\quad\text{for all }R\ge3 .
\end{equation}
Thus \eqref{smooth:eq:one-arm} holds with \(\eta=1\) and \(R_0=3\).
Theorem~2.2 of Dewan and Gayet, applied to the density \(\rho-1\),
gives \(\mu'>0\); then \(\mu\ge1+\mu'>1\) by
\eqref{smooth:eq:split}. For this density, the strict
inequality of Theorem~\ref{smooth:thm:strict} therefore follows from their
theorem and \eqref{smooth:eq:one-arm-explicit}. The statement of their
theorem gives no numerical lower bound
for \(\mu'\). It therefore gives neither the bound of part (i) of
Proposition~\ref{smooth:prop:explicit} nor the constants of part (ii),
whose proof uses that bound.

In \eqref{smooth:eq:one-arm-explicit} the constants are explicit.
The proof uses no threshold estimate from Boolean percolation.

To prove \eqref{smooth:eq:one-arm-explicit}, fix \(R>1\) and a sample
of \(\omega\). For this density \(\rho\ge1\) at every point, so
\eqref{smooth:eq:level} holds for every sample. Take
\(\epsilon=1/2\) in that implication. On \(\{T'(A_R)=0\}\) there
is a rectifiable path \(\gamma\) from the unit circle to the circle
of radius \(R\) with \(\rho<3/2\) on \(C_\gamma\). By
\eqref{smooth:eq:near-point}, every point of \(C_\gamma\) is at
distance greater than \(1/2\) from every point of \(\omega\).
Divide the plane into the squares
\([i/4,(i+1)/4)\times[j/4,(j+1)/4)\) with \(i,j\in\Z\). Call two
distinct squares \textbf{adjacent} if their closures meet. A square has diameter
\(\sqrt2/4<1/2\), so no square meeting \(C_\gamma\) contains a point
of \(\omega\). The finitely many squares meeting \(C_\gamma\) form
a connected set under adjacency. Otherwise we could split them into
two nonempty families with no adjacency between them. For each family
take the union of the closures of its squares. These two disjoint
closed sets would both meet \(C_\gamma\) and together cover it,
contradicting the connectedness of \(C_\gamma\).
Hence a chain of squares meeting \(C_\gamma\), each adjacent to the
next, joins the square containing the starting point of \(\gamma\)
to the one containing its endpoint. A chain of least length
consists of distinct squares \(c_1,\dots,c_n\), with \(c_k\) adjacent
to \(c_{k+1}\) for \(1\le k<n\). None of them contains a point of
\(\omega\), \(c_1\) contains a point of the unit circle, and \(c_n\)
contains a point of the circle of radius \(R\). Each
coordinate of the second of these points differs from the same
coordinate of the first by less than \(n/4\), so \(R-1<\sqrt2\,n/4\)
and \(n>2(R-1)\). A square that contains a point of the unit circle
has \(-4\le i,j\le4\), so there are at most \(81\) such squares. Each
square is adjacent to \(8\) others. Hence there are at most
\(81\cdot8^{n-1}\) such chains of \(n\) squares. A square
contains no point of \(\omega\) with probability \(e^{-64/16}=e^{-4}\),
independently of the other squares; so \(n\) distinct squares contain
no point of \(\omega\) with probability \(e^{-4n}\). Since
\(8e^{-4}<1/6\),
\[
 \Prob\{T'(A_R)=0\}
 \le\sum_{n>2(R-1)}81\cdot8^{n-1}e^{-4n}
 \le\frac{81}{8}\sum_{n>2(R-1)}6^{-n}
 \le\frac{81}{8}\cdot\frac65\cdot6^{-2(R-1)}
 <13\cdot36^{-(R-1)} .
\]
Finally; \(13R^2\,36^{-(R-1)}\) decreases in \(R\) for \(R\ge1\), and
at \(R=3\) it equals \(117/1296<1\). These two facts give the second inequality
of \eqref{smooth:eq:one-arm-explicit}.

The same count applies to this kernel and this function at every
intensity \(\lambda\), with \(e^{-\lambda/16}\) in place of
\(e^{-4}\): it gives
\(\Prob\{T'(A_R)=0\}\le\frac{81}{8}\sum_{n>2(R-1)}(8e^{-\lambda/16})^n\).
When \(8e^{-\lambda/16}<1\); this bound decays exponentially in \(R\),
so \eqref{smooth:eq:one-arm} holds. By
Theorem~\ref{smooth:thm:poisson}(i) the one-arm condition forces
\(\lambda>\lambda_c\). Thus \(\lambda_c\le16\log8<34<64\).

  \section{Conditional bounds on the variance of passage times}\label{sec:application}

\subsection{Assumptions on the random density}\label{sec:class}

\repolines{paper/growth.tex}{50-L59}{Section~1 of the growth draft}
assumes that the planar density is a jointly Borel function of the noise
and the point \(z\), with fixed positive lower and finite upper bounds.
The density must commute with translations and rotations and depend at \(z\)
only on the Gaussian white noise or Poisson process in \(\bar B(z,1)\).
The draft identifies these hypotheses with Assumption~A of Armstrong
and Bou-Rabee~\cite[Section~1.1]{ABR} in the plane.

For \(\rho=\psi(\chi*\omega)\); the construction in
Section~\ref{smooth:subsec:density} gives one jointly Borel function of
the noise and the spatial point, with values in \([a,b]\). The test
function for \(z\) is supported in \(\bar B(z,1)\), and
\eqref{smooth:eq:equivariance} holds simultaneously for all rigid
motions and all \(z\). These facts check the locality and equivariance
of the density itself. Invariance of its law alone would leave those
requirements unchecked. Armstrong and Bou-Rabee introduce the
white noise example in their introduction and discuss the Poisson
case after their Theorem~1.2.

\subsection{Bounds proposed in the growth and matching drafts}\label{sec:proposed-bounds}

All three statements come from the repository
\emph{FPP-fluctuations}~\cite{repo}, at the commit given in that
reference. They use the notation \(T_s=T(0,se_1)\).
\begin{description}
\item[(a) Upper bound.]
\repolines{paper/growth.tex}{61-L68}{Theorem~A of the growth draft}:
there is a finite \(C\) such that
\[
 \E\exp\!\left[\left(\frac{|T_s-\mu s|}{Cs^{1/3}}\right)^{3/2}\right]\le2
 \qquad(s\ge1),
\]
and in particular \(\Var T_s\le C's^{2/3}\).
\item[(b) Lower bound of order \(n^{1/3}\).]
\repolines{paper/growth.tex}{819-L825}{Corollary~9.1 of the growth draft}:
under (S), the standard deviation of \(T_n\) is at least
\(c_0n^{1/6}\) for all sufficiently large \(n\). Equivalently,
\(\Var T_n\ge c_0^2n^{1/3}\).
\item[(c) Matching variance bounds of order \(n^{2/3}\) under (S).]
\repolines{research/archive/20261213T021053Z/separating.tex}{62-L67}{Theorem~A of the matching draft}:
under (S) there are \(c_1,C>0\) such that for all sufficiently large
real \(n\)
\[
 c_1n^{2/3}\le\Var T_n\le Cn^{2/3}.
\]
\end{description}

\paragraph{How rescaling passage times changes the variance.}
Statement (a) is made in the original units of cost. The growth
draft rescales ``all costs by~\(1/\mu\), keeping the same notation''
after its Theorem~A. It writes \(m\) and \(M\) for a lower and an
upper bound on the rescaled density
(\repolines{paper/growth.tex}{86-L90}{growth draft, ``Metric conventions''}).
The matching draft rescales in the same way before it states its
theorem
(\repolines{research/archive/20261213T021053Z/separating.tex}{57-L60}{matching draft, Section~1}).
Statements (b) and (c) are therefore made for the rescaled passage time
\(T_n/\mu\). Returning to the original units multiplies a variance by
\(\mu^2\) and changes only the constants.

\paragraph{Condition (S) in the units of the drafts.}
Both \repolines{paper/growth.tex}{441-L444}{Section~4.2 of the growth draft}
and \repolines{research/archive/20261213T021053Z/separating.tex}{58-L60}{Section~1 of the matching draft}
use a rectangle \([0,s_0]\times[-b_0,b_0]\) with the rescaled density
set to \(M\) within distance one of its boundary. For some
\(s_0,b_0,\kappa_0>0\), the cost from \(0\) to \(s_0e_1\) must fall below
\((1-\kappa_0)s_0\) with positive probability. We take the infimum
over rectifiable paths in the rectangle. The strict inequality holds
exactly when some such path costs less than the threshold, even
if the infimum is unattained. Section~\ref{smooth:sec:families}
proves measurability for this boundary modification.

A cost below \((\mu-\delta)s\) in the original units is a
cost below \((1-\delta/\mu)s\) after the rescaling, and the value \(b\)
on the boundary layer becomes \(b/\mu\). The condition of the drafts
with constants \(s_0\), \(b_0\), \(\kappa_0\), and \(M\) is therefore
condition (S) of Section~\ref{smooth:sec:families} with
\[
 s=s_0,\qquad h=b_0,\qquad \delta=\mu\kappa_0,\qquad b=\mu M .
\]
A larger value of \(M\) makes the condition more restrictive.
Theorem~\ref{smooth:thm:families} holds for every upper bound \(b\) of
\(\psi\), so it gives the condition of the drafts for every admissible
\(M\).

\subsection{Consequences of the proposed bounds for the Gaussian and Poisson models}

\begin{corollary}[Conditional variance bounds]\label{cor:conditional}
Let \(\rho\) belong to family \textup{(G)} or \textup{(P)} of
Theorem~\textup{\ref{smooth:thm:families}}.
\begin{enumerate}
\item[\textup{(i)}] If statement \textup{(b)} is true, then
\(\Var T_n\ge cn^{1/3}\) for some \(c>0\) and all sufficiently large
\(n\).
\item[\textup{(ii)}] If statement \textup{(c)} is true, then
\(cn^{2/3}\le\Var T_n\le Cn^{2/3}\) for some \(c,C>0\) and all
sufficiently large \(n\).
\end{enumerate}
\end{corollary}

\begin{proof}
By Section~\ref{sec:class}, the density belongs to the class considered
in both drafts. Theorem~\ref{smooth:thm:families} establishes (S) for
this density. The change of units in Section~\ref{sec:proposed-bounds}
gives (S) in the form required by (b) and (c). Each proposed bound on
the variance of \(T_n/\mu\) yields the corresponding bound for \(T_n\)
after multiplication by \(\mu^2\).
\end{proof}

For the density of Proposition~\ref{smooth:prop:explicit}, condition
(S) holds in the normalization of the drafts with
\[
 s_0=256,\qquad b_0=2,\qquad\kappa_0=\frac1{128},\qquad
 M=\frac2\mu\le\frac{64}{33}.
\]
Here \(33/32\le\mu\le2\), and the proposition gives (S) with \(\delta=1/64\).
Because \(\mu\le2\), we have \(1/128\le\delta/\mu\). Decreasing
\(\kappa_0\) preserves (S).

The density of Proposition~\ref{smooth:prop:sparse} satisfies (S) in
the normalization of the drafts with \(s_0=3\cdot10^6\), \(b_0=2\),
\(\kappa_0=5\cdot10^{-7}\), and \(M=2/\mu<2\). Here \(\delta=10^{-6}\)
and \(\mu\le2\) give \(\kappa_0\le\delta/\mu\).

\subsection{Which bounds require condition (S)}
\label{sec:condition-dependence}

Theorem~\ref{smooth:thm:families} verifies (S) for families (G) and
(P). For these families, statement (c) alone would give both
bounds of order \(n^{2/3}\) in Corollary~\ref{cor:conditional}(ii).
Statement (a) would give the upper bound \(\Var T_n\le Cn^{2/3}\)
even without (S).

The repository lists statement (a) among its results proved in Lean
(see Section~\ref{sec:status}). We have not rebuilt that library.
The repository does not list statement (c), the main theorem of
the matching draft, among those results.

The lower bounds in (b) and (c) need a restriction because a constant
density has \(\Var T_n=0\), as the matching draft notes after
Theorem~A. For \(\psi(\chi*\omega)\) as in
Section~\ref{smooth:subsec:density}, Theorem~\ref{smooth:thm:families}
shows that (S) excludes exactly the constant densities in the white
noise model and in the Poisson model with \(\chi\ge0\) and \(\psi\)
monotone.

\paragraph{An upper bound in every dimension.}
Armstrong and Bou-Rabee~\cite[Theorem~1.2]{ABR} prove
that
\(\E\exp\big(|T(0,x)-\mu|x||/(C|x|^{(1-\varepsilon)/2})\big)\le2\)
for \(|x|\ge1\) in every dimension \(d\ge2\), which gives
\(\Var T(0,x)\le C'|x|^{1-\varepsilon}\). Their preprint states that
all of its results are formalized in Lean. They attribute this
variance bound to Basu, Sidoravicius, and Sly~\cite{BSS1,BSS2}
in dimension two with nonnegative \(\chi\) and smooth increasing
\(\psi\). Armstrong and Bou-Rabee describe their attempt to formalize
both papers in the subsection ``Use of artificial intelligence'' of
their preprint. They write, ``Checking their arguments in the detail
that a formalization requires, the agents found a number of points that
needed correction. Many have local corrections, but we did not obtain a
corrected proof.''

\paragraph{The variance lower bound assumed by Basu, Sidoravicius, and Sly.}
\label{par:bss-variance}%
Theorem~1.1 of~\cite{BSS1} states that four planar models satisfy
the twelve assumptions of its Section~1.2. The authors outline the
verification on pages~8--9 and defer the details to the
\hyperref[par:bss-search]{companion paper on models and examples}.
For the Riemannian model, Assumption~9 requires both
\[
 \Var T_n\ge n^{1/6}\quad\text{for all sufficiently large }n
 \qquad\text{and}\qquad
 \inf_{n\ge1}\Var T_n>0 .
\]
Here \(n\) is a real distance. The authors use the resulting growth
of the standard deviation to obtain arbitrarily large record scales
in Section~2.1 of~\cite{BSS1}. Their later variance argument in
Section~10 uses those scales. Theorem~2.1 of the variance
paper~\cite{BSS2} in turn invokes the first paper.

\paragraph{When variance growth would imply condition (S).}
\label{par:mv29}%
The \href{https://github.com/nitromannitol/FPP-variance/blob/cfe58d1d241d86bd831c2e1b3c61273200fb780b/docs/bss-errata/bss23-errors.md?plain=1\#L5-L9}{list of errata for~\cite{BSS1}}
in \emph{FPP-variance} reports the bound
\[
 \Var T_n\ge c\bigl(n/\log(2+n)\bigr)^{1/4}
\]
as equation (MV29) of a separate verification. The errata omit
the proof. The \href{https://github.com/nitromannitol/FPP-variance/blob/cfe58d1d241d86bd831c2e1b3c61273200fb780b/docs/bss-errata/bss23-errors.md?plain=1\#L46-L53}{Gaussian example}
uses a smooth radial kernel that is nonnegative and nonzero.
The response is smooth, bounded, and strictly increasing.
The bound would give the large-distance part of Assumption~9.

Even the weaker bound \(\Var T_n\ge n^{1/6}\) would imply (S) under
\repolines{paper/growth.tex}{819-L825}{Corollary~9.1 of the growth draft}.
The \repolines{paper/growth.tex}{178-L185}{draft} divides costs by
\(\mu\) and uses the scale
\[
 q(n)=\inf\{r>0:\E\exp(|T_n/\mu-n|/r)\le2\}.
\]
Since \(e^u\ge1+u^2/2\) for \(u\ge0\),
\(\Var T_n\le \E(T_n-\mu n)^2\le 2\mu^2q(n)^2\).
If (S) fails, the corollary gives \(q(n)\le C_\alpha n^\alpha\)
for every \(\alpha>0\). Taking \(\alpha=1/16\) would give
\(\Var T_n\le C n^{1/8}\), contradicting Assumption~9.
Thus (MV29) and the corollary together would give
\hyperlink{smooth-saving}{(S)} and hence \(\mu>a_*\) for that
Gaussian example. Theorem~\ref{smooth:thm:families} obtains (S)
directly for both families.

\paragraph{When condition (S) would imply Assumption~9.}
Consider a density common to the Riemannian model of~\cite{BSS1} and either
family of Theorem~\ref{smooth:thm:families}. Statement~(b) would
give \(\Var T_n\ge c n^{1/3}\) for large \(n\). On any bounded
interval \(1\le n\le N\) a direct argument suffices. Put
\(\kappa=(\mu-a_*)/3>0\). By
Lemma~\ref{smooth:lem:cheap} the density is below \(\mu-2\kappa\)
throughout \(\bar B(0,N)\) with probability \(p_N>0\).
On that event the straight path gives \(T_n\le(\mu-2\kappa)n\).
Since \(\E T_n\ge\mu n\), the variance satisfies
\(\Var T_n\ge4p_N\kappa^2 n^2\) throughout the interval.
Together these bounds would give both parts of Assumption~9.
Using (b) already requires (S). Because (S) itself implies
\(\mu>a_*\), this argument cannot give an independent proof of
the strict inequality in
Section~\ref{sec:related}.

\smoothpart{Least length of paths}
\label{smooth:sec:critical}

Consider paths \(\gamma_n\) from \(0\) to \(ne_1\) that are nearly
optimal for the shifted density \(\sigma\). Their shifted cost is
\(T'(0,ne_1)+o(n)\), or equivalently \(n\mu'+o(n)\) almost surely
by Lemma~\ref{smooth:lem:shift-limit}. By \eqref{smooth:eq:length-slope}
the least asymptotic length per unit displacement among such paths is
\(m'_+(0)\). For a constant density the straight path gives the
same formula with \(m(t)=t\).

\smoothsubpart{Relationship to time constant exceedance}\label{smooth:subsec:exceedance}

The lower bound \(\mu\ge a_*+\mu'\) from \eqref{smooth:eq:split} is
strict exactly when the least length per unit displacement exceeds one.
\[
 \mu>a_*+\mu' \quad\Longleftrightarrow\quad m'_+(0)>1 .
\]
Almost surely every rectifiable path \(\gamma\) from \(0\) to \(ne_1\) satisfies
\[
 \int_\gamma\rho\,d\ell-a_*n-T'(0,ne_1)
 =a_*\bigl(\ell(\gamma)-n\bigr)
   +\left(\int_\gamma\sigma\,d\ell-T'(0,ne_1)\right).
\]
Both terms on the right are nonnegative. If \(\mu=a_*+\mu'\),
choose paths of original cost at most \(T(0,ne_1)+1\).
By Lemma~\ref{smooth:lem:shift-limit} at \(a_*\) and \(0\), the left
side is \(o(n)\) almost surely. Each term on the right is therefore
\(o(n)\). Since \(a_*>0\), these paths have length \(n+o(n)\) and
are nearly optimal for \(\sigma\). No path has length less than \(n\),
so \(m'_+(0)=1\).

Conversely, suppose \(m'_+(0)=1\). By Theorem~\ref{smooth:thm:length}
there is a sequence of nearly optimal paths for \(\sigma\)
of length \(n+o(n)\). Their original cost is \(n(a_*+\mu')+o(n)\),
proving equality.

\smoothsubpart{Finiteness under sublinear shifted cost}\label{smooth:subsec:finiteness}

Suppose now that \(\mu'=0\). Nearly optimal paths for \(\sigma\)
are then precisely those with shifted cost \(o(n)\). The equivalence
reduces to
\[
 \mu>a_* \quad\Longleftrightarrow\quad m'_+(0)>1 .
\]
Condition \hyperlink{smooth-saving}{(S)} requires \(\mu>a_*\), so in
this case it requires \(m'_+(0)>1\). The proof of
Theorem~\ref{smooth:thm:families} uses the gap from
Theorem~\ref{smooth:thm:strict} and a disk of low density from
Lemma~\ref{smooth:lem:cheap}. The straight path gives the crossing
whether \(m'_+(0)\) is finite or infinite.

By \eqref{smooth:eq:length-slope} there exists a sequence of paths
from \(0\) to \(ne_1\) with shifted cost \(o(n)\) and length \(O(n)\)
exactly when \(m'_+(0)<\infty\).
Below the percolation threshold for disks of radius \(s_\chi\), the
Poisson model admits paths of shifted cost \(o(n)\) and length \(O(n)\).
At the critical Poisson intensity and the critical Gaussian level
considered below, almost surely every sequence of paths \(\gamma_n\)
of shifted cost \(o(n)\) satisfies \(\ell(\gamma_n)/n\to\infty\).

\begin{theorem}[Path length at the critical Poisson intensity]\label{smooth:thm:critical}
Under the assumptions of Theorem~\ref{smooth:thm:poisson}, write
\(m_\lambda(t)\) for the time constant of \(\sigma+t\) at intensity
\(\lambda\). Put
\[
 \lambda_*=\inf\{\lambda>0:m_\lambda(0)>0\}.
\]
Then \(\lambda_c/s_\chi^2\le\lambda_*<\infty\), and \(m_\lambda(0)=0\) exactly
for \(0<\lambda\le\lambda_*\). The right derivative in \(t\) at fixed
intensity \(\lambda\) satisfies
\begin{equation}\label{smooth:eq:critical-slope}
 1<m'_{\lambda,+}(0)<\infty\quad(0<\lambda s_\chi^2<\lambda_c),
 \qquad m'_{\lambda_*,+}(0)=\infty .
\end{equation}
Thus at \(\lambda_*\), almost surely every sequence of paths \(\gamma_n\) from
\(0\) to \(ne_1\) of shifted cost \(o(n)\) has
\(\ell(\gamma_n)/n\to\infty\). There are \(c_1,\beta>0\) such that
\begin{equation}\label{smooth:eq:approach}
 m'_{\lambda,+}(0)\ge c_1(\lambda_*-\lambda)^{-\beta}
 \qquad(0<\lambda_*-\lambda\text{ sufficiently small}).
\end{equation}
If \(r_*=s_\chi\), then \(\lambda_*=\lambda_c/s_\chi^2\).
In this case the slopes are finite below \(\lambda_*\) and
diverge as the intensity increases to \(\lambda_*\).
For the kernel and response in Proposition~\ref{smooth:prop:explicit},
at intensity \(\lambda_c\) there are constants \(c,\alpha>0\) such that
\begin{equation}\label{smooth:eq:critical-rate}
 m_{\lambda_c}(t)\ge c\,t\big(\log(1/t)\big)^\alpha
 \qquad\text{for all sufficiently small }t>0 .
\end{equation}
\end{theorem}

For example, take a kernel positive on the open disk of radius
\(s_\chi<1\) and a response with \(\psi(y)>\psi(0)\) for \(y>0\).
The slope is finite at the unit-disk threshold \(\lambda_c\).
It becomes infinite at \(\lambda_c/s_\chi^2\). In general; if
\(\lambda_c/s_\chi^2<\lambda_*\), the theorem leaves open whether
the slope is finite throughout \([\lambda_c/s_\chi^2,\lambda_*)\).

We first give two estimates for either noise law in
\eqref{smooth:eq:density}. A square \textbf{enlarged} by \(u\) is the
concentric square with each side pushed out by \(u\). All crossings
stay in the stated closed rectangle and join the indicated opposite
sides. A \textbf{first displacement} of \(R\) means the first visit to
the circle of radius \(R\) about the starting point.

\begin{lemma}[A lower bound on the time constant from costs in disjoint regions]\label{smooth:lem:squares}
For \(R\ge1\) tile the plane by the squares \(Q_j=R(j+[0,1]^2)\),
\(j\in\Z^2\). For each square choose an event determined by
the noise in its enlargement by \(2R\). Mark the square when that
event occurs. The choice of events may vary between applications.

There is an absolute \(p_0>0\) such that both conclusions below hold
whenever every marking probability is at most \(p_0\).
For fixed \(R\) there are events of probability tending to one as
\(n\to\infty\) on which every path from \(0\) to \(ne_1\) visits at least
\(n/(128R)\) unmarked squares with disjoint enlargements by \(2R\).
Under the same bound \(p_0\) on the marking probabilities,
suppose that for each unmarked square every
rectifiable path from a point of that square up to its first
displacement \(R\) costs at least \(H\) for \(\sigma+t\). Then
\[
 m(t)\ge H/(128R).
\]
\end{lemma}

\begin{proof}
Join squares sharing a side or corner. Color their indices by
both residues modulo \(8\). The enlargements of like-colored
squares are disjoint, so their marks are independent. On a fixed
simple chain of \(N\) squares; if half or more are marked, at
least \(N/128\) marked squares share a color. A union bound over
colors and subsets gives probability at most
\(64\cdot 2^N p_0^{N/128}\). From a fixed square there are at most
\(8^N\) chains of size \(N\). Choose \(p_0\) so that \(16p_0^{1/128}<1/2\).
The probability that a simple chain starts at the fixed square,
has size at least \(l\), and has at least half its squares marked is
at most \(128\cdot 2^{-l}\) for integers \(l\ge1\).

Fix a path \(\gamma\) from \(0\) to \(ne_1\). The squares meeting
\(C_\gamma\) form a finite connected set and contain
a simple chain from \(Q_0\) to \(Q_{(\lfloor n/R\rfloor,0)}\) with
\(N\ge n/R\). Except on the preceding exceptional event, more than
half are unmarked. Among these select the squares of a most frequent color.
In each selected square choose a time \(s\) with \(x=\gamma(s)\) in
the square. At least one of \(0\) and \(ne_1\) is at distance at least
\(n/2\) from \(x\). For \(n>2R\), follow the path from time \(s\)
toward that endpoint until it first reaches distance \(R\) from \(x\).
The resulting subpaths lie in disjoint enlargements. For a rectifiable
\(\gamma\), add their costs and take the infimum over all such paths.
Divide the expectation by \(n\) and pass to the limit.
\end{proof}

\begin{lemma}[How crossings at several scales force long detours]\label{smooth:lem:multiscale}
For each \(0<p\le1\) there are integers \(M>1\) and \(k_0\ge1\)
and a real number \(\alpha>0\) with the following property. Fix \(R=M^k\) with
\(k\ge k_0\). Suppose there are \(0<h_R\le1\) and \(u_R>0\)
such that every \(3s\) by \(s\) rectangle with \(1\le s\le R\) in any
orientation
has an event of probability at least \(p\), determined by the
noise within distance \(2\) of the rectangle, on which every
lengthwise crossing meets a point \(y\) with
\(\sigma\ge u_R\) throughout \(\bar B(y,h_R)\).
Then
\begin{equation}\label{smooth:eq:scales}
 m(t)\ge \frac{1}{128}\min\{tR^\alpha,h_Ru_R/R\}
 \qquad(t>0).
\end{equation}
In particular; if \(m(0)=0\) and the hypothesis holds for arbitrarily
large such \(R\) with the same \(p\), then \(m'_+(0)=\infty\).
\end{lemma}

\begin{proof}
We adapt the argument of Aizenman and Burchard on straight portions
of paths at nested scales
\smoothcite{AB}{Sections~5 and~6}{M.~Aizenman and A.~Burchard, \emph{H\"older regularity and dimension bounds for random curves}, Duke Math. J. 99 (1999), 419--453}.
We allow the path to enter regions where the shifted density
\(\sigma\) is positive. We charge \(\int\sigma\,d\ell\) along the
portions inside those regions. Choose an integer \(M\ge 1280^2\) so large that
\[
  5\sqrt M\,(1-p)^{\lfloor\sqrt M/640\rfloor}\le M^{-12}.
\]
Such a choice is possible by exponential decay in \(\sqrt M\) for
\(p<1\) and is immediate for \(p=1\). All geometric estimates below use only
\(M\ge1280^2\) and \(M\le L\le R\).

\smoothstep{Subdivision of a rectifiable path}
Call the distance between the endpoints of a path its \textbf{span}.
Given a rectifiable path of span \(L\in\{M,M^2,\ldots,M^k\}\), start at
its first endpoint and cut at the first displacement \(L/M\). Repeat from
each cut point until no such displacement remains. The completed
subpaths are its \textbf{children}. Each has length at least \(L/M\), so
there are only finitely many. Because the remainder has span less
than \(L/M\), the triangle inequality gives at least \(M\) children.

Suppose there are exactly \(M\) children. The polygonal path joining successive
cut points, including both original endpoints, has length at most
\(L(1+1/M)\). Every cut point thus lies in the ellipse with the
endpoints as foci and major axis of length \(L(1+1/M)\). Its
distance to the chord line is at most
\[
 \frac L2\sqrt{(1+1/M)^2-1}\le L/\sqrt M .
\]
Its projection extends beyond either end of the chord by at most
\(L/(2M)\). Between cuts the path stays within \(L/M\) of the
preceding cut, including on the remainder. Hence the whole curve is
within \(2L/\sqrt M\) of the line, with longitudinal overhang at
most \(2L/M\).

\smoothstep{Testing for a straight portion}
Consider a path with exactly \(M\) children. Let \(z\in\Z^2\) be
within distance one of its image.
Orient the chord toward the endpoint farther from the projection
of \(z\) onto the chord line. In coordinates based at \(z\) along
this direction; the larger longitudinal endpoint coordinate is at
least \(L/2\), and the smaller is at most \(2L/M+1\).
The bounds on the two coordinate ranges give
\[
 |w-z|\le L+4L/M+4L/\sqrt M+1\le 2L
\]
for every point \(w\) on the curve. Replace the direction by the
nearest of \(\lceil\pi\sqrt M\rceil\le5\sqrt M\) equally spaced
directions. The angle changes by at most \(M^{-1/2}\), so each
coordinate changes by at most \(2L/\sqrt M\). Put \(s=20L/\sqrt M\).
Transversely the distance to the new axis is at most
\(6L/\sqrt M+1\le s/2\). Longitudinally the smaller endpoint
coordinate is at most \(2L/M+1+2L/\sqrt M<L/8\), and the larger
is at least \(L/2-2L/\sqrt M>L/4\). Thus the path crosses the
interval \([L/8,L/4]\) in its first coordinate, with \(4<s\le R\).

For each candidate direction put \(\lfloor L/(32s)\rfloor\)
rectangles of length \(3s\) and width \(s\) in
\([L/8,L/4]\times[-s/2,s/2]\), starting at \(L/8\) and leaving
longitudinal gaps of \(s\). In the selected direction each
rectangle has a lengthwise subcrossing, by continuity. If its
event in the hypothesis occurs, the path pays at least \(h_Ru_R\)
in shifted cost. The distances from the contact point to the two
endpoints sum to at least the span \(L\) by the triangle inequality.
Follow the path toward an endpoint at distance at least
\(L/2>h_R\). The path travels at least \(h_R\) inside the disk before
leaving it.

Write \(E(z,L)\) for the event that in some candidate direction
all these rectangle events fail. Within each direction their
noise regions are disjoint since the gaps exceed \(4\). Even
including the distance \(2\) around each rectangle, the distance
to \(z\) lies between
\[
 L/8-2\ge L/10 \qquad\text{and}\qquad L/4+s/2+2\le L/2 .
\]
These annuli are disjoint at different levels for fixed \(z\).
Thus the events \(E(z,L)\) are independent across levels. The
union bound over directions and the choice of \(M\) give
\[
 \Prob(E(z,L))\le 5\sqrt M\,(1-p)^{\lfloor\sqrt M/640\rfloor}
 \le M^{-12}.
\]
Every path with exactly \(M\) children and shifted cost less than
\(h_Ru_R\) forces \(E(z,L)\) for every such \(z\).

\smoothstep{Bounding path length by counting subpaths}
Mark a square \(Q_j\) of Lemma~\ref{smooth:lem:squares} if some
\(z\in\Z^2\) within distance \(R+1\) of it has \(E(z,L)\) at
\(k/2\) or more levels. The annuli use only noise within
\(R+1+R/2\le2R\) of the square since \(R\ge2\). A union bound over
the \(O(R^2)\) possible lattice points and the subsets of levels
gives a marking probability at most
\[
 C R^2\,2^k M^{-6k}=C(2M^{-4})^k.
\]
Choose \(k_0\ge1\) so that this bound is at most \(p_0\) from
Lemma~\ref{smooth:lem:squares} for all \(k\ge k_0\).
Start a rectifiable path \(\gamma\) in an unmarked square and stop it
at its first displacement \(R\). Suppose its shifted cost is less than \(h_Ru_R\). Subdivide
it recursively down to span one. On any branch choose a lattice
point \(z\) within distance one of a point of the final child.
The same \(z\) tests every ancestor of the final child.
Fewer than \(k/2\) ancestors can have exactly \(M\) children.
The remaining ancestors have at least \(M+1\).

Divide unit mass equally among the children at each subdivision,
starting with mass one on the original path. Each final child has
mass at most \([M(M+1)]^{-k/2}\). The parameter intervals of the final
children have disjoint interiors, and each child has length at least one. Hence
\[
 \ell(\gamma)\ge [M(M+1)]^{k/2}=R^{1+\alpha},
 \qquad \alpha=\frac{\log(1+1/M)}{2\log M}>0.
\]
The exceptional events used only finitely many tests per square,
so the conclusion holds simultaneously for all the paths in
question. Apply Lemma~\ref{smooth:lem:squares} with
\(H=\min\{tR^{1+\alpha},h_Ru_R\}\). If \(m(0)=0\), divide
\eqref{smooth:eq:scales} by \(t\). First let \(t\downarrow0\) at
fixed \(R\) and then let \(R\to\infty\).
\end{proof}

\smoothstep{A lower bound on the shifted density near a crossing}
For the two noise laws, a sufficient hypothesis for
Lemma~\ref{smooth:lem:multiscale} is
\begin{equation}\label{smooth:eq:positive-crossings}
 \inf_{s\ge1}\Prob\big\{[0,3s]\times[0,s]\text{ has a vertical
 crossing in }\{\sigma>0\}\big\}>0 .
\end{equation}
To see this, take \(p\) less than the infimum. For fixed \(s\), on
the crossing event there is a polygonal path joining the two sides with
\(\sigma>1/j\) throughout its closed \(1/j\)-neighborhood for some
integer \(j\ge1\). Such a path exists by
compactness, continuity, and polygonal approximation. Vertices can be taken rational after
mapping the rectangle to the unit square, with endpoints on the specified
sides. These countably many tests are measurable and use only noise
within distance \(2\) of the rectangle. For fixed \(j\) the probability
of success is lower semicontinuous in \(s\). Indeed; a successful
polygonal path scaled to nearby rectangles still passes the strict test,
so Fatou's lemma applies. The events increase with \(j\). A finite
cover of \([1,R]\) therefore gives a common \(j\) with probability
at least \(p\). By stationarity and isotropy the same choice works
in every position and orientation. By Lemma~\ref{smooth:lem:rectangle},
every lengthwise crossing meets this path. This construction gives the
hypothesis with \(h_R=u_R=1/j\).

\begin{proof}[Proof of Theorem~\ref{smooth:thm:critical}]
We locate the transition by testing crossings in bounded squares.
Continuity in intensity for events in a fixed region then allows
us to pass to the threshold.

\smoothstep{The critical intensity for a positive shifted time constant}
Adding points can only increase \(\sigma=\psi(Y)-\psi(0)\), so
\(m_\lambda(0)\) is nondecreasing in \(\lambda\) by Poisson
superposition. Theorem~\ref{smooth:thm:poisson} gives
\(\lambda_*\ge\lambda_c/s_\chi^2\), with equality if \(r_*=s_\chi\).
For large enough \(\lambda\), the shifted time constant is positive.
Indeed, choose a disk on which \(\chi\ge c>0\) and an integer \(l\)
with \(\psi(lc)>\psi(0)\). For each \(x\) in the enlargement of
\(Q_0\) by one at scale \(R=1\), there is a disk of possible Poisson
points \(z\) with \(\chi(y-z)\ge c\) for all \(y\) in a neighborhood
of \(x\). Choose a finite subcover. As \(\lambda\to\infty\), with
probability tending to one every chosen disk has at least \(l\)
points. Thus throughout the enlargement
\(\sigma\ge\psi(lc)-\psi(0)>0\). Mark squares where this density
bound fails and apply Lemma~\ref{smooth:lem:squares} at \(t=0\).

Positivity is open in \(\lambda\). Suppose \(v=m_\lambda(0)>0\).
For any fixed \(x,y\in\R^2\);
\[
 R^{-1}T'(Rx,Ry)\longrightarrow v|x-y|
 \quad\text{in probability as }R\to\infty
\]
by stationarity, isotropy, and the ergodic limit along \(e_1\).
Rounding the distance to an integer costs at most \(b\).
In the enlargement of \(Q_0\) by \(R\), take a finite net of
mesh \(vR/(16b)\) obtained by scaling a fixed net. With probability
tending to one all net pairs at distance at least \(3R/4\) have
shifted passage time at least \(vR/2\), even before restricting
the paths to the enlargement. Use the \emph{restricted} passage
times to test this bound, marking a square on failure. The tests
are measurable by polygonal approximation and depend only on the
noise in the enlargement by \(2R\). Adding segments to nearest net
points shows that in each unmarked square every rectifiable path up to
first displacement \(R\) has shifted cost at least \(vR/4\).

Fix \(R\) with marking probability below \(p_0\). Event probabilities
on bounded regions vary continuously with intensity. Indeed, couple
two intensities by adding an independent Poisson process of intensity
equal to their difference. In a bounded region the chance of adding
any point tends to zero with that difference. Thus the same tests
with \(v\) fixed give positivity at nearby intensities by
Lemma~\ref{smooth:lem:squares}. This openness proves
\(m_{\lambda_*}(0)=0\).

\smoothstep{Crossings of the region of positive shifted density}
We show that for every \(\lambda>\lambda_*\) the probability in
\eqref{smooth:eq:positive-crossings} is at least \(p_0/4\) at every
scale. First, the same finite net estimate shows that with
probability tending to one as \(n\to\infty\) every horizontal crossing
of \([0,n]^2\) costs at least \(vn/4\) for \(\sigma\). This crossing
bound forces a vertical crossing in \(\{\sigma>0\}\). In its absence,
Lemma~\ref{smooth:lem:rectangle} applied to the zero set gives a
compact connected set of zeros joining the left and right sides.
We explain why that set suffices even if it has no rectifiable
crossing.

Cover the square by a grid of mesh \(\delta=n/l\) with \(l\) a
positive integer. The closed cells meeting the connected set
contain a simple chain from left to right with consecutive cells
touching. Join their centers and extend to the sides within the
first and last cells. This polygonal path has length at most
\(C n^2/\delta\). Each cell of the chain contains a zero of
\(\sigma=\psi(Y)-\psi(0)\). Here we use smoothness of \(\psi\)
up to \(0\). The Poisson sum \(Y\) is smooth, so \(\sigma\) has
bounded second derivatives on the square. Its gradient vanishes
at every zero by nonnegativity. Taylor's theorem therefore bounds
\(\sigma\) on each cell by \(H_n\delta^2\), where \(H_n\) depends on
the sample and the square but not the mesh. Thus the cost tends
to zero as \(l\to\infty\), contradicting the crossing
bound. This contradiction proves that the probability of a vertical positive
crossing of \([0,n]^2\) tends to one.

Now fix \(s\ge1\) and use the tiling of side \(s\). In each square's
enlargement by \(s\); take the four bands between a side of the
square and the parallel outer side, each of dimensions \(3s\) by
\(s\). Use a new marking event for
Lemma~\ref{smooth:lem:squares}. Mark the square if any band has
a crossing in its short direction in \(\{\sigma>0\}\). These
events use only the noise in the enlargement by \(s+1\le2s\),
so the chain estimate in that lemma applies at \(R=s\) whenever
the marking probabilities are at most \(p_0\).
A path in \(\{\sigma>0\}\) from the square to the exterior of its enlargement
forces a mark. Up to the first exit, take the last traversal of
the band along the exit side.
If the probability in \eqref{smooth:eq:positive-crossings} at
scale \(s\) were below \(p_0/4\), marking probabilities would be
below \(p_0\). For \(n>6s\), a vertical positive crossing of
\([0,n]^2\) leaves each visited square's enlargement in at least
one direction. The visited squares thus contain a chain of at least
\(\lfloor n/s\rfloor\) marked squares. There are
\(O(1+n/s)\) possible starting squares on the bottom. The chain
estimate in Lemma~\ref{smooth:lem:squares} would make the crossing
probability tend to zero. This contradiction proves the claimed uniform bound.

At each fixed \(s\), continuity in intensity on bounded regions
passes that bound to \(\lambda_*\). Now
\eqref{smooth:eq:positive-crossings} and
Lemma~\ref{smooth:lem:multiscale} give \(m'_{\lambda_*,+}(0)=\infty\).
The assertion about all sequences follows from
\eqref{smooth:eq:length-slope}.

\smoothstep{Least length near the critical Poisson intensity}
For an event \(F\) determined by the Poisson process in a bounded
region \(D\) of area \(|D|\), compare intensities \(\lambda,\nu>0\).
Given the count, the point locations have the same law. Thus the
likelihood ratio for changing \(\lambda\) to \(\nu\) and its second moment are
\[
 Z=e^{-(\nu-\lambda)|D|}(\nu/\lambda)^{\omega(D)},\qquad
 \E_\lambda Z^2=\exp\!\left(\frac{|D|(\nu-\lambda)^2}{\lambda}\right).
\]
By Cauchy--Schwarz, \(\Prob_\nu(F)=\E_\lambda[Z\mathbf 1_F]\) gives
\begin{equation}\label{smooth:eq:intensity}
 \Prob_\lambda(F)\ge\Prob_\nu(F)^2
    \exp\!\left(-\frac{|D|(\nu-\lambda)^2}{\lambda}\right).
\end{equation}

At intensity \(\lambda_*\), use the positive margins from
\eqref{smooth:eq:positive-crossings} up to scale \(R\). Each rectangle
event has probability at least \(p_0/8\) and uses area at most \(C R^2\).
Suppose \(0<\lambda_*-\lambda\le1/R\) and \(R\) is large.
By \eqref{smooth:eq:intensity}, each event has probability at least
\(p>0\) at intensity \(\lambda\). This bound is uniform in \(R\)
and \(\lambda\).
Because \(a_*=\psi(0)\) at both intensities, the same events
enforce the same margins. Choose \(M,\alpha\) from
Lemma~\ref{smooth:lem:multiscale} for this \(p\). Take the largest
power \(R=M^k\le(\lambda_*-\lambda)^{-1}\). As \(\lambda\) increases
to \(\lambda_*\), the exponent \(k\) tends to infinity. For each such \(\lambda\)
with \(k\ge k_0\), divide \eqref{smooth:eq:scales} by \(t\) and let
\(t\downarrow0\). The identity \(m_\lambda(0)=0\) then gives
\(m'_{\lambda,+}(0)\ge R^\alpha/128\). This proves
\eqref{smooth:eq:approach} with \(\beta=\alpha\).

\smoothstep{Paths of linear length below the disk percolation threshold}
Suppose \(0<\lambda s_\chi^2<\lambda_c\). Under the dilation
\(x\mapsto x/s_\chi\), the rescaled process has intensity
\(\widehat\lambda=\lambda s_\chi^2\). With
\(\widehat\chi(z)=\chi(s_\chi z)\) and the same response, its
shifted density is \(\widehat\sigma(z)=\sigma(s_\chi z)\). Both
displacement and path cost for \(\sigma+t\) scale by \(1/s_\chi\).
In particular,
\[
 T_{\widehat\sigma+t}(0,xe_1)
 =s_\chi^{-1}T_{\sigma+t}(0,s_\chi xe_1)\qquad(x>0).
\]
Thus the time constants agree for every \(t\ge0\), as do their
right derivatives at zero. It suffices to treat \(s_\chi=1\)
and \(0<\lambda<\lambda_c\).

We construct a path of zero shifted cost from \(0\) to \(ne_1\)
of length at most \(Cn\) with probability bounded away from zero.
We use the vacant percolation and occupied connection estimates
\smoothcite{ATT}{Theorems~1.2 and~1.3(ii)}{Ahlberg, Tassion, and Teixeira}.
With probability \(q>0\), the origin belongs to an unbounded
component of \(V_1\). The probability that both endpoints belong
to unbounded vacant components tends to \(q^2\). Indeed, approximate
each event by a vacant connection to distance \(l\). The approximations
are independent for \(n>2(l+1)\), and the error in either probability
tends to zero as \(l\to\infty\).

The expected total number of disks in occupied components meeting
\([0,ne_1]\) is \(O(n)\). It suffices to prove a finite bound for
\([0,e_1]\). Every component meeting this segment contains a lattice
point within distance \(3\) of \(0\), by rounding the center of a disk
meeting the segment. If that component has a center at distance in
\([j,j+1)\) from \(0\) with \(j\ge5\), one of these finitely many lattice
points has an occupied connection to distance \(j-3\). Since unit
radii have all moments, Theorem~1.3(ii) and the union bound give
probability \(O(j^{-10})\) for at least one such occupied connection.
The number of centers in \(\bar B(0,j+1)\)
has \(L^2\) norm \(O(j^2)\). Cauchy--Schwarz therefore bounds the
expected contribution of this annulus by \(O(j^{-3})\), which is
summable.

By Markov's inequality, for a fixed large \(C\) and all large \(n\)
there is probability at least \(q^2/2\) that both endpoint events hold
and the disk count is at most \(Cn\). On that event, detour around
each occupied component met by the segment. Below \(\lambda_c\)
almost surely all occupied components are bounded. Local finiteness
makes each a finite union of disks. Almost surely the circles have
no tangencies or triple intersections. The interior of each
component is then connected because neighboring disks overlap in
their interiors. At each boundary vertex exactly two exposed arcs
meet, so the boundary is a finite union of disjoint simple closed
curves made of circular arcs.

By the Jordan curve theorem each outermost curve bounds a region
containing interior points of the component. Indeed, its exterior
side near an exposed arc faces the unbounded complement. The
connected interior cannot cross the curve, so it lies wholly
inside. Two outermost curves would have disjoint interiors, which
is impossible. The single outer boundary has length at most
\(2\pi\) times the disk count of the component. Both endpoints of
the path lie in its unbounded exterior. Replace the subpath between
the first and last contacts with this component by a traversal of
an arc of its outer boundary. This arc meets no other occupied component,
so the replacements introduce no new components. The resulting path
has length at most \((1+2\pi C)n\). It stays at least one unit from
every center. The translates of \(\chi\) at those centers therefore
vanish along the path, so its shifted cost is zero.
For every fixed \(t>0\), Lemma~\ref{smooth:lem:shift-limit}
gives convergence in probability of \(C_n(t)/n\) to \(m_\lambda(t)\).
Our upper bound holds with probability at least \(q^2/2\) for
all large \(n\), so \(m_\lambda(t)\le(1+2\pi C)t\).
Corollary~\ref{smooth:cor:detour} gives the strict lower bound on
the derivative in \eqref{smooth:eq:critical-slope}.

\smoothstep{A lower bound for \(m_{\lambda_c}(t)\) in the Poisson example}
At \(\lambda_c\) we first obtain a probability bound uniform in
\(R\ge1\) and \(1\le s\le R\). This uniform bound will fix the scale ratio \(M\)
independently of \(t\). For any such \(R\), put \(h=1/(4R)\) and
\(r=1-2h\). In the middle square of side \(s\) of each test rectangle,
require a crossing in the short direction of the rectangle through
the union of closed disks of radius \(r\). By
Lemma~\ref{smooth:lem:rectangle}, a lengthwise crossing of the
rectangle meets this crossing. On the disk of radius \(h\) about
the meeting point, the shifted density satisfies
\[
 \sigma\ge u_R:=\psi\Big(\min_{|z|\le 1-h}\chi(z)\Big)-\psi(0).
\]
For the functions of Proposition~\ref{smooth:prop:explicit};
\(\min_{|z|\le1-h}\chi(z)\ge e^{-1/h}\), so
\(u_R\ge(4/5)e^{-2/h}\).

The required event is local to the \(r\)-neighborhood of the
square. Dilating space by \(1/r\) gives a square of side \(s/r\)
with unit disks at intensity \(\lambda'=\lambda_c r^2\). Let \(D\)
be the closed unit neighborhood of that square. For this unit-disk
event \(F\), \(\Prob_{\lambda_c}(F)\ge c_0>0\) uniformly by
\smoothcite{ATT}{(1.6)}{Ahlberg, Tassion, and Teixeira}.
The definitions give \(|D|\le C R^2\), \(\lambda'\ge\lambda_c/4\), and
\(\lambda_c-\lambda'=O(R^{-1})\). Thus
\eqref{smooth:eq:intensity} gives \(\Prob_{\lambda'}(F)\ge p>0\)
with \(p\) independent of \(s\) and \(R\).

Fix the constants of Lemma~\ref{smooth:lem:multiscale} for this
\(p\). For small \(t>0\) take the largest power
\(R=M^k\le\log(1/t)/16\), so \(k\ge k_0\) eventually. Apply the
lemma with \(h_R=1/(4R)\) and \(u_R\) as above. Its second term
\(h_Ru_R/R\) is at least \(e^{-8R}/(5R^2)\). Since \(e^{-8R}\ge t^{1/2}\)
and \(t^{1/2}R^{2+\alpha}\to0\), the minimum in
\eqref{smooth:eq:scales} is \(tR^\alpha\) for small \(t\).
Thus \(m_{\lambda_c}(t)\ge tR^\alpha/128\). Substituting
\(R>\log(1/t)/(16M)\) yields
\eqref{smooth:eq:critical-rate}.
\end{proof}

\begin{corollary}[The critical Gaussian level]\label{smooth:cor:critical-gaussian}
For white noise suppose that \(\chi\ge0\) and that \(\psi\) has three
properties: it is nondecreasing, it equals \(a_*\) on \((-\infty,0]\),
and it exceeds \(a_*\) on \((0,\infty)\).
Then \(m(0)=0\) and \(m'_+(0)=\infty\).
\end{corollary}

\begin{proof}
The \hyperlink{smooth-gaussian-comparison}{comparison with the Gaussian
sign model} gives \(m(0)=0\).
By the hypotheses on \(\psi\), the sets \(\{\sigma>0\}\) and
\(\{Y>0\}\) coincide. Fix a square \(S\) of side \(s\).
In the absence of a vertical crossing in \(\{Y>0\}\),
Lemma~\ref{smooth:lem:rectangle} gives a connected compact set in
\(\{Y\le0\}\) joining the other two sides. For every \(\delta>0\)
this set yields a horizontal crossing in \(\{Y<\delta\}\),
by the same grid construction and uniform continuity.

As \(\delta\downarrow0\), the probability of this crossing tends to
that of a horizontal crossing in \(\{Y<0\}\). Shift white noise
by the constant \(-\delta/\int_{\R^2}\chi\) on the closed unit
neighborhood of \(S\), leaving it unchanged outside. This adds
\(-\delta\) to \(Y\) throughout \(S\). Because \(S\) is fixed,
the shift \(f\) tends to zero in \(L^2\). The likelihood ratio
\(\exp(\omega(f)-\|f\|_2^2/2)\) has mean one and second moment
\(e^{\|f\|_2^2}\), so it tends to one in \(L^2\) (see the proof of
Lemma~\ref{smooth:lem:cheap}). By sign symmetry and a quarter turn,
the horizontal negative crossing has the same probability as the
vertical positive crossing. The latter therefore has probability
at least \(1/2\). Use the middle square in each rectangle to get
\eqref{smooth:eq:positive-crossings}, then apply
Lemma~\ref{smooth:lem:multiscale}.
\end{proof}

\smoothstep{Path lengths in supercritical Gaussian excursion sets}
\label{smooth:par:gaussian-excursion}%
For the field \(Y\) of Corollary~\ref{smooth:cor:critical-gaussian},
write \(E_h=\{Y\le h\}\). The zero set of the shifted density is
\(E_0\). Almost surely no sequence of paths from \(0\) to \(ne_1\)
has both shifted cost \(o(n)\) and length \(O(n)\), even if the
paths may leave \(E_0\). Vernotte studies lengths of paths confined
to the larger set \(E_h\) for a fixed \(h>0\).

Let \(d_h(0,x)\) be the infimum of the lengths of rectifiable paths
from \(0\) to \(x\) in \(E_h\). For \(r=|x|>1\) put
\[
 p_{h,x}(\alpha)=\Prob\{0\text{ and }x\text{ are connected in }E_h
       \text{ and }d_h(0,x)>r(\log r)^\alpha\}.
\]
For \(0<\delta<1\) and every \(k>0\), Vernotte's planar estimate
\smoothcite{VernotteSuper}{Theorem~1.11 of the arXiv version}{D.~Vernotte,
\emph{Chemical distance in the supercritical phase of planar Gaussian
fields}, Electron. J. Probab. 30 (2025), paper no.~113,
\href{https://arxiv.org/abs/2312.14205}{arXiv:2312.14205}}
gives \(p_{h,x}(3/2+\delta)=O(r^{-k})\) as \(r\to\infty\).
Apply the estimate to \(-Y\), which has the law of \(Y\).
The nonnegative radial kernel \(\chi\) is smooth and compactly
supported. Since \(\widehat\chi(0)=\int_{\R^2}\chi(z)\,dz>0\),
the spectral density \(|\widehat\chi|^2\) is positive near the
origin. Thus Vernotte's
\href{https://arxiv.org/pdf/2312.14205\#page=3}{Assumptions~1.4--1.7}
hold for every integer \(m\ge3\) and every decay exponent \(\beta>2\).
Taking \(m>k\) absorbs the power of \(\log r\) multiplying \(r^{-m}\)
in \href{https://arxiv.org/pdf/2312.14205\#page=5}{his inequality~(5)}.

\MakeLinkTarget*{smooth-gaussian-excursion-exponent}%
Vernotte's later theorem
\smoothcite{VernotteHigher}{Theorem~1.14}{D.~Vernotte,
\href{https://doi.org/10.30757/ALEA.v23-01}{\emph{Chemical distance for
smooth Gaussian fields in higher dimension}},
ALEA Lat. Am. J. Probab. Math. Stat. 23 (2026), 1--23}
lowers the length threshold at the expense of a weaker probability
bound. For every \(\varepsilon>0\)
there is a \(c>0\) such that
\[
 p_{h,x}(1/2+\varepsilon)=O(r^{-c}).
\]
The same kernel satisfies
\href{https://alea.impa.br/articles/v23/23-01.pdf\#page=2}{Assumption~1.2}
of the later article for every decay exponent \(\beta>2\).
In dimension two the critical level is zero by
\href{https://alea.impa.br/articles/v23/23-01.pdf\#page=4}{Theorem~1.5}.
The logarithmic exponent in
\href{https://alea.impa.br/articles/v23/23-01.pdf\#page=5}{equation~(1.8)}
is \((1+\delta)(1/2+1/(2\beta-2))\). Taking \(\beta\) large and then
\(\delta>0\) small makes this exponent less than \(1/2+\varepsilon\).
Both estimates require \(h>0\). Neither gives a length bound at
the critical level of Corollary~\ref{smooth:cor:critical-gaussian}.

\section{Proof status and the search for earlier results}\label{sec:status}

\paragraph{Results proved here.}
The proofs in this paper have not been formalized.
For the strict inequality and the length formula see
Theorems~\ref{smooth:thm:strict} and~\ref{smooth:thm:length}.
For condition \hyperlink{smooth-saving}{(S)} see
Theorem~\ref{smooth:thm:families} and the numerical bounds in
Propositions~\ref{smooth:prop:explicit} and~\ref{smooth:prop:sparse}.
The criteria for the least asymptotic length per unit displacement are in
Sections~\ref{smooth:subsec:exceedance} and~\ref{smooth:subsec:finiteness}.

\paragraph{Variance bounds proposed in the two drafts.}
We have not independently verified the proofs of the bounds restated
in Section~\ref{sec:proposed-bounds}. The
\repolines{README.md?plain=1}{8-L10}{repository's README} describes
the papers as unrefereed proposed proofs written by an AI research
agent and attributes the Lean code to AI agents working under the
direction of Scott Armstrong. Its section
``All results proved in Lean''
(\repolines{README.md?plain=1}{64-L76}{README, lines 64--76}) lists
statement (a) for the rotation-invariant continuum model. It lists
neither (b) nor (c).

\paragraph{Search for earlier proofs.}
We searched for earlier proofs of Theorem~\ref{smooth:thm:strict}
covering even the case of a zero shifted time constant. We
looked for a verification of \hyperlink{smooth-saving}{(S)} for
both families of Theorem~\ref{smooth:thm:families}.

On 25 December 2026 we searched arXiv for first-passage percolation
in combination with Riemannian metrics, continuum models, rotation
invariance, time constants, shifted weights, and geodesic length.
We consulted OpenAlex
lists of works citing~\cite{ABR}, \cite{BSS1}, \cite{BSS2}, and~\cite{LW}.
For the strict inequality we used OpenAlex to list the works citing
one of seven articles~\cite{DL,vdBK,Marchand,DG,GT,KRS,DT}.
The lists contain 223 works. We
read the titles of the 67 whose title or abstract has a term for a
continuum setting. Some of the 67 concern a continuum model of passage
times, distances, or percolation. For each of those we read the
abstract where OpenAlex supplies one.

We compared the statements in~\cite{ABR,ATT,BSS1,BSS2,DG,DGpre,GT,KRS,LW}.
Section~\ref{sec:lattice} uses the original articles~\cite{DL,vdBK}, the account
of~\cite{Kesten,Marchand} in the survey~\cite{ADH}, and the length
estimates in~\cite{KRS,Jacquet}. Section~\ref{sec:related} compares the
\hyperlink{smooth-one-arm-comparison}{two versions of the one-arm
condition} and discusses the
\hyperref[par:boolean-cost]{criterion for Boolean percolation}.
The proof of Lemma~\ref{smooth:lem:cheap} uses the Gaussian change
of measure from~\cite{Janson}.

\paragraph{MathSciNet.}
On 26 December 2026 we searched the Mathematical Reviews database
through the American Mathematical Society's public
\href{https://mathscinet.ams.org/mrlookup}{MR Lookup}.
The 33 title searches covered time constants, shifted weights,
geodesic length, random metrics, and planar crossings.
We ran 14 further searches by author and title. We read the titles of
the 33 distinct records identified by MR number. For queries with
more than three matches in the regular database, MR Lookup displays
only the \href{https://mathscinet.ams.org/mathscinet/help/mr_lookup_help.html}{three most recent}.
We did not search the full reviews or the MathSciNet citation index.
The search led to \hyperref[par:boolean-length]{Gou\'er\'e and
Th\'eret's bound on geodesic length} in Section~\ref{sec:related}
and to \hyperref[smooth:par:gaussian-excursion]{Vernotte's planar
estimate} in Section~\ref{smooth:subsec:finiteness}.

\paragraph{zbMATH Open.}
On 26 December 2026 we ran 28 queries through the
\href{https://api.zbmath.org/v1/}{zbMATH Open API}.
We combined terms for first-passage percolation with terms for
strict inequalities, time constants, random metrics, and path lengths.
For (S) we included queries about rectangles and two sources.
We counted each document ID once. The 343 records include 24 found
by searching reference lists for the titles of related papers.
We screened the titles and consulted summaries and reviews for
relevant records. The API supplied 61 summaries and 53 reviews.
We retrieved one missing title from Crossref by DOI.
See the discussion of
\hyperref[par:network-length]{the time constant on a random network}
in Section~\ref{sec:related} for the comparison with
Hirsch, Neuh\"auser, and Schmidt. For
\hyperlink{smooth-gaussian-excursion-exponent}{Vernotte's later
length estimate}, see Section~\ref{smooth:subsec:finiteness}.

\paragraph{Google Scholar.}
On 26 December 2026 we screened 52 listings on the first pages of
19 \href{https://scholar.google.com/}{Google Scholar} searches
and 65 entries in nine ``Cited by'' lists. Both counts include
repeats. We searched for strict inequalities, geodesic lengths, and
rectangle crossings in Gaussian and Poisson models. We checked
\hyperref[par:jacquet-length]{Jacquet's length bound} in the
preprint and in the article cited in Section~\ref{sec:lattice}.
Section~\ref{sec:related} explains the
\hyperref[par:lower-tail-strict]{implication of the lower tail
estimate} in~\cite{BSS1}.

\paragraph{The two companion papers.}
\label{par:bss-search}%
Section~1.4 of~\cite{BSS1} announces two papers. In its bibliography,
entry~[19] is the variance paper~\cite{BSS2}. Entry~[20] is
\emph{Rotationally invariant first passage percolation: Models and
examples}, listed as in preparation. Searches by title on arXiv
and Google Scholar returned no match for the latter.

On 26 December 2026 we checked
\href{https://home.icts.res.in/~rbasu/}{Basu's publication list}
and searched by author on arXiv, zbMATH Open, and OpenAlex.
We screened the titles that OpenAlex and Semantic Scholar listed
as citing either preprint. We found no public version of
\emph{Models and examples} under that title or another.
For the scope of the \hyperref[par:bss-variance]{verification
deferred to that paper} see Section~\ref{sec:condition-dependence}.

\paragraph{rStation.}
On 26 December 2026 we screened the titles, abstract previews, and
tags of the 2,848 papers in the public
\href{https://rstation.ai/}{rStation} catalogue.
We searched the \href{https://rstation.ai/api.md\#search-examples}{public
index} for passage times, random metrics, and related terms.
The 90 targeted searches returned 69 distinct papers, 31 posts, and
66 comments.
We checked the matching passages. For the ten papers returned for
\href{https://rstation.ai/api/v1/search?q=percolation}{\emph{percolation}}
we examined all 17 published versions and followed the references
and citations indexed by rStation.

\paragraph{GitHub.}
On 26 December 2026 we searched public repositories, source files,
issues, and commit messages for the two results and the deferred
verification. We searched earlier versions of text files in
\emph{FPP-variance}, \emph{FPP-fluctuations}, \emph{FPP-3d}, and
\emph{KPZ-universality-history}. Public pushes on
\href{https://github.com/nitromannitol/FPP-variance/blob/48ff9929998d7c55212d672129883299d94e0d24/docs/bss-errata/bss23-errors.md?plain=1\#L46-L53}{28 November}
and \href{https://github.com/scottnarmstrong/FPP-fluctuations/blob/8bd1176e99dc744492a0429b0887a7bb2cddf545/paper/growth.tex\#L819-L825}{14 December 2026}
already contained the statement of (MV29) and Corollary~9.1 of the
growth draft, respectively. Section~\ref{sec:condition-dependence}
explains \hyperref[par:mv29]{what these statements would imply}.
We found neither the verification cited for (MV29) nor evidence
identifying it with \emph{Models and examples}.

We searched separately for a proof of (S) for a single density.
The \repolines{lean/FPPFluctuations/Fast/Rectangles.lean}{59-L65}{Lean
theorem on the existence of a fast crossing event} in
\emph{FPP-fluctuations} takes (S) as a hypothesis.

\paragraph{Earlier methods and scope of the findings.}
We extended the search to random pseudometrics, stochastic
homogenization, and support theorems for Gaussian fields. We compared
the first three versions of~\cite{LW}. Section~\ref{sec:lattice-excess}
deduces the strict inequality from the 2009 lattice lemma.
Section~\ref{sec:related} gives the \hyperref[par:gaussian-support]{Gaussian
support argument} from~\cite{MXZ,vVvZ}.

Among the sources examined through 26 December 2026 we found no
earlier explicit statement of Theorem~\ref{smooth:thm:strict} in
its full generality. To the best of our knowledge, this paper gives
the first explicit proof of \eqref{smooth:eq:explicit-gap}
under \textup{(D1)}--\textup{(D3)}
and the first verification of condition~(S) for both families of
Theorem~\ref{smooth:thm:families}.

We found no earlier explicit verification of (S) for even one
specified density. For existence alone, the
\hyperref[par:single-crossing]{Poisson example} in
Section~\ref{sec:related} shows how to deduce (S) from
LaGatta and Wehr's positivity theorem~\cite{LW}.

\section*{Acknowledgments}
\addcontentsline{toc}{section}{Acknowledgments}
Generous AI assisted. The author is responsible for the paper's content.

\end{document}